\RequirePackage{fix-cm}
\documentclass[11pt,a4paper]{article}
\usepackage[T1]{fontenc}
\usepackage[utf8]{inputenc}
\usepackage{amsmath,amssymb,amsthm}
\usepackage[margin=1in,headheight=14pt,headsep=5mm]{geometry}
\usepackage{graphicx,booktabs,array,caption,fancyhdr,float,placeins,longtable,needspace}
\usepackage{algorithm,algpseudocode}
\usepackage{xcolor,tikz,adjustbox,microtype}
\usetikzlibrary{calc,arrows.meta}
\usepackage[unicode,hidelinks]{hyperref}
\usepackage{xurl}
\hypersetup{pdftitle={Unilateral and Equitransitive Tilings by Squares of Five Sizes},pdfauthor={Zhentian Sun and Erxiao Wang}}
\definecolor{revisionred}{gray}{0}
\definecolor{revisionblue}{gray}{0}
\definecolor{sectionthreerevision}{gray}{0}
\newcommand{\rev}[1]{#1}
\newcommand{\revblue}[1]{#1}
\newcommand{\revcurrent}[1]{#1}
\newcommand{\tablehead}[2]{\begin{tabular}{@{}c@{}}#2\end{tabular}}
\definecolor{markblue}{gray}{0}
\definecolor{tilea}{gray}{1}
\definecolor{tileb}{gray}{1}
\definecolor{tilec}{gray}{1}
\definecolor{tiled}{gray}{1}
\definecolor{tilee}{gray}{1}
\newcommand{\tikzfigure}[2][]{\adjustbox{#1}{\input{#2}}}
\newcommand{\figexplain}[1]{\par\vspace{3pt}\parbox{\linewidth}{\normalfont\small #1}}
\newtheoremstyle{paper}{5pt}{5pt}{\normalfont}{}{\bfseries}{.}{.5em}{}
\theoremstyle{paper}
\newtheorem{lemma}{Lemma}[section]
\newtheorem{proposition}[lemma]{Proposition}
\newtheorem{theorem}[lemma]{Theorem}
\newtheorem{corollary}[lemma]{Corollary}
\renewcommand{\footnoterule}{\kern-3pt\hrule width\linewidth\kern2.6pt}
\title{Unilateral and Equitransitive Tilings\\by Squares of Five Sizes}
\author{Zhentian Sun\qquad Erxiao Wang\thanks{Corresponding author. \href{mailto:wang.eric@zjnu.edu.cn}{{\fontfamily{lmtt}\bfseries\selectfont wang.eric@zjnu.edu.cn}}. This work was supported by the National Natural Science Foundation of China (NSFC--RGC Project No.~12361161603).}\\[4pt]
\normalsize Zhejiang Normal University}
\date{}
\begin{document}
\maketitle

\begin{abstract}
We give a complete classification of unilateral and equitransitive tilings by squares of five sizes, including all side-length types and the tilings for each fixed choice of side lengths. Building on the corona method, we enumerate systems of coronas using constraints on edge-neighbors and compatibility filtering, determine the feasible domains of the side-length and positional parameters, and identify realizable tilings by periodic extension and global verification. The admissible side-length sets comprise 79 two-parameter families and two isolated ratios. Over the full admissible parameter ranges, identifying duplicate types yields 353 classes of tilings, including four sliding families. We also provide additional constructions for four sizes, determine the general parameter ranges of some known tilings, and correct the corresponding classifications and counts.
\end{abstract}

\section{Introduction}
\label{sec:introduction}

In \emph{The Tiling Book}, Adams poses the following open problem~\cite[p.~106, Open Problem~1]{adams}:
\begin{quote}
Which sets of side lengths \(\{s_1,s_2,\ldots,s_n\}\) can occur as the complete set of side lengths in a unilateral and equitransitive square tiling?
\end{quote}

We begin with the smallest numbers of distinct side lengths. A unilateral tiling with only one side length does not exist. Indeed, consider a side of any square. If it meets only one neighboring tile, the two squares share an entire side. If there is a subdivision point on that side, the two neighboring tiles on either side of that point share an entire side with each other. Any two distinct positive side lengths \(a<b\) admit a Pythagorean tiling~\cite[Section~1, Figure~1]{fuhrer}. This is also the unique unilateral and equitransitive square tiling for two prescribed side lengths~\cite[Theorem~2]{bolcskei}.

The eight constructions for three sizes appear in the work of Martini, Makai, and Soltan~\cite{martini}; Schattschneider and B\"olcskei independently proved the completeness of the classification~\cite{schattschneider,bolcskei2000}. For four sizes, Mann et al. used the corona method to give 39 classes of constructions~\cite{mann}. Arrabi et al. identified omissions in this classification and used computer enumeration to complete the classification for side lengths \(1,2,3,4\)~\cite{arrabi}.

For four sizes, we supply constructions absent from the literature, extend some known tilings at special ratios to general ranges of side lengths, and correct the corresponding parameter conditions and counts. In particular, three constructions in the side-length family \((a,b,2a,a+b)\), with \(0<a<b<2a\), show that tiles of the two smallest sizes may be edge-adjacent even when the largest side length equals the sum of the two smallest. Combining these results with earlier work, we give a unified account of six general side-length families and the tilings at special ratios. Over all admissible parameter ranges, identifying duplicate types gives 62 classes of tilings, including one sliding family.

Building on the corona method developed in earlier work, we design and implement a classification program that combines constraints on edge-neighbors with successive compatibility filtering. By eliminating incompatible combinations during local configuration generation, the program substantially reduces the computational work required for subsequent enumeration and verification, improving search efficiency. We complete the classification of all side-length sets and corresponding unilateral and equitransitive tilings by squares of five sizes. The admissible side-length sets comprise 79 two-parameter families and two isolated ratios. Over all admissible parameter ranges, identifying duplicate types gives 353 classes of tilings, including four sliding families.

Section~\ref{sec:prelim} introduces the basic concepts and geometric constraints. Section~\ref{sec:algorithm} presents the corona enumeration and classification algorithm. Section~\ref{sec:four-supplement} discusses additional constructions, corrected parameter ranges, and counts for four sizes. Section~\ref{sec:five-classification} gives the classification for five sizes, and Section~\ref{sec:conclusion} summarizes the main results and discusses further questions. Appendix~\ref{app:classification-tables} collects the classification tables, counts, and tiling atlases for four and five sizes.

\section{Basic concepts and general properties}
\label{sec:prelim}
To determine whether a local corona can occur in a tiling of the entire plane, we first examine the restrictions that unilaterality and equitransitivity impose on tile adjacency, and then use periodicity to reduce adjacency relations to finite counts.

\subsection{Definitions and conventions}
\label{sec:prelim-definitions}

Let \(\mathcal{T}\) be a tiling of the plane by squares of exactly \(n\) distinct side lengths
\[
0<s_1<s_2<\cdots<s_n,\qquad n\ge2,
\]
and write \(a=s_1\), \(b=s_2\), and \(M=s_n\). The tiling is \textbf{equitransitive} if, for any two tiles of the same size, there is an isometry of the plane that maps one onto the other and preserves the entire tiling. It is \textbf{unilateral} if no two tiles share a complete side of both tiles.

\rev{Two tiles are called adjacent, or edge-adjacent, if they share a boundary segment of positive length; each is an \textbf{edge-neighbor} of the other.} A tile together with all tiles that meet its boundary forms its \textbf{corona}, including tiles that meet it only at a vertex. Equitransitivity implies that tiles of the same size have congruent coronas. To record the cyclic arrangement of the tiles other than the central tile in a corona, we list their side lengths in clockwise order around the central tile. The resulting cyclic sequence, denoted by \(t_1.t_2.\cdots.t_m\), is called the \textbf{corona signature}. Signatures that differ by a cyclic shift or reversal are regarded as equivalent~\cite[pp.~136--137]{mann}. A signature records the side lengths and cyclic order of the tiles, but generally does not determine the geometric configuration of the corona uniquely~\cite[Section~2.1]{arrabi}. Below we also describe cases in which the geometric configuration varies continuously while the signature remains unchanged, and discuss changes in the signature when contact relations change.

With all side lengths fixed, tilings that are congruent under an isometry of the plane are regarded as the same tiling. \revblue{When counting across parameter values, constructions related by an isometry of the whole plane, a reparameterization, or a change of periodic fundamental domain are counted only once. Constructions that are congruent only at a special ratio are identified only at that ratio.}

\rev{Fix the side lengths, the tilings within the strips, and the rules for joining the strips. The tilings obtained by allowing the relative offset to range over all values in one period that preserve unilaterality and equitransitivity form a \textbf{sliding family}. The admissible parameter domain need not be connected. The same construction obtained by an isometry of the whole plane or a reparameterization is counted only once, and distinct sliding families may intersect.}

\rev{A two-parameter side-length family in this paper includes the overall scale; after scaling is factored out, it is described by a single ratio parameter. An isolated ratio is an additional side-length ratio that does not belong to any of the listed two-parameter families.}

\begin{figure}[!htbp]\centering
\begin{tikzpicture}[x=.78cm,y=.78cm,line width=.45pt]
  \begin{scope}
    \fill[tileb] (-1,0) rectangle (0,1);
    \fill[tilea] (-1,-1) rectangle (1,-.001);
    \draw (-1,0)--(1,0) (0,0)--(0,1);
    \fill (0,0) circle (1.5pt);
    \node at (0,-1.35) {(a) Half-vertex};
  \end{scope}
  \begin{scope}[xshift=4.6cm]
    \fill[tileb] (-1,0) rectangle (0,1);
    \fill[tileb] (0,-1) rectangle (1,0);
    \draw (-1,0)--(1,0) (0,-1)--(0,1);
    \fill (0,0) circle (1.5pt);
    \node at (0,-1.35) {(b) Full vertex};
  \end{scope}
  \begin{scope}[xshift=9.2cm]
    \filldraw[fill=tilec] (-.6,-.6) rectangle (.6,.6);
    \draw[-{Stealth[length=1.5mm]}] (.6,.6)--(1.1,.6);
    \draw[-{Stealth[length=1.5mm]}] (.6,-.6)--(.6,-1.1);
    \draw[-{Stealth[length=1.5mm]}] (-.6,-.6)--(-1.1,-.6);
    \draw[-{Stealth[length=1.5mm]}] (-.6,.6)--(-.6,1.1);
    \node at (0,0) {\(Q\)};
    \node at (0,-1.35) {(c) Vortex tile};
  \end{scope}
\end{tikzpicture}
\caption{Half-vertices, full vertices, and vortex tiles}
\label{fig:pre-vertices}
\figexplain{The first two diagrams show only a neighborhood of the vertex. The arrows indicate the directions in which the sides of the vortex tile extend.}
\end{figure}
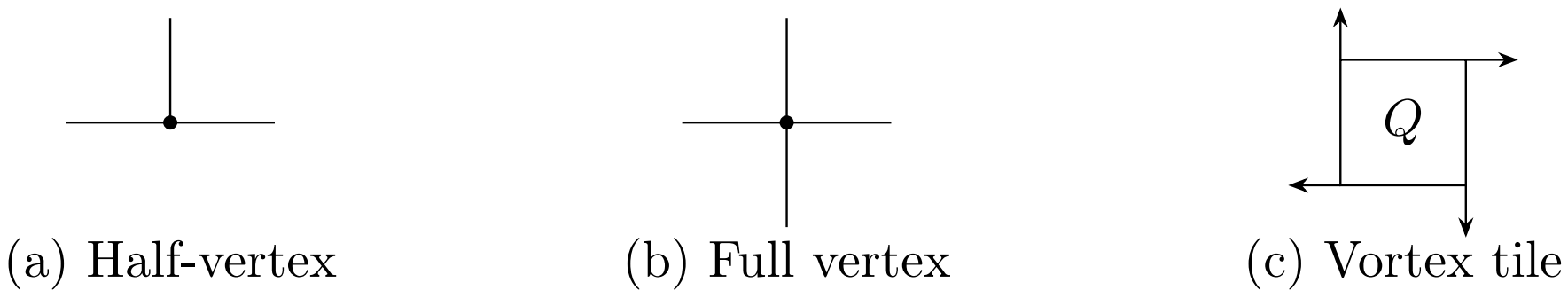

A vertex formed by two tile corners and a point in the relative interior of a side of another tile is called a \textbf{half-vertex}; a vertex formed by four tile corners is called a \textbf{full vertex}. Choose a direction of traversal around a tile. If each of its four sides extends within the tiling skeleton in that direction, but not in the opposite direction, the tile is called a \textbf{vortex tile}, or simply a vortex~\cite{martini,mann}. The two traversal directions give the two senses of rotation; see Figure~\ref{fig:pre-vertices}.

\subsection{Vortices and side-length constraints}
\label{sec:prelim-geometry}

In this subsection, only unilaterality is assumed. A segment has a \textbf{full-edge partition} if it is tiled consecutively by complete sides of tiles lying on the same side of the segment.

The fact that the smallest and second-smallest tiles are vortices has been used in the four-size classification~\cite[Lemma~2.1]{mann}. We establish the following geometric constraints for tilings with finitely many side lengths.

\begin{figure}[!htbp]
\centering
\begin{tikzpicture}[x=.37cm,y=.37cm,line width=.45pt,
  every node/.style={font=\normalsize}]
  \begin{scope}
    \filldraw[fill=tilee!20] (0,0) rectangle (6,6);
    \filldraw[fill=tilec!75] (0,6) rectangle (2.5,8.5);
    \filldraw[fill=tilea!75] (2.5,6) rectangle (4.1,7.6);
    \filldraw[fill=tileb!75] (4.1,6) rectangle (6,7.9);
    \draw[line width=1.1pt] (0,6)--(6,6);
    \node at (3,3) {\(Q\)};
    \node at (1.25,7.25) {\(A\)};
    \node at (3.3,6.8) {\(B\)};
    \node at (5.05,6.95) {\(C\)};
    \node[font=\small] at (3,-.85) {(a) Full-edge partition};
  \end{scope}
  \begin{scope}[xshift=5.5cm]
    \filldraw[fill=tilee!20] (0,0) rectangle (6,6);
    \filldraw[fill=tilec!75] (-1.1,6) rectangle (1.4,8.5);
    \filldraw[fill=tilea!75] (1.4,6) rectangle (2.8,7.4);
    \filldraw[fill=tileb!75] (2.8,6) rectangle (4.4,7.6);
    \filldraw[fill=tiled!65] (4.4,6) rectangle (7.2,8.8);
    \draw[line width=1.1pt] (0,6)--(6,6);
    \node at (3,3) {\(Q\)};
    \node at (.15,7.25) {\(P_1\)};
    \node at (2.1,6.7) {\(P_2\)};
    \node at (3.6,6.8) {\(P_3\)};
    \node at (5.8,7.4) {\(P_4\)};
    \node[font=\small] at (3,-.85) {(b) End and interior neighbors};
  \end{scope}
\end{tikzpicture}
\caption{Full-edge partitions and edge-neighbors}
\label{fig:prelim-edge}
\figexplain{In (a), \(B\) is an interior tile of the partition. In (b), only the first and last tiles can extend beyond the endpoints of the central tile; \(P_2,P_3\) each meet it along a complete side. The thick segment marks one side of the central tile.}
\end{figure}
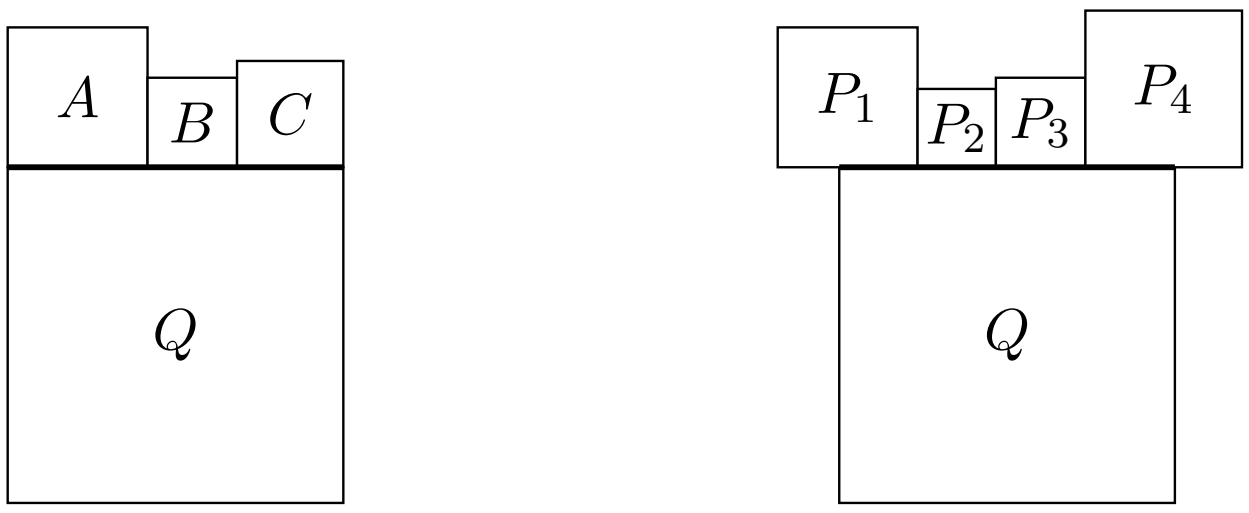

\begin{lemma}\label{lem:full-edge}\label{cor:vortex-threshold}
Every non-vortex tile has a side with a full-edge partition consisting of at least two smaller tiles. Consecutive tiles in the partition have different side lengths, and all tiles other than the first and last are non-vortices. Consequently, every tile with side length less than \(a+b\) is a vortex. In particular, the tiles of the two smallest sizes are vortices.
\end{lemma}
\begin{proof}
Let \(Q\) be the central tile. At each vertex, at least one tile side extends outward. For each side, consider the segments of the tiling skeleton that extend perpendicularly outward from its two endpoints. There are at least four such extensions in total. If each side has at most one, then each side and each vertex has exactly one extension. Their directions follow the same sense of rotation around the four vertices, so \(Q\) is a vortex.

Thus a non-vortex tile has a side from both endpoints of which segments of the tiling skeleton extend perpendicularly outward. These two segments prevent neighboring tiles from extending beyond the endpoints, so the side is tiled by complete sides of its neighbors, as in Figure~\ref{fig:prelim-edge}(a). Unilaterality rules out a single neighbor and ensures that consecutive tiles in the partition have different side lengths. The contact side of an interior tile extends in both directions along the boundary of the central tile, so the interior tile is not a vortex.

The sum of any two distinct side lengths is at least \(a+b\). Hence a non-vortex tile has side length at least \(a+b\).
\end{proof}

\begin{lemma}\label{lem:side-neighbours}
Suppose that a side of a tile of side length \(x\) has \(q\) consecutive edge-neighbors. If \(q\ge2\), then the \(q-2\) interior neighbors are smaller non-vortex tiles, each meeting the central tile along a complete side. Therefore
\[
 (q-2)(a+b)<x,\qquad
 q\le\left\lceil\frac{x}{a+b}\right\rceil+1.
\]
A smallest tile has exactly one edge-neighbor on each side. Tiles of the second and third sizes have at most two edge-neighbors on each side, and tiles of the fourth size have at most three. Moreover, any tile has at most four edge-neighbors whose side lengths are at least its own.
\end{lemma}

\begin{proof}
Both endpoints of the contact side of an interior neighbor lie in the relative interior of the corresponding side of the central tile. Thus the neighbor meets the central tile along a complete side, and this side extends in both directions; see Figure~\ref{fig:prelim-edge}(b). By Lemma~\ref{lem:full-edge}, its side length is at least \(a+b\). The first and last neighbors have positive contact lengths, giving the stated inequalities.

A smallest tile is a vortex, and \rev{the edge-neighbor sharing a corner with it on each side} covers that entire side. Hence it has only one edge-neighbor on each side. If a tile of the second or third size had an interior neighbor, that neighbor would have a smaller size, all such sizes being vortices, a contradiction. An interior neighbor of a tile of the fourth size can only be a non-vortex of the third size. Two such neighbors cannot be consecutive, so there is at most one interior neighbor.

Finally, an edge-neighbor whose side length is at least that of the central tile must extend beyond at least one vertex of the central tile; otherwise unilaterality fails. At most one such neighbor can extend beyond each vertex, so there are at most four in total.
\end{proof}

Full-edge partitions also have the following consequence. If the length of the partitioned segment satisfies \(0<t<a+b\), then the partition consists of a single tile, and hence \(t\) is a side length occurring in the tiling. If \(t=a+b\), then the partition contains at most two tiles; when there are two, their side lengths must be \(a,b\). Indeed, consecutive tiles in the partition have different side lengths, whose sum is at least \(a+b\).

\begin{theorem}\label{thm:all-vortices}
If every tile in a unilateral square tiling with finitely many side lengths is a vortex, then the tiling has exactly two side lengths.
\end{theorem}
\begin{proof}
Choose a maximal horizontal or vertical segment \(I\) in the union of the tile edges, provisionally allowing it to be unbounded. Each tile side contained in \(I\) has exactly one endpoint that is an endpoint of \(I\). Otherwise that side either extends in both directions or extends in neither direction, contradicting the vortex condition.

Therefore \(I\) cannot be a whole line. If \(I\) were a ray, every tile side contained in it would have to meet its endpoint; the upper bound \(M\) on side lengths would then prevent these sides from covering the ray. Thus \(I\) is bounded, with exactly two tiles on each side: a single tile would meet both endpoints of \(I\), whereas three or more tiles would include an interior tile meeting neither endpoint. Both alternatives are impossible.

These four tiles form a four-tile ring, and the sums of their side lengths on the two sides of \(I\) are equal, as in Figure~\ref{fig:prelim-vortex-ring}(a). The subdivision points on the two sides cannot coincide, since they would form a full vertex, contradicting the vortex condition. The senses of rotation alternate around the ring, so diagonally opposite tiles have the same sense of rotation.

Construct a graph \(H\) whose vertices are the tiles by joining, at each half-vertex, the two tiles that contribute corners. Each four-tile ring described above forms a quadrilateral in \(H\). Every pair of edge-neighbors belongs to a four-tile ring, so the connectivity of the tiling adjacency graph implies that \(H\) is connected.

Joining diagonally opposite tiles in each four-tile ring gives a graph \(J\); see Figure~\ref{fig:prelim-vortex-ring}(b). Fix a tile \(Q\), and \rev{label its neighbors in \(H\), in the order of the four corners of \(Q\), by} \(B_0,B_1,B_2,B_3\). Consecutive tiles \(B_i,B_{i+1}\) are diagonally opposite in a four-tile ring, and hence form a closed chain in \(J\), as in Figure~\ref{fig:prelim-vortex-ring}(c). Any two-step path in \(H\) through \(Q\) can therefore be replaced by a path in \(J\). A path in \(H\) between tiles with the same sense of rotation has even length. Thus \(J\) is connected on each of the two sets of tiles with a given sense of rotation.

\rev{Let \(u\) be the side length of \(Q\). In its sense of rotation, let \(t_i\) be the side lengths of its four neighbors in \(H\), and let \(w_i\) be the side lengths of the tiles diagonally opposite \(Q\) in the four four-tile rings.} Equality of the sums on the two sides gives
\[
 u+t_{i+1}=w_i+t_i\qquad(i\bmod4),
\]
Summing yields
\[
 \sum_{i=0}^{3}w_i=4u.
\]

\begin{figure}[!htbp]
\centering
\begin{tikzpicture}[line width=.45pt,every node/.style={font=\normalsize}]
  \begin{scope}[x=.44cm,y=.44cm]
    \filldraw[fill=tilea!75] (0,0) rectangle (3,3);
    \filldraw[fill=tilee!70] (3,0) rectangle (5,2);
    \filldraw[fill=tilee!70] (0,-2) rectangle (2,0);
    \filldraw[fill=tilea!75] (2,-3) rectangle (5,0);
    \draw[line width=1.1pt] (0,0)--(5,0);
    \fill (0,0) circle (1.7pt) (5,0) circle (1.7pt);
    \node at (1.5,1.5) {\(A\)};
    \node at (4,1) {\(B\)};
    \node at (3.5,-1.5) {\(C\)};
    \node at (1,-1) {\(D\)};
    \node[anchor=east] at (-.15,0) {\(I\)};
    \node[font=\small] at (2.5,-4.45) {(a) Four-tile ring along \(I\)};
  \end{scope}
  \begin{scope}[xshift=5.35cm]
    \draw[line width=.75pt] (-1,1)--(1,1)--(1,-1)--(-1,-1)--cycle;
    \draw[dashed,line width=.75pt] (-1,1)--(1,-1) (1,1)--(-1,-1);
    \node[draw,circle,fill=tilea!75,inner sep=1.6pt] at (-1,1) {};
    \node[draw,circle,fill=tilee!70,inner sep=1.6pt] at (1,1) {};
    \node[draw,circle,fill=tilea!75,inner sep=1.6pt] at (1,-1) {};
    \node[draw,circle,fill=tilee!70,inner sep=1.6pt] at (-1,-1) {};
    \node[above left] at (-1,1) {\(A\)};
    \node[above right] at (1,1) {\(B\)};
    \node[below right] at (1,-1) {\(C\)};
    \node[below left] at (-1,-1) {\(D\)};
    \node[font=\small] at (0,-1.958) {(b) Edges of \(H\) and \(J\)};
  \end{scope}
  \begin{scope}[xshift=9.55cm]
    \draw[line width=.75pt] (0,0)--(0,1.2) (0,0)--(1.2,0)
      (0,0)--(0,-1.2) (0,0)--(-1.2,0);
    \draw[dashed,line width=.75pt]
      (0,1.2)--(1.2,0)--(0,-1.2)--(-1.2,0)--cycle;
    \node[draw,circle,fill=tilea!75,inner sep=1.6pt] at (0,0) {};
    \node[draw,circle,fill=tilee!70,inner sep=1.6pt] at (0,1.2) {};
    \node[draw,circle,fill=tilee!70,inner sep=1.6pt] at (1.2,0) {};
    \node[draw,circle,fill=tilee!70,inner sep=1.6pt] at (0,-1.2) {};
    \node[draw,circle,fill=tilee!70,inner sep=1.6pt] at (-1.2,0) {};
    \node[below right] at (0,0) {\(Q\)};
    \node[above] at (0,1.2) {\(B_0\)};
    \node[right] at (1.2,0) {\(B_1\)};
    \node[below] at (0,-1.2) {\(B_2\)};
    \node[left] at (-1.2,0) {\(B_3\)};
    \node[font=\small] at (0,-1.958) {\rev{(c) Closed \(J\)-chain of the \(B_i\)}};
  \end{scope}
\end{tikzpicture}
\caption{Four-tile rings when all tiles are vortices}
\label{fig:prelim-vortex-ring}
\figexplain{Panel (a) shows the four tiles on the two sides of the maximal segment \(I\). In (b) and (c), solid lines are edges of \(H\), and dashed lines are edges of \(J\). \rev{In (b), \(A,C\) have the same sense of rotation, while \(B,D\) have the opposite sense. In (c), all \(B_i\) have the same sense of rotation, opposite to that of \(Q\).}}
\end{figure}
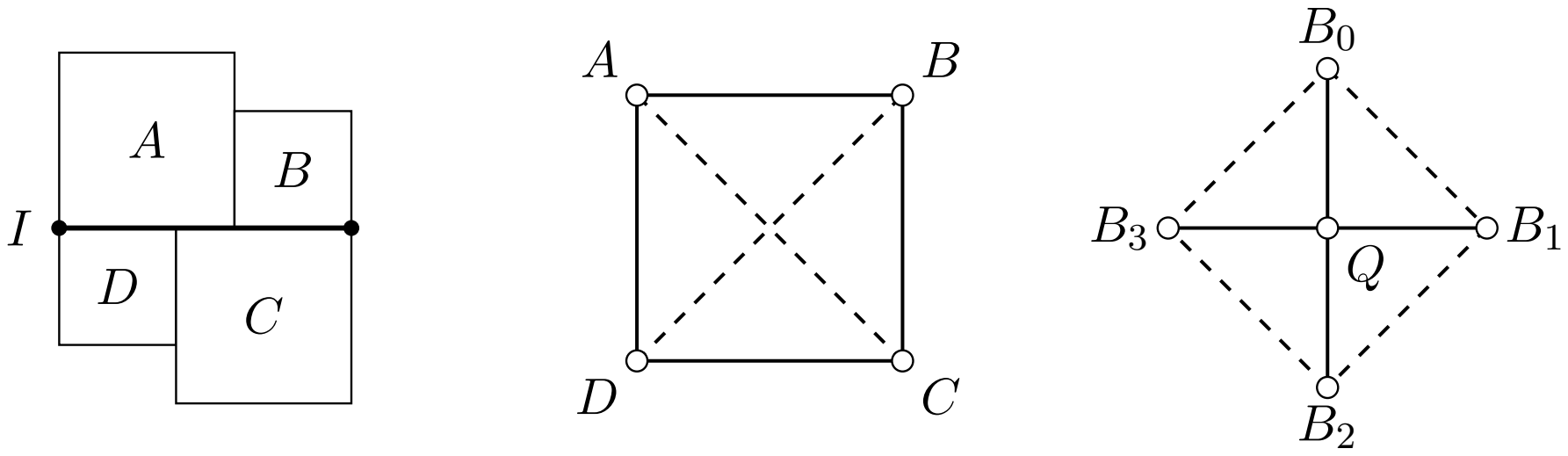

Among the tiles with one sense of rotation, choose one with maximum side length \(U\). Since \(w_i\le U\), the preceding equality forces \(w_i=U\) for every \(i\). Propagating this equality through the connected graph \(J\) shows that all tiles with this sense of rotation have the same size. The same argument applies to the other sense of rotation.

Both senses of rotation occur, and their side lengths must differ. Otherwise, the two tiles contributing corners at a half-vertex would share a complete side, violating unilaterality. The tiling therefore has exactly two side lengths.
\end{proof}

\begingroup\color{black}
\begin{corollary}\label{cor:min-nonvortex}
Suppose that a unilateral square tiling has \(n\ge3\) side lengths
\[
 0<s_1<s_2<\cdots<s_n.
\]
Then the tiling contains a non-vortex tile. Choose a non-vortex tile \(Q\) of minimum side length, and denote its side length by \(s_r\). One side of \(Q\) is tiled exactly by complete sides of two smaller tiles of different sizes. Consequently, there exist indices satisfying
\[
 1\le i<j<r\le n,\qquad s_i+s_j=s_r.
\]
\end{corollary}
\begin{proof}
Theorem~\ref{thm:all-vortices} ensures the existence of a non-vortex tile. By Lemma~\ref{lem:full-edge}, one side of \(Q\) is tiled by complete sides of at least two smaller tiles. If this partition contained three or more tiles, an interior tile would be a smaller non-vortex, contrary to the choice of \(Q\). The partition therefore consists of exactly two tiles, whose sizes differ by unilaterality. This proves the assertion.
\end{proof}
\endgroup

If the tiling is also equitransitive, every \(s_r\)-tile has such a full-edge partition.
\subsection{Adjacency of the two smallest sizes}
\label{sec:small-adjacency}

We now additionally assume equitransitivity. The four-size argument showing that adjacency of the two smallest sizes yields a side-length sum relation appears in~\cite[Lemma~2.2]{mann}. The following argument applies to any finite number of sizes.

\begin{lemma}\label{lem:two-size-closure}
\revcurrent{Let \(a\) be the smallest side length. If there is a side length \(x>a\) such that every edge-neighbor of every \(a\)-tile has side length \(x\), and all \(x\)-tiles are vortices, then the tiling has only the two side lengths \(a,x\).}
\end{lemma}

\begin{figure}[!htbp]\centering
\begin{tikzpicture}[x=.36cm,y=.36cm,line join=miter,font=\small,
  every path/.style={line width=.45pt}]
  \foreach \stage/\offset in {0/0,1/4.45,2/8.9}{
    \begin{scope}[xshift=\offset cm]
      \filldraw[fill=tilee] (0,1) rectangle (3,4);
      \filldraw[fill=tilee] (-3,0) rectangle (0,3);
      \filldraw[fill=tilee] (1,-2) rectangle (4,1);
      \filldraw[fill=tilee] (-2,-3) rectangle (1,0);
      \filldraw[fill=tilea] (0,0) rectangle (1,1);
      \node at (1.5,2.5) {\(Q\)};
      \node at (-1.5,1.5) {\(x\)};
      \node at (2.5,-.6) {\(x\)};
      \node at (-.5,-1.5) {\(x\)};
      \node[font=\footnotesize] at (.5,.5) {\(A_0\)};
      \node at (3.35,.4) {\(*\)};
      \ifnum\stage=0
        \draw[densely dashed] (-1,3) rectangle (0,4);
        \node at (-.5,3.5) {\(a\)};
        \node at (1.5,-3.85) {(a) Initial configuration};
      \else
        \filldraw[fill=tilee] (-1,4) rectangle (2,7);
        \filldraw[fill=tilea] (-1,3) rectangle (0,4);
        \filldraw[fill=tilea] (2,4) rectangle (3,5);
        \node at (.5,5.5) {\(x\)};
        \node[font=\footnotesize] at (-.5,3.5) {\(A_1\)};
        \node[font=\footnotesize] at (2.5,4.5) {\(A_2\)};
        \ifnum\stage=1
          \node at (1.5,-3.85) {(b) Insert \(A_1,A_2\) in order};
        \else
          \filldraw[fill=tilee] (3,2) rectangle (6,5);
          \filldraw[fill=tilea] (3,1) rectangle (4,2);
          \node at (4.5,3.5) {\(x\)};
          \node[font=\footnotesize] at (3.5,1.5) {\(A_3\)};
          \draw[line width=1.1pt] (1,-2) rectangle (4,1);
          \node at (1.5,-3.85) {(c) Closure after inserting \(A_3\)};
        \fi
      \fi
    \end{scope}
  }
\end{tikzpicture}
\caption{Local closure with vortex neighbors of one size}
\label{fig:two-size-closure}
\figexplain{Insert \(A_1,A_2,A_3\) successively along the boundary of \(Q\). The asterisk marks the common neighbor that is both east of \(A_0\) and south of \(A_3\).}
\end{figure}
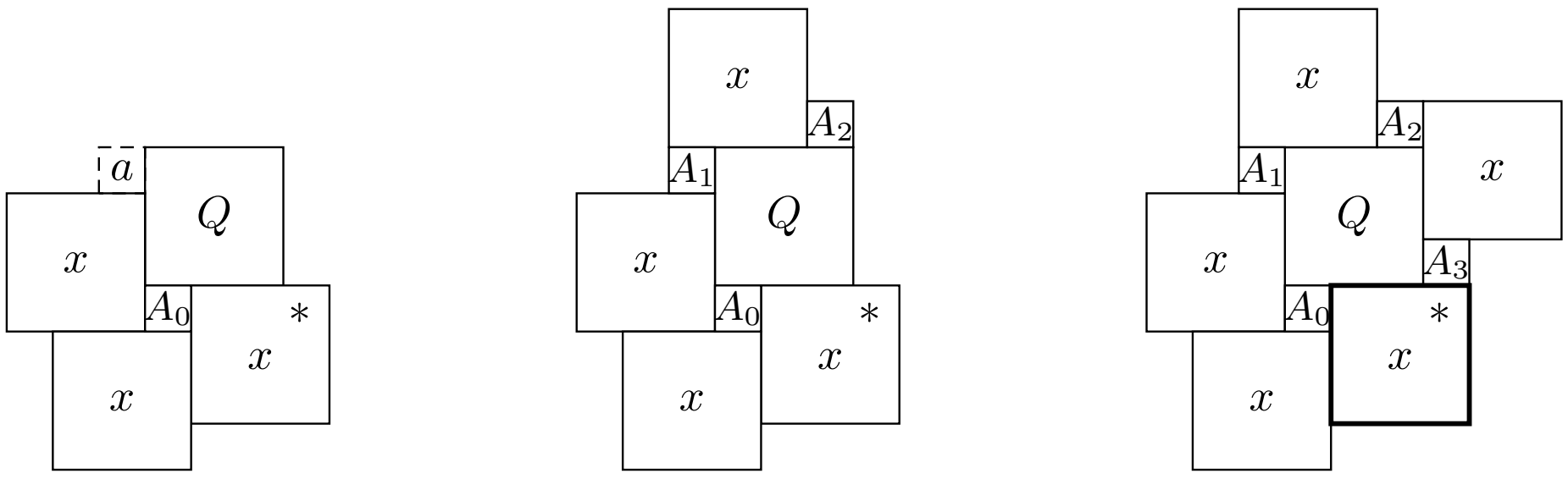

\begin{proof}
Choose a smallest tile \(A_0\), and let \(Q\) be its northern neighbor. After a rotation or reflection, we may assume that \(Q\) and \(A_0\) have aligned left sides. Since \(A_0\) is a vortex, its western neighbor is aligned with its bottom side, and its eastern neighbor with its top side. All these neighbors have side length \(x\); see Figure~\ref{fig:two-size-closure}(a).

The top of \(Q\) lies a distance \(a\) above the top of the western \(x\)-tile, leaving a segment of length \(a\) at the upper end of the west side of \(Q\). The existing neighbors prevent a tile placed there from extending downward, while the vortex condition on \(Q\) requires alignment at the upper corner. Thus this remaining segment can only be filled by a smallest tile \(A_1\).

By assumption, the northern neighbor of \(A_1\) is again an \(x\)-tile. It covers a length \(x-a\) along the north side of \(Q\), and the remaining segment of length \(a\) can likewise only be filled by a smallest tile \(A_2\); see Figure~\ref{fig:two-size-closure}(b). Continuing along the east side of \(Q\), we insert a smallest tile \(A_3\). Its southern neighbor then coincides with the eastern neighbor of \(A_0\), closing the configuration as in Figure~\ref{fig:two-size-closure}(c). Each side of \(Q\) now has exactly one \(a\)-tile and one \(x\)-tile as edge-neighbors.

By equitransitivity, all \(x\)-tiles have this edge-neighbor configuration, while every edge-neighbor of an \(a\)-tile is an \(x\)-tile. These two sizes are therefore closed under edge-adjacency, and connectivity of the adjacency graph excludes any third size.
\end{proof}

\begin{theorem}\label{thm:adjacent-sum}
\revcurrent{Consider a unilateral equitransitive square tiling with at least three side lengths, and let \(a<b\) be the two smallest. If tiles of these two sizes are adjacent, then \(a+b\) is also a side length in the tiling. Moreover, every tile of side length \(a+b\) has a side tiled exactly by complete sides of one \(a\)-tile and one \(b\)-tile.}
\end{theorem}

\begin{proof}
By Lemma~\ref{lem:full-edge}, both \(a\)-tiles and \(b\)-tiles are vortices. Choose adjacent tiles \(A,B\) of sizes \(a,b\), respectively. After a rotation or reflection, assume that \(B\) lies north of \(A\) with their left sides aligned. Let \(q\) be the side length of the western neighbor of \(A\). The vortex condition on \(A\) aligns this neighbor with the bottom of \(A\), and unilaterality gives \(q\ge b\).

If \(q>a+b\), the western neighbor extends beyond the upper-left corner of \(B\), violating the vortex condition on \(B\). If \(q<a+b\), a segment remains at the upper end of the west side of \(B\), with length
\[
 0<a+b-q\le a
\]
The obstruction from the existing neighbors and the vortex condition on \(B\) require a full-edge partition of this segment. Its length can therefore only be \(a\), giving \(q=b\). Thus
\[
 q\in\{b,a+b\}.
\]
The two configurations are shown in Figure~\ref{fig:adjacent-sum}. When \(q=a+b\), one complete side of this neighbor is tiled exactly by complete sides of \(A,B\).

\begin{figure}[!htbp]\centering
\begin{tikzpicture}[x=.65cm,y=.65cm,line join=miter,font=\small]
  \begin{scope}
    \filldraw[fill=tileb,draw=black,line width=.45pt] (-2.5,0) rectangle (0,2.5);
    \filldraw[fill=tileb,draw=black,line width=.45pt] (0,1) rectangle (2.5,3.5);
    \filldraw[fill=tilea,draw=black,line width=.45pt] (0,0) rectangle (1,1);
    \filldraw[fill=tilea,draw=black,line width=.45pt] (-1,2.5) rectangle (0,3.5);
    \node at (-1.25,1.25) {\(q=b\)};
    \node at (1.25,2.25) {\(B\;(b)\)};
    \node[font=\footnotesize] at (.5,.5) {\(A\,(a)\)};
    \node at (-.5,3) {\(a\)};
    \draw[line width=1.1pt] (0,0)--(0,3.5);
    \fill (0,1) circle[radius=1.1pt];
    \node at (0,-.55) {(a) \(q=b\)};
  \end{scope}
  \begin{scope}[xshift=6.1cm]
    \filldraw[fill=tilee,draw=black,line width=.45pt] (-3.5,0) rectangle (0,3.5);
    \filldraw[fill=tileb,draw=black,line width=.45pt] (0,1) rectangle (2.5,3.5);
    \filldraw[fill=tilea,draw=black,line width=.45pt] (0,0) rectangle (1,1);
    \node at (-1.75,1.75) {\(q=a+b\)};
    \node at (1.25,2.25) {\(B\;(b)\)};
    \node[font=\footnotesize] at (.5,.5) {\(A\,(a)\)};
    \draw[line width=1.1pt] (0,0)--(0,3.5);
    \fill (0,1) circle[radius=1.1pt];
    \node at (-.5,-.55) {(b) \(q=a+b\)};
  \end{scope}
\end{tikzpicture}
\caption{Two local configurations for adjacent tiles of the two smallest sizes}
\label{fig:adjacent-sum}
\figexplain{In (a), the remaining segment is filled by one \(a\)-tile. In (b), the thick segment is a complete side of the \(q\)-tile, partitioned by the sides of \(A,B\) into segments of lengths \(a,b\).}
\end{figure}
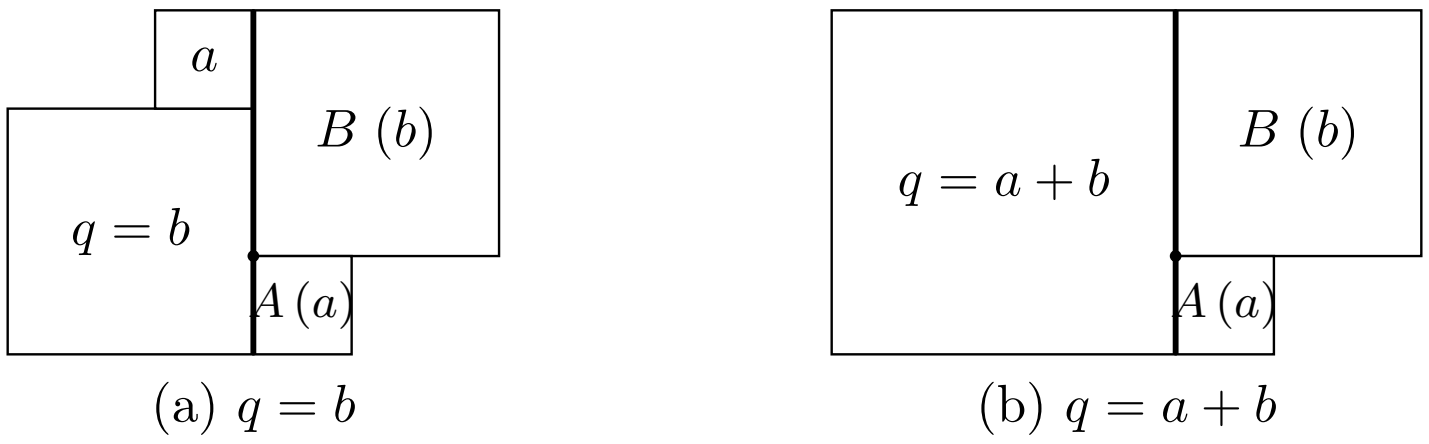

If all four edge-neighbors of \(A\) were \(b\)-tiles, equitransitivity would give this property to every \(a\)-tile. Since every \(b\)-tile is a vortex, Lemma~\ref{lem:two-size-closure} would force the tiling to have only two sizes, \revcurrent{contrary to the assumption of at least three side lengths.}

Thus some, but not all, of the four neighbors of \(A\) are \(b\)-tiles. In the sense of rotation of \(A\), choose a \(b\)-neighbor whose predecessor is not a \(b\)-tile. Applying the preceding local argument shows that this predecessor has side length \(a+b\).

\revcurrent{By equitransitivity, every tile of side length \(a+b\) has this full-edge partition.}
\end{proof}

\begin{corollary}\label{cor:N-vortices}
\revcurrent{If the tiling has at least three side lengths and tiles of the two smallest sizes are not adjacent, then all tiles of the three smallest sizes are vortices.}
\end{corollary}

\begin{proof}
Tiles of the first two sizes are vortices. \revcurrent{If a tile of the third size were not a vortex}, Lemma~\ref{lem:full-edge} would give a full-edge partition of one of its sides by smaller tiles. The partition cannot contain an interior tile, since that would be a smaller non-vortex. It therefore consists of exactly one \(a\)-tile and one \(b\)-tile. These two tiles are adjacent on the same side of the partitioned segment, a contradiction.
\end{proof}
\subsection{Periodicity and counting relations}
\label{sec:pre-counting}

The preceding arguments concern adjacency around a single tile. To compare neighbor counts for different sizes, let \(G\) denote the group of isometries of the plane preserving the entire tiling. \rev{Identify its full translation subgroup with its set of translation vectors, denoted by \(\Lambda\), and call it the full translation lattice. Identifying tiles, and likewise boundary points, that differ by a translation in \(\Lambda\) gives the \textbf{quotient by the full translation group}.}

\begin{proposition}\label{prop:periodicity}
The group \(\Lambda\) is a two-dimensional lattice. Let \(h=|G/\Lambda|\), let \(\kappa_i\) be the order of the stabilizer in \(G\) of an \(s_i\)-tile, and let \(\nu_i\) be the number of translation classes of tiles of this size. Then
\[
h\in\{1,2,4,8\},\qquad
\nu_i=\frac{h}{\kappa_i}\in\{1,2,4,8\},\qquad
n\le\sum_{i=1}^{n}\nu_i\le8n.
\]
If tiles of this size are vortices, then \(\kappa_i\in\{1,2,4\}\).
\end{proposition}
\begin{proof}
The action of the symmetries on directions embeds \(G/\Lambda\) into the symmetry group of a square, so \(h\in\{1,2,4,8\}\).

The centers of distinct tiles are at distance at least \(a\). Thus every nonzero translation preserving the tiling has length at least \(a\), and \(\Lambda\) is discrete. By equitransitivity and finiteness of \(G/\Lambda\), the set of all tile centers is a union of finitely many \(\Lambda\)-orbits. If \(\Lambda\) had rank less than two, these centers would form a finite set or lie on finitely many parallel lines. This contradicts the fact that every point of the plane is within distance \(M/\sqrt2\) of some tile center. Hence \(\Lambda\) is a two-dimensional lattice.

The group \(G/\Lambda\) acts transitively on the translation classes of tiles of a fixed size. A symmetry preserving a translation class can be composed with a suitable translation to fix a representative tile of that class. Since a nonzero translation cannot fix a tile, the two stabilizers have the same order. The orbit--stabilizer theorem gives \(\nu_i=h/\kappa_i\), and the remaining counting statements follow.

If the tile is a vortex, reflection reverses its sense of rotation. Its stabilizer therefore contains only rotations and has order in \(\{1,2,4\}\).
\end{proof}

\rev{These counts refer to the quotient by the full translation group. If a finite-index sublattice of the full translation lattice is used instead, the number of translation classes of tiles can exceed this upper bound.} The stabilizer always means the subgroup of symmetries of the entire tiling that fix the tile.

Let \(K_{ij}\) be the number of edge-neighbors of size \(s_j\) of an \(s_i\)-tile, and let \(q_i=\sum_jK_{ij}\) be its total number of edge-neighbors. By equitransitivity, these numbers are independent of the representative tile.

\begin{proposition}\label{prop:counting}
In the \rev{quotient by the full translation group}, let \(V_3,V_4\) be the numbers of half-vertices and full vertices, respectively. Then
\[
\nu_iK_{ij}=\nu_jK_{ji},\qquad
\sum_{i=1}^{n}\nu_i(q_i-6)=-2V_4.
\]
In particular, if there are no full vertices, the average number of edge-neighbors, weighted by tile counts, is six.
\end{proposition}
\begin{proof}
Counting shared boundary segments between the two sizes from each side gives the first equality.

Let \(F=\sum_i\nu_i\) be the number of tiles and \(B\) the number of shared boundary segments in the \rev{quotient by the full translation group}. Counting tile corners, segment endpoints, and tile boundaries, respectively, gives
\[
4F=2V_3+4V_4,\qquad
2B=3V_3+4V_4,\qquad
\sum_i\nu_iq_i=2B.
\]
Eliminating \(V_3,B\) yields
\[
\sum_i\nu_iq_i=6F-2V_4,
\]
which gives the second equality. Loops, repeated endpoints, and similar incidences in the quotient are counted with their incidence multiplicities.
\end{proof}

\subsection{Side-neighbor constraints for five sizes}
\label{sec:side-row-constraints}

We now apply these adjacency counts to the five-size case. Suppose that the tiling has exactly five side lengths \(0<a<b<c<d<e\), with the corresponding tiles denoted by \(A,B,C,D,E\), respectively. \rev{The edge-neighbors arranged consecutively along one side of a tile form the \emph{side row} of that side.} For convenience, we use side lengths as subscripts in \(\nu_x,\kappa_x,K_{xy}\), with the same meanings as in the preceding subsection.

\begin{lemma}\label{lem:five-side-row}
\revcurrent{Every side row of an \(e\)-tile contains at most five tiles.} If it contains exactly five, then \(c=a+b\); the three interior tiles have side lengths \((c,d,c)\) or \((d,c,d)\), in that order, and both end tiles have side lengths in \(\{a,b,e\}\).
\end{lemma}
\begin{proof}
Suppose that a side row has \(q\) tiles. By Lemma~\ref{lem:side-neighbours}, its interior tiles are smaller non-vortices, so their sizes can only be \(c,d\). Consecutive tiles of equal size would share a complete side, so the interior sizes alternate. \revcurrent{If \(q\ge5\), an interior \(c\)-tile must occur. Since \(a\)-tiles and \(b\)-tiles are vortices, \(c\) is the smallest non-vortex size. The only sizes below \(c\) are \(a,b\), so Corollary~\ref{cor:min-nonvortex} gives \(c=a+b\). By equitransitivity, every \(c\)-tile has a side tiled by complete sides of an \(a\)-tile and a \(b\)-tile.}

First consider three consecutive tiles of sizes \(d,c,d\) in the side row, as in Figure~\ref{fig:side-row-bound}(a). One complete side of the middle \(c\)-tile meets the central \(e\)-tile, and two other complete sides meet the two \(d\)-tiles. Its \(a,b\) partition must therefore lie on the remaining side. Its edge-neighbors have exactly the sizes \(a,b,d,d,e\), and equitransitivity implies that all \(c\)-tiles satisfy
\begin{equation}
 K_{ce}=1,\qquad K_{cd}=2,\qquad \kappa_c=1.
 \label{eq:side-row-c-incidence}
\end{equation}
To justify the last equality, a symmetry fixing this \(c\)-tile must preserve its unique \(e\)-neighbor, and hence the side in contact with \(e\). The only possible nonidentity symmetry is reflection in the midline perpendicular to that side. However, this reflection would interchange the \(a,b\) parts on the opposite side, which is impossible because \(a\ne b\).

In this situation, a symmetry mapping one of two \(c\)-tiles on the same side of an \(e\)-tile to the other must fix their unique \(e\)-neighbor and preserve the side under consideration. It must therefore be reflection in the corresponding midline of the \(e\)-tile. There can be at most two \(c\)-tiles on that side; if there are two, the entire side row is invariant under this reflection.

Furthermore, Propositions~\ref{prop:periodicity} and~\ref{prop:counting}, together with~\eqref{eq:side-row-c-incidence}, give
\[
 \nu_c=h,\qquad \nu_d=\frac{h}{\kappa_d},\qquad
 \nu_cK_{cd}=\nu_dK_{dc},
\]
and hence
\begin{equation}
 K_{dc}=2\kappa_d.
 \label{eq:side-row-d-incidence}
\end{equation}
On the other hand, each side of a \(d\)-tile has at most one \(c\)-neighbor. If there were two, consecutive ones would share a complete side; if they were not consecutive, any interior tile between them could only have size \(c\), again producing consecutive tiles of equal size. Therefore, if an entire side of a \(d\)-tile meets only an \(e\)-tile, then \(K_{dc}\le3\). In view of~\eqref{eq:side-row-d-incidence}, such a \(d\)-tile cannot be fixed by a nonidentity reflection: otherwise \(\kappa_d\ge2\), giving \(K_{dc}\ge4\), a contradiction.

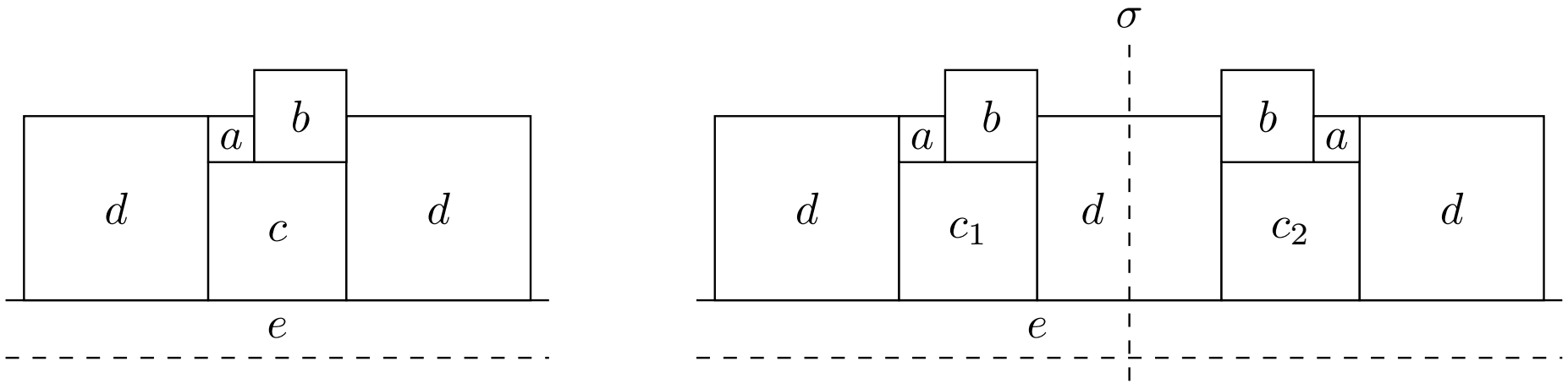
\begin{figure}[!htbp]
\centering
\begin{tikzpicture}[x=.36cm,y=.36cm,line width=.45pt,font=\small]
  \begin{scope}
    \fill[tilee] (-.4,-1.25) rectangle (11.4,0);
    \draw (-.4,0)--(11.4,0);
    \draw[dashed] (-.4,-1.25)--(11.4,-1.25);
    \filldraw[fill=tiled] (0,0) rectangle (4,4);
    \filldraw[fill=tilec] (4,0) rectangle (7,3);
    \filldraw[fill=tiled] (7,0) rectangle (11,4);
    \filldraw[fill=tilea] (4,3) rectangle (5,4);
    \filldraw[fill=tileb] (5,3) rectangle (7,5);
    \node at (2,2) {\(d\)};
    \node at (5.5,1.5) {\(c\)};
    \node at (9,2) {\(d\)};
    \node at (4.5,3.5) {\(a\)};
    \node at (6,4) {\(b\)};
    \node at (5.5,-.6) {\(e\)};
    \node at (5.5,-2.8) {(a) The \(d,c,d\) configuration};
  \end{scope}
  \begin{scope}[xshift=5.4cm]
    \fill[tilee] (-.4,-1.25) rectangle (18.4,0);
    \draw (-.4,0)--(18.4,0);
    \draw[dashed] (-.4,-1.25)--(18.4,-1.25);
    \filldraw[fill=tiled] (0,0) rectangle (4,4);
    \filldraw[fill=tilec] (4,0) rectangle (7,3);
    \filldraw[fill=tiled] (7,0) rectangle (11,4);
    \filldraw[fill=tilec] (11,0) rectangle (14,3);
    \filldraw[fill=tiled] (14,0) rectangle (18,4);
    \filldraw[fill=tilea] (4,3) rectangle (5,4);
    \filldraw[fill=tileb] (5,3) rectangle (7,5);
    \filldraw[fill=tileb] (11,3) rectangle (13,5);
    \filldraw[fill=tilea] (13,3) rectangle (14,4);
    \node at (2,2) {\(d\)};
    \node at (5.5,1.5) {\(c_1\)};
    \node at (8.2,2) {\(d\)};
    \node at (12.5,1.5) {\(c_2\)};
    \node at (16,2) {\(d\)};
    \node at (4.5,3.5) {\(a\)};
    \node at (6,4) {\(b\)};
    \node at (12,4) {\(b\)};
    \node at (13.5,3.5) {\(a\)};
    \node at (7,-.6) {\(e\)};
    \draw[dashed] (9,-1.75)--(9,5.55);
    \node[above] at (9,5.55) {\(\sigma\)};
    \node at (9,-2.8) {(b) Hypothetical reflection fixing the middle \(d\)};
  \end{scope}
\end{tikzpicture}
\caption{Two local configurations in the side-row bound}
\label{fig:side-row-bound}
\figexplain{(a) Consecutive tiles of sizes \(d,c,d\) determine the five edge-neighbors of the middle \(c\)-tile. (b) If the symmetry relating the two \(c\)-tiles fixes the middle \(d\)-tile, the incidence counts contradict \(K_{dc}\le3\). Thus this hypothetical configuration cannot occur. Only a neighborhood of the top side of the central \(e\)-tile is shown. The dashed line is the reflection axis.}
\end{figure}

Now suppose that \(q\ge6\). There are at least four alternating interior tiles, necessarily including \(d,c,d\), so all the preceding conclusions apply. If \(q\ge8\), there are at least three interior \(c\)-tiles, contradicting the bound of two on the same side. If \(q=6\), the interior sequence is \(c,d,c,d\) or \(d,c,d,c\). The two \(c\)-tiles force reflection in the midline, but that reflection interchanges the two middle tiles of different sizes, a contradiction. If \(q=7\), the interior sequence \(c,d,c,d,c\) contains three \(c\)-tiles and has already been excluded. The remaining sequence \(d,c,d,c,d\) forces the middle \(d\)-tile to be fixed by the midline reflection. Since an entire side of this \(d\)-tile meets only the \(e\)-tile, the preceding counting contradiction excludes it; see Figure~\ref{fig:side-row-bound}(b). Hence \(q\le5\).

Finally, suppose that \(q=5\). If the interior sequence is \(c,d,c\), an end tile cannot have size \(c\), since that would give consecutive tiles of equal size. If an end tile had size \(d\), the sequence \(d,c,d\) would occur, and the two interior \(c\)-tiles would force a midline reflection fixing the middle \(d\)-tile, again contradicting the incidence counts. If the interior sequence is \(d,c,d\), an end tile cannot have size \(d\). If an end tile had size \(c\), there would be at least two \(c\)-tiles on the same side, forcing a midline reflection that fixes the middle \(c\)-tile, contrary to \(\kappa_c=1\). Thus both end tiles must have sizes in \(a,b,e\).
\end{proof}

\begin{corollary}\label{cor:side-row-ranges}
\revcurrent{In a unilateral equitransitive square tiling with five side lengths \(0<a<b<c<d<e\), the number of edge-neighbors on each side of a tile of each size satisfies the bounds in Table~\ref{tab:side-row-ranges}.}
\end{corollary}

\begingroup
\setlength{\intextsep}{4pt}
\begin{table}[!htbp]
\centering
\begingroup\color{black}\small
\captionsetup{textfont={color=black},labelfont={color=black},skip=4pt}
\caption{Bounds on the number of edge-neighbors per side for each of the five sizes}
\label{tab:side-row-ranges}
\renewcommand{\arraystretch}{1.06}
\setlength{\tabcolsep}{3pt}
\begin{tabular}{@{}>{\centering\arraybackslash}m{48mm}*{4}{>{\centering\arraybackslash}m{14.5mm}}>{\centering\arraybackslash}m{24mm}@{}}
\toprule
Conditions & \(a\)-tile & \(b\)-tile & \(c\)-tile & \(d\)-tile & \(e\)-tile\\
\midrule
\(a,b\)-tiles adjacent, \(e=a+b\)
 & Exactly 1 & At most 2 & At most 2 & At most 2 & Exactly 2 \\[2pt]
\(a,b\)-tiles adjacent, \(d=a+b\)
 & Exactly 1 & At most 2 & At most 2 & At most 2 & 2 or 3 \\[2pt]
\(a,b\)-tiles adjacent, \(c=a+b\)
 & Exactly 1 & At most 2 & At most 2 & At most 3
 & \begin{tabular}[c]{@{}c@{}}At least 2\\At most 5\end{tabular} \\[2pt]
\(a,b\)-tiles nonadjacent, \(d\)-tiles non-vortices
 & Exactly 1 & Exactly 1 & At most 2 & At most 2 & 2 or 3 \\[2pt]
\(a,b\)-tiles nonadjacent, \(d\)-tiles vortices
 & Exactly 1 & Exactly 1 & At most 2 & At most 2 & Exactly 2 \\
\bottomrule
\end{tabular}
\endgroup
\end{table}
\endgroup

\begin{proof}
Lemma~\ref{lem:side-neighbours} gives the general upper bounds \(1,2,2,3\) for the first four sizes. A largest tile has at least two edge-neighbors on each side, since a unique neighbor would share a complete side with it.

When \(e=a+b\), every smaller tile is a vortex, so no side row can contain a smaller non-vortex as an interior tile. Each side therefore has at most two neighbors. When \(d=a+b\), all \(a,b,c\)-tiles are vortices, so each side of a \(d\)-tile has at most two neighbors. An interior neighbor of an \(e\)-tile can only have size \(d\), and two \(d\)-tiles cannot be consecutive, giving at most three neighbors. When \(c=a+b\), Lemma~\ref{lem:five-side-row} gives the upper bound for the largest tiles.

When \(a\)-tiles and \(b\)-tiles are not adjacent, Corollary~\ref{cor:N-vortices} shows that all \(a,b,c\)-tiles are vortices. Every edge-neighbor of a \(b\)-tile is at least as large as that tile, and \rev{the edge-neighbor sharing a corner with it on each side} covers the entire side. Thus each side has only one neighbor. A side row of a \(d\)-tile cannot have an interior tile, so it has at most two neighbors. If \(d\)-tiles are also vortices, each side of an \(e\)-tile has exactly two neighbors. Otherwise its interior neighbors can only have size \(d\), again giving at most three.
\end{proof}

\begingroup\color{sectionthreerevision}
\section{Corona enumeration and the tiling classification algorithm}
\label{sec:algorithm}

The preceding section established restrictions on tilings arising from adjacency relations, side-row arrangements, and symmetry. We now apply these conditions to corona enumeration, determine the side-length and positional parameters admitted by candidate configurations, and complete the classification through periodic constructions, extension checks, and identification under congruence. The original geometric information is retained throughout the computation, linking the classification of side lengths to that of the corresponding tilings.

\subsection{Branch decomposition and overall procedure}
\label{sec:algorithm-overview}

Following the earlier notation, let the five side lengths be \(0<a<b<c<d<e\), with the corresponding tiles denoted by \(A,B,C,D,E\).

\begin{corollary}[Four-branch decomposition]\label{cor:five-branches}
Every unilateral and equitransitive tiling by squares of five sizes belongs to exactly one of the following four branches:
\[
\begin{array}{ll}
\mathrm E:& A,B\text{ tiles are adjacent, and }e=a+b;\\
\mathrm D:& A,B\text{ tiles are adjacent, and }d=a+b;\\
\mathrm C:& A,B\text{ tiles are adjacent, and }c=a+b;\\
\mathrm N:& A,B\text{ tiles are not adjacent.}
\end{array}
\]
\end{corollary}
\begin{proof}
If \(A,B\) tiles are adjacent, Theorem~\ref{thm:adjacent-sum} in Section~\ref{sec:prelim} implies that \(a+b\) is a side length of the tiling. Since \(a+b>b\), it must equal one of \(c,d,e\); all remaining tilings belong to branch \(N\). The side lengths are strictly increasing, so the four cases are pairwise disjoint.
\end{proof}

Branch membership depends on the actual adjacency relations, so a single set of side lengths may admit tilings in different branches. The program completes coronas incrementally within each branch, applying geometric constraints and compatibility checks during generation. As soon as a partial configuration yields a contradiction, all its subsequent completions are discarded.

Let \(\mathcal X\) denote the corona configuration determined so far and \(\Omega\) its feasible parameter set, subdivided into separately recorded domains when necessary. Algorithm~\ref{alg:classification} gives the core corona enumeration procedure.

\begin{algorithm}[!htbp]
\color{sectionthreerevision}
\captionsetup{font=normalsize,labelfont=bf,labelsep=quad,skip=3pt,textfont={color=sectionthreerevision},labelfont={bf,color=sectionthreerevision}}
\caption{Corona completion and compatibility pruning}
\label{alg:classification}
\begingroup
\linespread{1}\selectfont
\algrenewcommand\alglinenumber[1]{\normalfont\small #1:}
\algrenewcommand\algorithmicindent{1.5em}
\begin{algorithmic}[1]
  \Procedure{Search}{$\mathcal X,\Omega$}
    \State $\Omega\gets\operatorname{Compat}(\mathcal X,\Omega)$
    \State \textbf{if} $\Omega=\varnothing$ \textbf{then return end if}
    \If{$\mathcal X$ is a complete corona system}
      \State Save $(\mathcal X,\Omega)$; \Return
    \EndIf
    \ForAll{$(\mathcal X',\Omega')\in\operatorname{Extend}(\mathcal X,\Omega)$}
      \State \Call{Search}{$\mathcal X',\Omega'$}
    \EndFor
  \EndProcedure
\end{algorithmic}
\endgroup
\end{algorithm}

Here \(\operatorname{Compat}\) propagates compatibility conditions and determines the feasible parameter set, while \(\operatorname{Extend}\) generates admissible completions for the next step and merges duplicate records. The complete corona systems retained at this stage remain local candidates; their realization in tilings of the entire plane and coverage of the classification are checked in subsequent stages.

\subsection{Corona representation and candidate generation}
\label{sec:corona-generation}

The program represents a tile by the quadruple
\[
(i,s_i,x,y)
\]
where \(i\) is its size label, \(s_i\) its side length, and \((x,y)\) the coordinates of its lower-left corner. Corona records retain all edge-neighbors and all tiles meeting only at a corner. Once the coronas of all five sizes have been completed, \(\mathcal X\) forms a complete corona system.

Side lengths and coordinates are expressed as linear forms in a parameter vector \(z\). Each parameter subdomain is described by
\begin{equation}\label{eq:corona-parameter-domain}
Mz=0,\qquad Gz>0,\qquad
\mathbf{s}=(a,b,c,d,e)^{\mathsf T}=Bz.
\end{equation}
Here \(M\) records alignment and matching equations, \(G\) records the strict ordering of side lengths and the order of contacts, and \(B\) gives the side-length expressions. All coefficients are integers or rational numbers. Coincident endpoints and strictly displaced endpoints are assigned separate domains, and distinct subdomains arising from compatibility matching are stored separately.

The main data records are as follows.
\begin{center}
\small
\renewcommand{\arraystretch}{1.12}
\begin{tabular}{@{}>{\centering\arraybackslash}m{26mm}m{\dimexpr\linewidth-26mm-2\tabcolsep\relax}@{}}
\toprule
Record & Stored information\\
\midrule
Corona record & Tile coordinates, corona prototypes, parameter constraints, and provenance\\
Periodic construction record & Parameter domain, tile representatives, period vectors, seam pairings, and symmetry actions\\
Classification record & Provenance correspondences, extension status, congruence relations, and admissible parameter ranges\\
\bottomrule
\end{tabular}
\end{center}

The initial side lengths are expressed in terms of \(a\) and the positive differences between successive side lengths. Where a branch imposes a sum condition, it is used to eliminate one variable. Positional parameters introduced during completion are retained together with the side-length parameters.

Using the side-neighbor constraints in Section~\ref{sec:side-row-constraints}, the program restricts the number and size order of the members of each side row, then determines the positions of neighboring tiles. Aligning a neighbor in an existing corona with the current tile to fix that corona's central tile is called reverse placement. A position is anchored when it is determined by the existing configuration; when continuous positional freedom remains, the corresponding offset parameter is retained.

Branch \(E\) starts with the \(A,B\) coronas and completes \(C,D,E\) in order. Branch \(D\) uses smaller-size coronas to determine candidate positions for \(D\), then completes \(E\). Branch \(C\) treats anchored and open configurations of \(C,D\) separately. Branch \(N\) first refines the compatibility conditions for \(A,B,C\), then continues completion according to whether \(D\) is a vortex.

After combining the four side rows, the program completes the corners and checks disjointness of interiors, side coverage, unilaterality, and adjacency-count conditions. Whenever a tile of a given size occurs in the configuration, the corona prototype for that size is placed there under each of the eight actions of the square symmetry group \(D_4\). The program checks whether the known neighbors can be embedded and adds the coordinate-matching conditions to the parameter domain. Infeasible partial configurations are discarded immediately, and their subsequent completions are not generated.

To reduce repeated enumeration, the program indexes candidates using information such as neighbor and corner counts. For example, when completing an \(E\) corona in branch \(C\), once the first three side rows are fixed, the fourth can be retrieved directly from the remaining counts. Results of identical geometric matches are reused. Candidates at the same stage are merged according to geometric symmetry, equality constraints, and containment of parameter domains, while retaining their provenance.

These filters eliminate invalid combinations before complete corona systems are formed. For the fixed side lengths \(1,2,3,4,5\), for example, the candidate coronas listed by Arrabi et al. give \(5\,888\,580\,947\,340\) quintuples~\cite[Section~5]{arrabi}. Within the same candidate set, the coronas of the two smallest sizes initially form \(39\times70=2730\) pairs. Requiring their adjacency relations to agree and excluding configurations that can produce only two-size tilings leaves \(14\times45\) pairs in the adjacent case and \(24\times24\) pairs in the nonadjacent case, for a total of \(1206\) pairs. This preliminary filter alone eliminates approximately \(56\%\) of the original quintuples, allowing approximately \(3.3\) trillion combinations to bypass subsequent compatibility checks.

A terminal parameter domain is obtained when all five coronas are complete and the compatibility conditions have stabilized. Candidate generation for a branch is complete after all seeds, admissible side-row arrangements, positional states, and admissible corner configurations have been examined.

\subsection{Solving and merging side-length conditions}
\label{sec:length-projection}

For each terminal parameter domain, rational linear elimination first solves the equality constraints, after which parameters that change the side lengths are separated from positional parameters that leave them fixed. Fourier--Motzkin elimination for strict inequalities~\cite{liepins} then eliminates the positional parameters, giving the side-length set admitted by the corona system. The original geometric records and back-substitution relations are retained for the subsequent classification of tilings with fixed side lengths.

All side-length domains obtained in this computation are one- or two-dimensional, with overall scale included in the dimension. A one-dimensional domain is represented by a ray
\[
\mathbf{s}=\lambda W,\qquad \lambda>0;
\]
a two-dimensional domain is represented by an open cone
\[
\mathbf{s}=pU+qV,\qquad p,q>0,
\]
with primitive integer generating vectors.

In presenting the classification, a one-dimensional side-length domain is written as a fixed side-length ratio. A two-dimensional domain is rewritten as a family parameterized by two independent side lengths, together with their admissible range. Usually \(a,b\) serve as parameters; when their ratio is fixed, we use \(a,c\) or \(a,d\) instead.

For candidate domains in the same side-length plane, overall scale is removed and interval unions are computed in a common ratio parameter. Overlapping intervals can be merged. If two open intervals meet only at an endpoint, that endpoint is included only when an actual candidate realizes it. Special ratios within general side-length families retain their provenance, since they may support additional tilings or sliding families.

The four branches yield \(5520\) terminal parameter domains, of which \(9\) are excluded because the edge-adjacency relation between sizes is disconnected. Projecting the remaining \(5511\) domains gives \(4061\) ray records and \(1450\) two-dimensional open-cone records. These records may contain duplicates; merging them gives \(79\) two-parameter side-length families and \(2\) additional fixed ratios.

These results describe the side-length set admitted by the local conditions. The next stage uses periodic constructions and verification over their full domains to check whether the corresponding side-length conditions are sufficient.

\subsection{Searching for and verifying periodic constructions}
\label{sec:period-search}

Periodic construction starts from a candidate corona system. The program chooses an exact rational parameter point in a feasible domain, constructs the corresponding coronas, and expands a local patch. For each tile, it enumerates corona placements compatible with the current patch. If no placement is available, the configuration is contradictory; if several placements are available, all tiles required by every placement are added to the patch, and checking continues.

Expansion uses incremental updates. Each center retains its currently admissible corona placements, and, after a new tile is added, incompatible placements are eliminated using only the new constraints. When the patch stops growing or reaches the size limit for the current search round, periods are sought in the resulting patch. Candidates for which no period has yet been found retain their states and proceed to the subsequent extension and coverage analysis.

Position differences between tiles of the same size with identical complete oriented coronas provide candidate translation vectors. Two linearly independent vectors \(P,Q\) define a candidate period lattice
\[
\Lambda_0=\mathbb ZP+\mathbb ZQ.
\]
Reducing the patch modulo \(\Lambda_0\) and selecting one representative from each translation class gives
\[
\mathcal M=\{T_1,\ldots,T_r\},\qquad
F=\bigcup_{i=1}^{r}T_i.
\]

Once a candidate periodic construction is found, symbolic coordinates are recovered along the expansion process, expressing the positions of the representative tiles and the period vectors as linear forms in the original parameters. Rational parameter points serve to discover constructions; final verification covers the entire construction domain and consists of four checks:
\begin{enumerate}
\setlength{\itemsep}{2pt}
\item Tile interiors are disjoint, and contact segments partition every side completely. Paired seams coincide with opposite orientations after a period translation.
\item The total area of the representative tiles equals the area \(\lvert\det(P,Q)\rvert\) of a fundamental domain of the period lattice.
\item Contacts satisfy unilaterality and the branch conditions, and the reconstructed complete coronas agree with the source coronas.
\item The candidate symmetries preserve the period lattice and the set of tile representatives modulo \(\Lambda_0\); these actions generate a single orbit on tiles of each size.
\end{enumerate}

The first three checks ensure that the period translates of the representative tiles form the required tiling of the entire plane, while the final check verifies equitransitivity. Verified constructions are linked to their source corona records for subsequent coverage checks and identification under congruence.

\subsection{Identifying congruent tilings and determining sliding families}
\label{sec:tiling-equivalence}

For prescribed side lengths or a side-length family, the corresponding conditions are imposed on corona records and periodic constructions, while undetermined positional parameters are retained. One-dimensional domains are partitioned at critical values where contact relations change into open intervals and special points, which are checked separately. Identical complete corona systems are identified under rotations, reflections, and parameter transformations and then share the same subsequent extension analysis.

\noindent\textbf{Extension and coverage by realizations.}
The program constructs the admissible completions and their compatibility relations for neighboring tiles, giving priority to tiles with fewer completion choices. Each new choice is checked for compatibility with the choices already made, and the branch stops at a conflict.

For each surviving joint choice, the program continues checking whether subsequent coronas are forced. If this determines an extension to the entire plane, it yields a corresponding upper bound on realizations; cases that remain undetermined are retained as unresolved records. When several local completions are possible, their subsequent extensions are analyzed separately.

Symmetry constraints required by equitransitivity are also used when necessary. For example, suppose that two tiles of the same size have the same tile as their unique edge-neighbor of a particular size. Any symmetry witnessing equitransitivity that maps one of the two tiles to the other must then fix this common neighbor. Checking whether any of the finitely many symmetries of that neighbor preserves the required local configuration can eliminate further impossible completions.

The surviving local systems are then matched, domain by domain, to verified periodic constructions. Domains with no global realization are discarded. For domains with a realization upper bound, the corresponding constructions must cover all parameters and all surviving extension choices. Coverage by realizations is verified when every candidate has been discarded or fully realized, with no unresolved records or coverage gaps remaining.

\noindent\textbf{Quotient by the full translation group and identification under congruence.}
The program records the tiles, seam pairings, seam directions and lengths, and cyclic orders along tile boundaries. It first searches for additional translations preserving these geometric data, then takes the quotient by the full translation lattice, eliminating duplicates arising from different choices of period lattice and fundamental domain.

To compare two constructions, the program enumerates candidate isomorphisms preserving size labels and boundary cyclic orders, requiring all seams to follow a single action of \(D_4\) on directions. For each candidate isomorphism, it solves the equal-length conditions for corresponding seams and intersects the solution with both parameter ranges. Since seam lengths are affine functions of the parameters, rational linear elimination gives exact congruence relations and identifies additional symmetries of a construction at special parameter values.

\noindent\textbf{Determining sliding families.}
With side lengths fixed, the program determines the admissible range of the remaining positional parameters and reconstructs the actual geometry at values where contact relations change. Edge contacts, corner contacts, unilaterality, and equitransitivity are checked again at endpoints.

These results, together with the strip analysis in Section~\ref{sec:five-classification}, are used to identify sliding families. A single strip-translation construction is counted as one sliding family even if inadmissible parameter values divide its domain into several intervals, whose admissible ranges are listed separately. Strip constructions in different directions are counted separately even when they intersect at a special tiling.

For general side-length families, the special parameters corresponding to contact changes, intersections of constructions, and congruence relations are organized along the side-length ratio range, and tilings are counted separately on each interval and at each special ratio. Tilings with fixed side lengths are identified under congruence. When counting tiling types over the full parameter range, a type occurring in more than one interval is counted only once.

Access information for the program and reproducibility materials is provided at the end of the article.

\par\endgroup

\section{\revcurrent{Supplementary constructions and revised parameter ranges for four-size tilings}}
\label{sec:four-supplement}

\revcurrent{This section presents supplementary four-size constructions and revised parameter ranges obtained by computational enumeration and verification. We first construct periodic tilings with \(d=a+b\), then compare the results with the literature, describing the additional constructions, extensions of parameter ranges, and corresponding counts. The complete classification tables and tiling atlas appear in Appendix~\ref{app:four-tables}.}

\subsection{Periodic constructions with \texorpdfstring{\(d=a+b\)}{d=a+b}}

Let the four side lengths be \(0<a<b<c<d\). In their summary of tilings with adjacent \(a\) and \(b\) tiles, Mann et al. exclude the case \(d=a+b\)~\cite[p.~165]{mann}. Tilings do exist in this case: the local relation \(b+c=a+d\) in Table~4 and Figure~15(b) of their Section~2.1.3 is compatible with \(d=a+b\), and the two equations together give \(c=2a\). For the entire side-length family
\[
 (a,b,c,d)=(a,b,2a,a+b),\qquad 0<a<b<2a
\]
we now construct periodic tilings satisfying this adjacency condition.

\begin{figure}[!htbp]\centering
\adjustbox{width=.90\linewidth}{\input{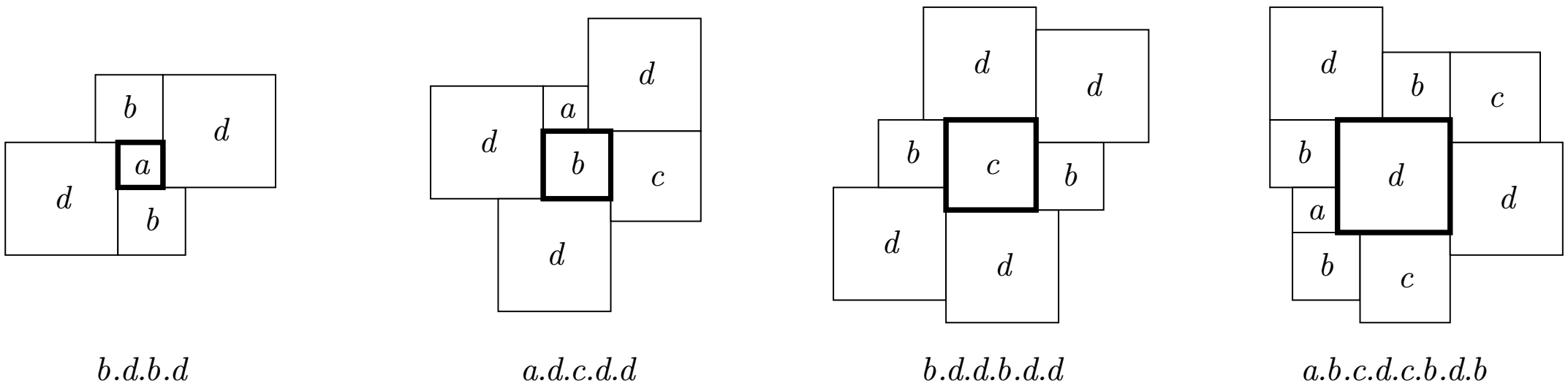}}
\caption{Coronas and signatures for the four sizes. Thick outlines mark the central tiles.}
\label{fig:four-coronas}
\end{figure}

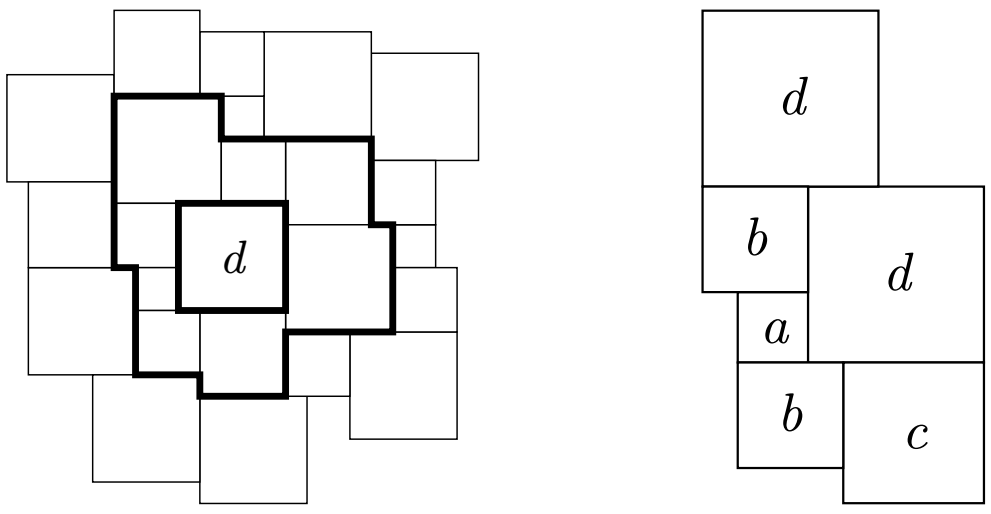
\begin{figure}[!htbp]\centering
\adjustbox{height=34mm}{
\begin{tikzpicture}[x=1bp,y=1bp]
\path[use as bounding box] (0,0) rectangle (84.15,87.81);
\begin{scope}
\clip (0,0) rectangle (84.15,87.81);
\begin{scope}
\path[fill={rgb,1:red,1;green,1;blue,1},fill opacity=1,draw={rgb,1:red,0;green,0;blue,0},draw opacity=1,line width=0.251087bp,line cap=butt,line join=miter,miter limit=10,even odd rule] (20.1074,53.0602) -- (38.4144,53.0602) -- (38.4144,71.3676) -- (20.1074,71.3676) -- cycle;
\path[fill={rgb,1:red,1;green,1;blue,1},fill opacity=1,draw={rgb,1:red,0;green,0;blue,0},draw opacity=1,line width=0.251087bp,line cap=butt,line join=miter,miter limit=10,even odd rule] (38.4145,64.0445) -- (45.73755,64.0445) -- (45.73755,71.36755) -- (38.4145,71.36755) -- cycle;
\path[fill={rgb,1:red,1;green,1;blue,1},fill opacity=1,draw={rgb,1:red,0;green,0;blue,0},draw opacity=1,line width=0.251087bp,line cap=butt,line join=miter,miter limit=10,even odd rule] (49.3988,49.3988) -- (64.0445,49.3988) -- (64.0445,64.0445) -- (49.3988,64.0445) -- cycle;
\path[fill={rgb,1:red,1;green,1;blue,1},fill opacity=1,draw={rgb,1:red,0;green,0;blue,0},draw opacity=1,line width=0.251087bp,line cap=butt,line join=miter,miter limit=10,even odd rule] (67.7063,42.0762) -- (75.02896,42.0762) -- (75.02896,49.39886) -- (67.7063,49.39886) -- cycle;
\path[fill={rgb,1:red,1;green,1;blue,1},fill opacity=1,draw={rgb,1:red,0;green,0;blue,0},draw opacity=1,line width=0.251087bp,line cap=butt,line join=miter,miter limit=10,even odd rule] (64.0445,60.3832) -- (82.3519,60.3832) -- (82.3519,78.6906) -- (64.0445,78.6906) -- cycle;
\path[fill={rgb,1:red,1;green,1;blue,1},fill opacity=1,draw={rgb,1:red,0;green,0;blue,0},draw opacity=1,line width=0.251087bp,line cap=butt,line join=miter,miter limit=10,even odd rule] (60.3832,12.7844) -- (78.6906,12.7844) -- (78.6906,31.0918) -- (60.3832,31.0918) -- cycle;
\path[fill={rgb,1:red,1;green,1;blue,1},fill opacity=1,draw={rgb,1:red,0;green,0;blue,0},draw opacity=1,line width=0.251087bp,line cap=butt,line join=miter,miter limit=10,even odd rule] (38.4145,53.0602) -- (49.3989,53.0602) -- (49.3989,64.0446) -- (38.4145,64.0446) -- cycle;
\path[fill={rgb,1:red,1;green,1;blue,1},fill opacity=1,draw={rgb,1:red,0;green,0;blue,0},draw opacity=1,line width=0.251087bp,line cap=butt,line join=miter,miter limit=10,even odd rule] (64.0445,49.3988) -- (75.0289,49.3988) -- (75.0289,60.3832) -- (64.0445,60.3832) -- cycle;
\path[fill={rgb,1:red,1;green,1;blue,1},fill opacity=1,draw={rgb,1:red,0;green,0;blue,0},draw opacity=1,line width=0.251087bp,line cap=butt,line join=miter,miter limit=10,even odd rule] (49.3988,31.0918) -- (67.7062,31.0918) -- (67.7062,49.3988) -- (49.3988,49.3988) -- cycle;
\path[fill={rgb,1:red,1;green,1;blue,1},fill opacity=1,draw={rgb,1:red,0;green,0;blue,0},draw opacity=1,line width=0.251087bp,line cap=butt,line join=miter,miter limit=10,even odd rule] (67.7063,31.0918) -- (78.6907,31.0918) -- (78.6907,42.0762) -- (67.7063,42.0762) -- cycle;
\path[fill={rgb,1:red,1;green,1;blue,1},fill opacity=1,draw={rgb,1:red,0;green,0;blue,0},draw opacity=1,line width=0.251087bp,line cap=butt,line join=miter,miter limit=10,even odd rule] (1.8,56.7219) -- (20.1074,56.7219) -- (20.1074,75.0289) -- (1.8,75.0289) -- cycle;
\path[fill={rgb,1:red,1;green,1;blue,1},fill opacity=1,draw={rgb,1:red,0;green,0;blue,0},draw opacity=1,line width=0.251087bp,line cap=butt,line join=miter,miter limit=10,even odd rule] (34.7531,1.8) -- (53.0601,1.8) -- (53.0601,20.1074) -- (34.7531,20.1074) -- cycle;
\path[fill={rgb,1:red,1;green,1;blue,1},fill opacity=1,draw={rgb,1:red,0;green,0;blue,0},draw opacity=1,line width=0.251087bp,line cap=butt,line join=miter,miter limit=10,even odd rule] (45.7375,64.0445) -- (64.0445,64.0445) -- (64.0445,82.3519) -- (45.7375,82.3519) -- cycle;
\path[fill={rgb,1:red,1;green,1;blue,1},fill opacity=1,draw={rgb,1:red,0;green,0;blue,0},draw opacity=1,line width=0.251087bp,line cap=butt,line join=miter,miter limit=10,even odd rule] (34.7531,20.1074) -- (49.3988,20.1074) -- (49.3988,34.7531) -- (34.7531,34.7531) -- cycle;
\path[fill={rgb,1:red,1;green,1;blue,1},fill opacity=1,draw={rgb,1:red,0;green,0;blue,0},draw opacity=1,line width=0.251087bp,line cap=butt,line join=miter,miter limit=10,even odd rule] (34.7531,71.3676) -- (45.7375,71.3676) -- (45.7375,82.352) -- (34.7531,82.352) -- cycle;
\path[fill={rgb,1:red,1;green,1;blue,1},fill opacity=1,draw={rgb,1:red,0;green,0;blue,0},draw opacity=1,line width=0.251087bp,line cap=butt,line join=miter,miter limit=10,even odd rule] (5.46133,23.7688) -- (23.76873,23.7688) -- (23.76873,42.0762) -- (5.46133,42.0762) -- cycle;
\path[fill={rgb,1:red,1;green,1;blue,1},fill opacity=1,draw={rgb,1:red,0;green,0;blue,0},draw opacity=1,line width=0.251087bp,line cap=butt,line join=miter,miter limit=10,even odd rule] (5.46133,42.0762) -- (20.10743,42.0762) -- (20.10743,56.7219) -- (5.46133,56.7219) -- cycle;
\path[fill={rgb,1:red,1;green,1;blue,1},fill opacity=1,draw={rgb,1:red,0;green,0;blue,0},draw opacity=1,line width=0.251087bp,line cap=butt,line join=miter,miter limit=10,even odd rule] (20.1074,71.3676) -- (34.7531,71.3676) -- (34.7531,86.0133) -- (20.1074,86.0133) -- cycle;
\path[fill={rgb,1:red,1;green,1;blue,1},fill opacity=1,draw={rgb,1:red,0;green,0;blue,0},draw opacity=1,line width=0.251087bp,line cap=butt,line join=miter,miter limit=10,even odd rule] (20.1074,42.0762) -- (31.0918,42.0762) -- (31.0918,53.0602) -- (20.1074,53.0602) -- cycle;
\path[fill={rgb,1:red,1;green,1;blue,1},fill opacity=1,draw={rgb,1:red,0;green,0;blue,0},draw opacity=1,line width=0.251087bp,line cap=butt,line join=miter,miter limit=10,even odd rule] (49.3988,20.1074) -- (60.3832,20.1074) -- (60.3832,31.0918) -- (49.3988,31.0918) -- cycle;
\path[fill={rgb,1:red,1;green,1;blue,1},fill opacity=1,draw={rgb,1:red,0;green,0;blue,0},draw opacity=1,line width=0.251087bp,line cap=butt,line join=miter,miter limit=10,even odd rule] (23.7688,34.7531) -- (31.09185,34.7531) -- (31.09185,42.07615) -- (23.7688,42.07615) -- cycle;
\path[fill={rgb,1:red,1;green,1;blue,1},fill opacity=1,draw={rgb,1:red,0;green,0;blue,0},draw opacity=1,line width=0.251087bp,line cap=butt,line join=miter,miter limit=10,even odd rule] (16.4457,5.46133) -- (34.7531,5.46133) -- (34.7531,23.76873) -- (16.4457,23.76873) -- cycle;
\path[fill={rgb,1:red,1;green,1;blue,1},fill opacity=1,draw={rgb,1:red,0;green,0;blue,0},draw opacity=1,line width=0.251087bp,line cap=butt,line join=miter,miter limit=10,even odd rule] (23.7688,23.7688) -- (34.7532,23.7688) -- (34.7532,34.7532) -- (23.7688,34.7532) -- cycle;
\path[fill={rgb,1:red,1;green,1;blue,1},fill opacity=1,draw={rgb,1:red,0;green,0;blue,0},draw opacity=1,line width=1.170616bp,line cap=butt,line join=miter,miter limit=10,even odd rule] (31.0918,34.7531) -- (49.3988,34.7531) -- (49.3988,53.0601) -- (31.0918,53.0601) -- cycle;
\begin{scope}
\node[anchor=center,inner sep=0pt,outer sep=0pt,text={rgb,1:red,0;green,0;blue,0},rotate=0,font=\fontsize{8}{8}\selectfont\rmfamily\itshape] at (40.2453,43.9066) {d};
\end{scope}
\path[draw={rgb,1:red,0;green,0;blue,0},draw opacity=1,line width=1.170616bp,line cap=butt,line join=miter,miter limit=10] (20.1074,71.3676) -- (38.4145,71.3676) -- (38.4145,64.0445) -- (64.0445,64.0445) -- (64.0445,49.3988) -- (67.7063,49.3988) -- (67.7063,31.0918) -- (49.3988,31.0918) -- (49.3988,20.1074) -- (34.7531,20.1074) -- (34.7531,23.7688) -- (23.7688,23.7688) -- (23.7688,42.0762) -- (20.1074,42.0762) -- cycle;
\end{scope}
\end{scope}
\end{tikzpicture}}\hspace{12mm}%
\adjustbox{height=34mm}{
\begin{tikzpicture}[x=1bp,y=1bp]
\path[use as bounding box] (0,0) rectangle (50.47,85.62);
\begin{scope}
\clip (0,0) rectangle (50.47,85.62);
\begin{scope}
\path[fill={rgb,1:red,1;green,1;blue,1},fill opacity=1,draw={rgb,1:red,0;green,0;blue,0},draw opacity=1,line width=0.374359bp,line cap=butt,line join=miter,miter limit=10,even odd rule] (7.65859,25.234) -- (19.37539,25.234) -- (19.37539,36.9508) -- (7.65859,36.9508) -- cycle;
\begin{scope}
\node[anchor=base west,inner sep=0pt,outer sep=0pt,text={rgb,1:red,0;green,0;blue,0},rotate=0,font=\fontsize{9.03375}{9.03375}\selectfont\rmfamily\itshape] at (11.2668,28.4824) {a};
\end{scope}
\path[fill={rgb,1:red,1;green,1;blue,1},fill opacity=1,draw={rgb,1:red,0;green,0;blue,0},draw opacity=1,line width=0.374359bp,line cap=butt,line join=miter,miter limit=10,even odd rule] (19.3754,25.234) -- (48.668,25.234) -- (48.668,54.5262) -- (19.3754,54.5262) -- cycle;
\begin{scope}
\node[anchor=base west,inner sep=0pt,outer sep=0pt,text={rgb,1:red,0;green,0;blue,0},rotate=0,font=\fontsize{9.03375}{9.03375}\selectfont\rmfamily\itshape] at (31.7715,37.2703) {d};
\end{scope}
\path[fill={rgb,1:red,1;green,1;blue,1},fill opacity=1,draw={rgb,1:red,0;green,0;blue,0},draw opacity=1,line width=0.374359bp,line cap=butt,line join=miter,miter limit=10,even odd rule] (1.8,54.5262) -- (31.0926,54.5262) -- (31.0926,83.8188) -- (1.8,83.8188) -- cycle;
\begin{scope}
\node[anchor=base west,inner sep=0pt,outer sep=0pt,text={rgb,1:red,0;green,0;blue,0},rotate=0,font=\fontsize{9.03375}{9.03375}\selectfont\rmfamily\itshape] at (14.1961,66.5625) {d};
\end{scope}
\path[fill={rgb,1:red,1;green,1;blue,1},fill opacity=1,draw={rgb,1:red,0;green,0;blue,0},draw opacity=1,line width=0.374359bp,line cap=butt,line join=miter,miter limit=10,even odd rule] (25.234,1.8) -- (48.668,1.8) -- (48.668,25.234) -- (25.234,25.234) -- cycle;
\begin{scope}
\node[anchor=base west,inner sep=0pt,outer sep=0pt,text={rgb,1:red,0;green,0;blue,0},rotate=0,font=\fontsize{9.03375}{9.03375}\selectfont\rmfamily\itshape] at (34.9535,10.907) {c};
\end{scope}
\path[fill={rgb,1:red,1;green,1;blue,1},fill opacity=1,draw={rgb,1:red,0;green,0;blue,0},draw opacity=1,line width=0.374359bp,line cap=butt,line join=miter,miter limit=10,even odd rule] (7.65859,7.65859) -- (25.23399,7.65859) -- (25.23399,25.23399) -- (7.65859,25.23399) -- cycle;
\begin{scope}
\node[anchor=base west,inner sep=0pt,outer sep=0pt,text={rgb,1:red,0;green,0;blue,0},rotate=0,font=\fontsize{9.03375}{9.03375}\selectfont\rmfamily\itshape] at (14.1961,13.8363) {b};
\end{scope}
\path[fill={rgb,1:red,1;green,1;blue,1},fill opacity=1,draw={rgb,1:red,0;green,0;blue,0},draw opacity=1,line width=0.374359bp,line cap=butt,line join=miter,miter limit=10,even odd rule] (1.8,36.9508) -- (19.3754,36.9508) -- (19.3754,54.5262) -- (1.8,54.5262) -- cycle;
\begin{scope}
\node[anchor=base west,inner sep=0pt,outer sep=0pt,text={rgb,1:red,0;green,0;blue,0},rotate=0,font=\fontsize{9.03375}{9.03375}\selectfont\rmfamily\itshape] at (8.33789,43.1285) {b};
\end{scope}
\end{scope}
\end{scope}
\end{tikzpicture}}
\caption{A six-tile fundamental domain (right) extracted from the second-layer configuration (left). The thick outline in the left panel encloses the initial \(d\) corona.}
\label{fig:four-patch}
\end{figure}

Figure~\ref{fig:four-coronas} shows the four coronas and their signatures in the order of the central side lengths \(a,b,c,d\). Starting with the \(d\) corona, we complete the coronas centered at each of its eight neighbors. Identifying common tiles in adjacent coronas gives the second-layer configuration on the left of Figure~\ref{fig:four-patch}.

From the second-layer configuration, select the central \(d\) tile and another \(d\) tile to its upper left, together with one \(a\) tile and two \(b\) tiles on the left and one \(c\) tile directly below. These six tiles form the fundamental domain on the right of Figure~\ref{fig:four-patch}. Taking rightward and upward as the positive coordinate directions, translate this domain by integer combinations of \((a+2b,-3a)\) and \((2a,a+2b)\). The boundaries of neighboring copies match segment by segment, \revcurrent{producing a tiling of the plane.}

Every shared edge segment between tiles of the same size is shorter than their side length, so the tiling is unilateral. A half-turn about the center of the \(a\) tile exchanges the two \(b\) tiles and maps one \(d\) tile to a translate of the other. Together with the period translations, this gives a single symmetry orbit for each size, so the tiling is also equitransitive. \revcurrent{The resulting periodic tiling is No.~38 in Figure~\ref{fig:four-atlas} of the appendix.}

\subsection{\revcurrent{Supplementary results and comparison with the literature}}

\revcurrent{The family labels and atlas numbers below refer to Appendix~\ref{app:four-tables}. Compared with the constructions listed by Mann et al.~\cite[pp.~165--166]{mann}, we add eighteen constructions for general parameters: six, three, two, four, and three tilings in the five side-length families \(\mathcal A,\mathcal B,\mathcal C,\mathcal D,\mathcal E\), respectively. These are atlas Nos.~07--10, 14--15, 22--23, 26, 29--30, 32--33, and 35--39. One further construction occurs at the special side-length ratio \mbox{\(1:3:4:5\)}, shown as No.~61.}

\revcurrent{At \mbox{\(b=2a\)}, the six constructions in family \(\mathcal A\) and the four in family \(\mathcal D\) specialize to \mbox{\(1:2:3:4\)} tilings already listed by Arrabi et al.~\cite[Appendix~A]{arrabi}. Our contribution is to determine their realizations and parameter ranges for general side lengths, and to distinguish the tiling types arising as the parameters vary.}

\revcurrent{We also determine general parameter ranges for atlas Nos.~13, 31, and 34. Mann et al. list the relevant constructions at the special ratios \mbox{\(1:2:3:4\)} and \mbox{\(1:3:4:6\)}~\cite[pp.~165--166]{mann}. Here these are extended, respectively, to \mbox{\(b>2a\)} in family \(\mathcal A\), and to \mbox{\(a<b<2a\)} and \mbox{\(b>2a\)} in family \(\mathcal D\).}

\revcurrent{The relative positions of neighboring tiles must also be retained when comparing constructions. For example, atlas Nos.~26 and 27 have the same cyclic signatures, but their neighbors occupy different positions along the central tile's boundary. The third diagram in the first row on p.~166 of Mann et al. corresponds to No.~27, whereas No.~26 is an additional construction. Comparing cyclic signatures alone therefore does not suffice to identify these tilings.}

\subsection{\revcurrent{Parameter ranges and unified counts}}

\revcurrent{The four-size results involve the six general side-length families in Table~\ref{tab:four-families}. Changing the parameters may alter tile contacts, so the number of tilings at fixed side lengths differs from the total number of types after identifying duplicates over the full parameter range. For example, family \(\mathcal A\) has twelve tilings of the family on each of \mbox{\(a<b<2a\)} and \mbox{\(b>2a\)}, but the constructions in the two intervals are not identical; fifteen distinct types remain over the full parameter range.}

\revcurrent{Tilings at special ratios are counted separately according to their provenance: tilings inherited from general families are not counted again as tilings specific to a special ratio, and sliding families are listed separately. For the side-length ratio \mbox{\(1:2:3:4\)}, we adopt the classification by Arrabi et al. into twenty-four tilings and one sliding family~\cite[Theorem~4.1]{arrabi}. Provenance and counts for the other special ratios are given in Table~\ref{tab:four-special}.}

\revcurrent{Over all admissible side-length parameters, the six general families yield forty-two distinct tilings after duplicates are identified, and nineteen further tilings occur only at special ratios. Together with one sliding family, this gives \mbox{\(42+19+1=62\)} classes. The complete parameter conditions and corresponding tiling diagrams appear in Appendix~\ref{app:four-tables}.}

\section{Classification of five-size tilings}\label{sec:five-classification}
\revcurrent{Following Corollary~\ref{cor:five-branches}, this section presents the computational classification of five-size tilings in the four branches $E,D,C,N$. The enumeration and verification procedure is described in Section~\ref{sec:algorithm}. We select representative constructions to explain their side-length relations, geometric structure, and sliding properties. The complete classification and counting tables, together with the tiling atlases for all branches, appear in Appendix~\ref{app:five-tables}.}

\subsection{Branch \texorpdfstring{$E$}{E}}\label{sec:branch-e}
In branch $E$, the full sides of adjacent $a,b$ tiles partition one side of an $e$ tile, so $e=a+b$. By Theorem~\ref{thm:adjacent-sum}, every $e$ tile has such a side. Lemma~\ref{lem:full-edge} implies that all $a,b,c,d$ tiles are vortices. By Corollary~\ref{cor:side-row-ranges}, each side of an $e$ tile has exactly two edge-neighbors. \revcurrent{The program finds four two-parameter side-length families in branch $E$. We use $\mathcal E_1$ and constructions at the related special ratio to illustrate the side-length relations and periodic constructions.}

\subsubsection{\revblue{Exclusion of sliding families}}
\begin{proposition}\label{prop:rigid}
\revblue{For fixed five side lengths, branch $E$ admits no sliding family.}
\end{proposition}
\begin{proof}
\begingroup\color{black}
If strips slide continuously relative to one another, their common boundary must be a straight fault line parallel to the direction of sliding; otherwise, a boundary segment not parallel to that direction would create a gap or an overlap after displacement.

Every tile meeting the fault line has a full side that extends in both directions, so it is not a vortex. Since all $a,b,c,d$ tiles in branch $E$ are vortices, only $e$ tiles can occur along either side of the fault line. Two consecutive $e$ tiles on the same side would then share a full side, violating unilaterality. Thus branch $E$ admits no sliding family.
\endgroup
\end{proof}

\subsubsection{The side-length family \texorpdfstring{$\mathcal E_1$}{E1} and its tilings}\label{sec:e-construction}
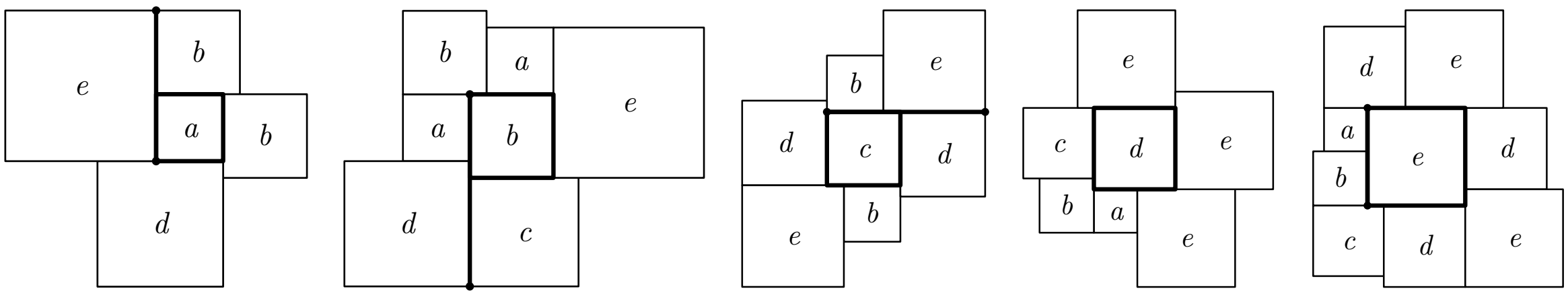
\begin{figure}[!htbp]\centering
\begin{tabular}{@{}c@{\hspace{2mm}}c@{\hspace{2mm}}c@{\hspace{2mm}}c@{\hspace{2mm}}c@{}}
\adjustbox{trim=10bp 1bp 10bp 1bp,clip,height=28mm}{
\begin{tikzpicture}[x=1bp,y=1bp]
\path[use as bounding box] (0,0) rectangle (130,104);
\begin{scope}
\clip (0,0) rectangle (130,104);
\begin{scope}
\path[fill={rgb,1:red,1;green,1;blue,1},fill opacity=1,draw={rgb,1:red,0;green,0;blue,0},draw opacity=1,line width=0.65bp,line cap=butt,line join=round,miter limit=10,even odd rule] (65,47.5) -- (89,47.5) -- (89,71.5) -- (65,71.5) -- cycle;
\begin{scope}
\node[anchor=base west,inner sep=0pt,outer sep=0pt,text={rgb,1:red,0;green,0;blue,0},rotate=0,font=\fontsize{11.04125}{11.04125}\selectfont\rmfamily\itshape] at (74.25,56.2) {a};
\end{scope}
\path[fill={rgb,1:red,1;green,1;blue,1},fill opacity=1,draw={rgb,1:red,0;green,0;blue,0},draw opacity=1,line width=0.65bp,line cap=butt,line join=round,miter limit=10,even odd rule] (65,71.5) -- (95,71.5) -- (95,101.5) -- (65,101.5) -- cycle;
\begin{scope}
\node[anchor=base west,inner sep=0pt,outer sep=0pt,text={rgb,1:red,0;green,0;blue,0},rotate=0,font=\fontsize{11.04125}{11.04125}\selectfont\rmfamily\itshape] at (77.25,83.2) {b};
\end{scope}
\path[fill={rgb,1:red,1;green,1;blue,1},fill opacity=1,draw={rgb,1:red,0;green,0;blue,0},draw opacity=1,line width=0.65bp,line cap=butt,line join=round,miter limit=10,even odd rule] (89,41.5) -- (119,41.5) -- (119,71.5) -- (89,71.5) -- cycle;
\begin{scope}
\node[anchor=base west,inner sep=0pt,outer sep=0pt,text={rgb,1:red,0;green,0;blue,0},rotate=0,font=\fontsize{11.04125}{11.04125}\selectfont\rmfamily\itshape] at (101.25,53.2) {b};
\end{scope}
\path[fill={rgb,1:red,1;green,1;blue,1},fill opacity=1,draw={rgb,1:red,0;green,0;blue,0},draw opacity=1,line width=0.65bp,line cap=butt,line join=round,miter limit=10,even odd rule] (44,2.5) -- (89,2.5) -- (89,47.5) -- (44,47.5) -- cycle;
\begin{scope}
\node[anchor=base west,inner sep=0pt,outer sep=0pt,text={rgb,1:red,0;green,0;blue,0},rotate=0,font=\fontsize{11.04125}{11.04125}\selectfont\rmfamily\itshape] at (63.75,21.7) {d};
\end{scope}
\path[fill={rgb,1:red,1;green,1;blue,1},fill opacity=1,draw={rgb,1:red,0;green,0;blue,0},draw opacity=1,line width=0.65bp,line cap=butt,line join=round,miter limit=10,even odd rule] (11,47.5) -- (65,47.5) -- (65,101.5) -- (11,101.5) -- cycle;
\begin{scope}
\node[anchor=base west,inner sep=0pt,outer sep=0pt,text={rgb,1:red,0;green,0;blue,0},rotate=0,font=\fontsize{11.04125}{11.04125}\selectfont\rmfamily\itshape] at (35.5578,71.2) {e};
\end{scope}
\path[draw={rgb,1:red,0;green,0;blue,0},draw opacity=1,line width=1.546423bp,line cap=butt,line join=round,miter limit=10] (65,47.5) -- (89,47.5) -- (89,71.5) -- (65,71.5) -- cycle;
\path[draw={rgb,1:red,0;green,0;blue,0},draw opacity=1,line width=1.546423bp,line cap=butt,line join=round,miter limit=10] (65,47.5) -- (65,101.5);
\path[fill={rgb,1:red,0;green,0;blue,0},fill opacity=1,even odd rule] (66.5,47.5) .. controls (66.5,48.3285) and (65.8285,49) .. (65,49) .. controls (64.1715,49) and (63.5,48.3285) .. (63.5,47.5) .. controls (63.5,46.6715) and (64.1715,46) .. (65,46) .. controls (65.8285,46) and (66.5,46.6715) .. (66.5,47.5);
\path[fill={rgb,1:red,0;green,0;blue,0},fill opacity=1,even odd rule] (66.5,101.5) .. controls (66.5,102.329) and (65.8285,103) .. (65,103) .. controls (64.1715,103) and (63.5,102.329) .. (63.5,101.5) .. controls (63.5,100.671) and (64.1715,100) .. (65,100) .. controls (65.8285,100) and (66.5,100.671) .. (66.5,101.5);
\end{scope}
\end{scope}
\end{tikzpicture}}&
\adjustbox{trim=1bp 1bp 1bp 1bp,clip,height=28mm}{
\begin{tikzpicture}[x=1bp,y=1bp]
\path[use as bounding box] (0,0) rectangle (135,105);
\begin{scope}
\clip (0,0) rectangle (135,105);
\begin{scope}
\path[fill={rgb,1:red,1;green,1;blue,1},fill opacity=1,draw={rgb,1:red,0;green,0;blue,0},draw opacity=1,line width=0.65bp,line cap=butt,line join=round,miter limit=10,even odd rule] (53.8953,72.1512) -- (78.0812,72.1512) -- (78.0812,96.3371) -- (53.8953,96.3371) -- cycle;
\begin{scope}
\node[anchor=base west,inner sep=0pt,outer sep=0pt,text={rgb,1:red,0;green,0;blue,0},rotate=0,font=\fontsize{11.04125}{11.04125}\selectfont\rmfamily\itshape] at (63.2383,80.9441) {a};
\end{scope}
\path[fill={rgb,1:red,1;green,1;blue,1},fill opacity=1,draw={rgb,1:red,0;green,0;blue,0},draw opacity=1,line width=0.65bp,line cap=butt,line join=round,miter limit=10,even odd rule] (23.6629,47.9652) -- (47.8488,47.9652) -- (47.8488,72.1511) -- (23.6629,72.1511) -- cycle;
\begin{scope}
\node[anchor=base west,inner sep=0pt,outer sep=0pt,text={rgb,1:red,0;green,0;blue,0},rotate=0,font=\fontsize{11.04125}{11.04125}\selectfont\rmfamily\itshape] at (33.0059,56.7582) {a};
\end{scope}
\path[fill={rgb,1:red,1;green,1;blue,1},fill opacity=1,draw={rgb,1:red,0;green,0;blue,0},draw opacity=1,line width=0.65bp,line cap=butt,line join=round,miter limit=10,even odd rule] (47.8488,41.9188) -- (78.0812,41.9188) -- (78.0812,72.1512) -- (47.8488,72.1512) -- cycle;
\begin{scope}
\node[anchor=base west,inner sep=0pt,outer sep=0pt,text={rgb,1:red,0;green,0;blue,0},rotate=0,font=\fontsize{11.04125}{11.04125}\selectfont\rmfamily\itshape] at (60.2152,53.7348) {b};
\end{scope}
\path[fill={rgb,1:red,1;green,1;blue,1},fill opacity=1,draw={rgb,1:red,0;green,0;blue,0},draw opacity=1,line width=0.65bp,line cap=butt,line join=round,miter limit=10,even odd rule] (23.6629,72.1512) -- (53.8953,72.1512) -- (53.8953,102.3836) -- (23.6629,102.3836) -- cycle;
\begin{scope}
\node[anchor=base west,inner sep=0pt,outer sep=0pt,text={rgb,1:red,0;green,0;blue,0},rotate=0,font=\fontsize{11.04125}{11.04125}\selectfont\rmfamily\itshape] at (36.0289,83.9676) {b};
\end{scope}
\path[fill={rgb,1:red,1;green,1;blue,1},fill opacity=1,draw={rgb,1:red,0;green,0;blue,0},draw opacity=1,line width=0.65bp,line cap=butt,line join=round,miter limit=10,even odd rule] (47.8488,2.61641) -- (87.1511,2.61641) -- (87.1511,41.91871) -- (47.8488,41.91871) -- cycle;
\begin{scope}
\node[anchor=base west,inner sep=0pt,outer sep=0pt,text={rgb,1:red,0;green,0;blue,0},rotate=0,font=\fontsize{11.04125}{11.04125}\selectfont\rmfamily\itshape] at (65.0578,18.9676) {c};
\end{scope}
\path[fill={rgb,1:red,1;green,1;blue,1},fill opacity=1,draw={rgb,1:red,0;green,0;blue,0},draw opacity=1,line width=0.65bp,line cap=butt,line join=round,miter limit=10,even odd rule] (2.5,2.61641) -- (47.8488,2.61641) -- (47.8488,47.96521) -- (2.5,47.96521) -- cycle;
\begin{scope}
\node[anchor=base west,inner sep=0pt,outer sep=0pt,text={rgb,1:red,0;green,0;blue,0},rotate=0,font=\fontsize{11.04125}{11.04125}\selectfont\rmfamily\itshape] at (22.4246,21.9906) {d};
\end{scope}
\path[fill={rgb,1:red,1;green,1;blue,1},fill opacity=1,draw={rgb,1:red,0;green,0;blue,0},draw opacity=1,line width=0.65bp,line cap=butt,line join=round,miter limit=10,even odd rule] (78.0813,41.9188) -- (132.5001,41.9188) -- (132.5001,96.3372) -- (78.0813,96.3372) -- cycle;
\begin{scope}
\node[anchor=base west,inner sep=0pt,outer sep=0pt,text={rgb,1:red,0;green,0;blue,0},rotate=0,font=\fontsize{11.04125}{11.04125}\selectfont\rmfamily\itshape] at (102.849,65.8277) {e};
\end{scope}
\path[draw={rgb,1:red,0;green,0;blue,0},draw opacity=1,line width=1.561584bp,line cap=butt,line join=round,miter limit=10] (47.8488,41.9188) -- (78.0812,41.9188) -- (78.0812,72.1512) -- (47.8488,72.1512) -- cycle;
\path[draw={rgb,1:red,0;green,0;blue,0},draw opacity=1,line width=1.561584bp,line cap=butt,line join=round,miter limit=10] (47.8488,72.1512) -- (47.8488,2.61641);
\path[fill={rgb,1:red,0;green,0;blue,0},fill opacity=1,even odd rule] (49.3488,72.1512) .. controls (49.3488,72.9797) and (48.6773,73.6512) .. (47.8488,73.6512) .. controls (47.0203,73.6512) and (46.3488,72.9797) .. (46.3488,72.1512) .. controls (46.3488,71.3227) and (47.0203,70.6512) .. (47.8488,70.6512) .. controls (48.6773,70.6512) and (49.3488,71.3227) .. (49.3488,72.1512);
\path[fill={rgb,1:red,0;green,0;blue,0},fill opacity=1,even odd rule] (49.3488,2.61641) .. controls (49.3488,3.44453) and (48.6773,4.11641) .. (47.8488,4.11641) .. controls (47.0203,4.11641) and (46.3488,3.44453) .. (46.3488,2.61641) .. controls (46.3488,1.78789) and (47.0203,1.11641) .. (47.8488,1.11641) .. controls (48.6773,1.11641) and (49.3488,1.78789) .. (49.3488,2.61641);
\end{scope}
\end{scope}
\end{tikzpicture}}&
\adjustbox{trim=18bp 1bp 18bp 1bp,clip,height=28mm}{
\begin{tikzpicture}[x=1bp,y=1bp]
\path[use as bounding box] (0,0) rectangle (130,109);
\begin{scope}
\clip (0,0) rectangle (130,109);
\begin{scope}
\path[fill={rgb,1:red,1;green,1;blue,1},fill opacity=1,draw={rgb,1:red,0;green,0;blue,0},draw opacity=1,line width=0.65bp,line cap=butt,line join=round,miter limit=10,even odd rule] (57.5715,19.4797) -- (78.7961,19.4797) -- (78.7961,40.7039) -- (57.5715,40.7039) -- cycle;
\begin{scope}
\node[anchor=base west,inner sep=0pt,outer sep=0pt,text={rgb,1:red,0;green,0;blue,0},rotate=0,font=\fontsize{11.04125}{11.04125}\selectfont\rmfamily\itshape] at (65.4336,26.7918) {b};
\end{scope}
\path[fill={rgb,1:red,1;green,1;blue,1},fill opacity=1,draw={rgb,1:red,0;green,0;blue,0},draw opacity=1,line width=0.65bp,line cap=butt,line join=round,miter limit=10,even odd rule] (51.2039,68.2961) -- (72.4285,68.2961) -- (72.4285,89.5203) -- (51.2039,89.5203) -- cycle;
\begin{scope}
\node[anchor=base west,inner sep=0pt,outer sep=0pt,text={rgb,1:red,0;green,0;blue,0},rotate=0,font=\fontsize{11.04125}{11.04125}\selectfont\rmfamily\itshape] at (59.0664,75.6082) {b};
\end{scope}
\path[fill={rgb,1:red,1;green,1;blue,1},fill opacity=1,draw={rgb,1:red,0;green,0;blue,0},draw opacity=1,line width=0.65bp,line cap=butt,line join=round,miter limit=10,even odd rule] (51.2039,40.7039) -- (78.7961,40.7039) -- (78.7961,68.2961) -- (51.2039,68.2961) -- cycle;
\begin{scope}
\node[anchor=base west,inner sep=0pt,outer sep=0pt,text={rgb,1:red,0;green,0;blue,0},rotate=0,font=\fontsize{11.04125}{11.04125}\selectfont\rmfamily\itshape] at (62.5578,51.2) {c};
\end{scope}
\path[fill={rgb,1:red,1;green,1;blue,1},fill opacity=1,draw={rgb,1:red,0;green,0;blue,0},draw opacity=1,line width=0.65bp,line cap=butt,line join=round,miter limit=10,even odd rule] (19.3672,40.7039) -- (51.2039,40.7039) -- (51.2039,72.5406) -- (19.3672,72.5406) -- cycle;
\begin{scope}
\node[anchor=base west,inner sep=0pt,outer sep=0pt,text={rgb,1:red,0;green,0;blue,0},rotate=0,font=\fontsize{11.04125}{11.04125}\selectfont\rmfamily\itshape] at (32.5355,53.3223) {d};
\end{scope}
\path[fill={rgb,1:red,1;green,1;blue,1},fill opacity=1,draw={rgb,1:red,0;green,0;blue,0},draw opacity=1,line width=0.65bp,line cap=butt,line join=round,miter limit=10,even odd rule] (78.7961,36.4594) -- (110.6328,36.4594) -- (110.6328,68.2961) -- (78.7961,68.2961) -- cycle;
\begin{scope}
\node[anchor=base west,inner sep=0pt,outer sep=0pt,text={rgb,1:red,0;green,0;blue,0},rotate=0,font=\fontsize{11.04125}{11.04125}\selectfont\rmfamily\itshape] at (91.9645,49.0777) {d};
\end{scope}
\path[fill={rgb,1:red,1;green,1;blue,1},fill opacity=1,draw={rgb,1:red,0;green,0;blue,0},draw opacity=1,line width=0.65bp,line cap=butt,line join=round,miter limit=10,even odd rule] (19.3672,2.5) -- (57.5715,2.5) -- (57.5715,40.7039) -- (19.3672,40.7039) -- cycle;
\begin{scope}
\node[anchor=base west,inner sep=0pt,outer sep=0pt,text={rgb,1:red,0;green,0;blue,0},rotate=0,font=\fontsize{11.04125}{11.04125}\selectfont\rmfamily\itshape] at (36.0273,18.302) {e};
\end{scope}
\path[fill={rgb,1:red,1;green,1;blue,1},fill opacity=1,draw={rgb,1:red,0;green,0;blue,0},draw opacity=1,line width=0.65bp,line cap=butt,line join=round,miter limit=10,even odd rule] (72.4285,68.2961) -- (110.6328,68.2961) -- (110.6328,106.5) -- (72.4285,106.5) -- cycle;
\begin{scope}
\node[anchor=base west,inner sep=0pt,outer sep=0pt,text={rgb,1:red,0;green,0;blue,0},rotate=0,font=\fontsize{11.04125}{11.04125}\selectfont\rmfamily\itshape] at (89.0887,84.098) {e};
\end{scope}
\path[draw={rgb,1:red,0;green,0;blue,0},draw opacity=1,line width=1.622228bp,line cap=butt,line join=round,miter limit=10] (51.2039,40.7039) -- (78.7961,40.7039) -- (78.7961,68.2961) -- (51.2039,68.2961) -- cycle;
\path[draw={rgb,1:red,0;green,0;blue,0},draw opacity=1,line width=1.622228bp,line cap=butt,line join=round,miter limit=10] (51.2039,68.2961) -- (110.633,68.2961);
\path[fill={rgb,1:red,0;green,0;blue,0},fill opacity=1,even odd rule] (52.7039,68.2961) .. controls (52.7039,69.1242) and (52.0324,69.7961) .. (51.2039,69.7961) .. controls (50.3758,69.7961) and (49.7039,69.1242) .. (49.7039,68.2961) .. controls (49.7039,67.4676) and (50.3758,66.7961) .. (51.2039,66.7961) .. controls (52.0324,66.7961) and (52.7039,67.4676) .. (52.7039,68.2961);
\path[fill={rgb,1:red,0;green,0;blue,0},fill opacity=1,even odd rule] (112.133,68.2961) .. controls (112.133,69.1242) and (111.461,69.7961) .. (110.633,69.7961) .. controls (109.804,69.7961) and (109.133,69.1242) .. (109.133,68.2961) .. controls (109.133,67.4676) and (109.804,66.7961) .. (110.633,66.7961) .. controls (111.461,66.7961) and (112.133,67.4676) .. (112.133,68.2961);
\end{scope}
\end{scope}
\end{tikzpicture}}&
\adjustbox{trim=16bp 2bp 167bp 1bp,clip,height=28mm}{
\begin{tikzpicture}[x=1bp,y=1bp]
\path[use as bounding box] (0,0) rectangle (282,112);
\begin{scope}
\clip (0,0) rectangle (282,112);
\begin{scope}
\path[fill={rgb,1:red,1;green,1;blue,1},fill opacity=1,draw={rgb,1:red,0;green,0;blue,0},draw opacity=1,line width=0.65bp,line cap=butt,line join=round,miter limit=10,even odd rule] (44.7156,24.2844) -- (61.3429,24.2844) -- (61.3429,40.9117) -- (44.7156,40.9117) -- cycle;
\begin{scope}
\node[anchor=base west,inner sep=0pt,outer sep=0pt,text={rgb,1:red,0;green,0;blue,0},rotate=0,font=\fontsize{11.04125}{11.04125}\selectfont\rmfamily\itshape] at (50.2793,29.298) {a};
\end{scope}
\path[fill={rgb,1:red,1;green,1;blue,1},fill opacity=1,draw={rgb,1:red,0;green,0;blue,0},draw opacity=1,line width=0.65bp,line cap=butt,line join=round,miter limit=10,even odd rule] (23.9313,24.2844) -- (44.7157,24.2844) -- (44.7157,45.0688) -- (23.9313,45.0688) -- cycle;
\begin{scope}
\node[anchor=base west,inner sep=0pt,outer sep=0pt,text={rgb,1:red,0;green,0;blue,0},rotate=0,font=\fontsize{11.04125}{11.04125}\selectfont\rmfamily\itshape] at (31.5734,31.3766) {b};
\end{scope}
\path[fill={rgb,1:red,1;green,1;blue,1},fill opacity=1,draw={rgb,1:red,0;green,0;blue,0},draw opacity=1,line width=0.65bp,line cap=butt,line join=round,miter limit=10,even odd rule] (17.6961,45.0688) -- (44.7156,45.0688) -- (44.7156,72.0883) -- (17.6961,72.0883) -- cycle;
\begin{scope}
\node[anchor=base west,inner sep=0pt,outer sep=0pt,text={rgb,1:red,0;green,0;blue,0},rotate=0,font=\fontsize{11.04125}{11.04125}\selectfont\rmfamily\itshape] at (28.7641,55.2785) {c};
\end{scope}
\path[fill={rgb,1:red,1;green,1;blue,1},fill opacity=1,draw={rgb,1:red,0;green,0;blue,0},draw opacity=1,line width=0.65bp,line cap=butt,line join=round,miter limit=10,even odd rule] (44.7156,40.9117) -- (75.8922,40.9117) -- (75.8922,72.0883) -- (44.7156,72.0883) -- cycle;
\begin{scope}
\node[anchor=base west,inner sep=0pt,outer sep=0pt,text={rgb,1:red,0;green,0;blue,0},rotate=0,font=\fontsize{11.04125}{11.04125}\selectfont\rmfamily\itshape] at (57.5539,53.2) {d};
\end{scope}
\path[fill={rgb,1:red,1;green,1;blue,1},fill opacity=1,draw={rgb,1:red,0;green,0;blue,0},draw opacity=1,line width=0.65bp,line cap=butt,line join=round,miter limit=10,even odd rule] (61.343,3.5) -- (98.7551,3.5) -- (98.7551,40.9117) -- (61.343,40.9117) -- cycle;
\begin{scope}
\node[anchor=base west,inner sep=0pt,outer sep=0pt,text={rgb,1:red,0;green,0;blue,0},rotate=0,font=\fontsize{11.04125}{11.04125}\selectfont\rmfamily\itshape] at (77.607,18.9059) {e};
\end{scope}
\path[fill={rgb,1:red,1;green,1;blue,1},fill opacity=1,draw={rgb,1:red,0;green,0;blue,0},draw opacity=1,line width=0.65bp,line cap=butt,line join=round,miter limit=10,even odd rule] (38.4805,72.0883) -- (75.8922,72.0883) -- (75.8922,109.5) -- (38.4805,109.5) -- cycle;
\begin{scope}
\node[anchor=base west,inner sep=0pt,outer sep=0pt,text={rgb,1:red,0;green,0;blue,0},rotate=0,font=\fontsize{11.04125}{11.04125}\selectfont\rmfamily\itshape] at (54.7441,87.4941) {e};
\end{scope}
\path[fill={rgb,1:red,1;green,1;blue,1},fill opacity=1,draw={rgb,1:red,0;green,0;blue,0},draw opacity=1,line width=0.65bp,line cap=butt,line join=round,miter limit=10,even odd rule] (75.8922,40.9117) -- (113.3039,40.9117) -- (113.3039,78.3234) -- (75.8922,78.3234) -- cycle;
\begin{scope}
\node[anchor=base west,inner sep=0pt,outer sep=0pt,text={rgb,1:red,0;green,0;blue,0},rotate=0,font=\fontsize{11.04125}{11.04125}\selectfont\rmfamily\itshape] at (92.1559,56.3176) {e};
\end{scope}
\path[draw={rgb,1:red,0;green,0;blue,0},draw opacity=1,line width=1.65255bp,line cap=butt,line join=round,miter limit=10] (44.7156,40.9117) -- (75.8922,40.9117) -- (75.8922,72.0883) -- (44.7156,72.0883) -- cycle;
\path[fill={rgb,1:red,1;green,1;blue,1},fill opacity=1,draw={rgb,1:red,0;green,0;blue,0},draw opacity=1,line width=0.65bp,line cap=butt,line join=round,miter limit=10,even odd rule] (172.353,55.4609) -- (188.9807,55.4609) -- (188.9807,72.0882) -- (172.353,72.0882) -- cycle;
\begin{scope}
\node[anchor=base west,inner sep=0pt,outer sep=0pt,text={rgb,1:red,0;green,0;blue,0},rotate=0,font=\fontsize{11.04125}{11.04125}\selectfont\rmfamily\itshape] at (177.917,60.4746) {a};
\end{scope}
\path[fill={rgb,1:red,1;green,1;blue,1},fill opacity=1,draw={rgb,1:red,0;green,0;blue,0},draw opacity=1,line width=0.65bp,line cap=butt,line join=round,miter limit=10,even odd rule] (168.196,34.6766) -- (188.9804,34.6766) -- (188.9804,55.461) -- (168.196,55.461) -- cycle;
\begin{scope}
\node[anchor=base west,inner sep=0pt,outer sep=0pt,text={rgb,1:red,0;green,0;blue,0},rotate=0,font=\fontsize{11.04125}{11.04125}\selectfont\rmfamily\itshape] at (175.838,41.7688) {b};
\end{scope}
\path[fill={rgb,1:red,1;green,1;blue,1},fill opacity=1,draw={rgb,1:red,0;green,0;blue,0},draw opacity=1,line width=0.65bp,line cap=butt,line join=round,miter limit=10,even odd rule] (168.196,7.65703) -- (195.2155,7.65703) -- (195.2155,34.67653) -- (168.196,34.67653) -- cycle;
\begin{scope}
\node[anchor=base west,inner sep=0pt,outer sep=0pt,text={rgb,1:red,0;green,0;blue,0},rotate=0,font=\fontsize{11.04125}{11.04125}\selectfont\rmfamily\itshape] at (179.264,17.8668) {c};
\end{scope}
\path[fill={rgb,1:red,1;green,1;blue,1},fill opacity=1,draw={rgb,1:red,0;green,0;blue,0},draw opacity=1,line width=0.65bp,line cap=butt,line join=round,miter limit=10,even odd rule] (195.216,3.5) -- (226.3926,3.5) -- (226.3926,34.6766) -- (195.216,34.6766) -- cycle;
\begin{scope}
\node[anchor=base west,inner sep=0pt,outer sep=0pt,text={rgb,1:red,0;green,0;blue,0},rotate=0,font=\fontsize{11.04125}{11.04125}\selectfont\rmfamily\itshape] at (208.054,15.7883) {d};
\end{scope}
\path[fill={rgb,1:red,1;green,1;blue,1},fill opacity=1,draw={rgb,1:red,0;green,0;blue,0},draw opacity=1,line width=0.65bp,line cap=butt,line join=round,miter limit=10,even odd rule] (172.353,72.0883) -- (203.5296,72.0883) -- (203.5296,103.2649) -- (172.353,103.2649) -- cycle;
\begin{scope}
\node[anchor=base west,inner sep=0pt,outer sep=0pt,text={rgb,1:red,0;green,0;blue,0},rotate=0,font=\fontsize{11.04125}{11.04125}\selectfont\rmfamily\itshape] at (185.191,84.3766) {d};
\end{scope}
\path[fill={rgb,1:red,1;green,1;blue,1},fill opacity=1,draw={rgb,1:red,0;green,0;blue,0},draw opacity=1,line width=0.65bp,line cap=butt,line join=round,miter limit=10,even odd rule] (226.392,40.9117) -- (257.5686,40.9117) -- (257.5686,72.0883) -- (226.392,72.0883) -- cycle;
\begin{scope}
\node[anchor=base west,inner sep=0pt,outer sep=0pt,text={rgb,1:red,0;green,0;blue,0},rotate=0,font=\fontsize{11.04125}{11.04125}\selectfont\rmfamily\itshape] at (239.23,53.2) {d};
\end{scope}
\path[fill={rgb,1:red,1;green,1;blue,1},fill opacity=1,draw={rgb,1:red,0;green,0;blue,0},draw opacity=1,line width=0.65bp,line cap=butt,line join=round,miter limit=10,even odd rule] (188.98,34.6766) -- (226.3917,34.6766) -- (226.3917,72.0883) -- (188.98,72.0883) -- cycle;
\begin{scope}
\node[anchor=base west,inner sep=0pt,outer sep=0pt,text={rgb,1:red,0;green,0;blue,0},rotate=0,font=\fontsize{11.04125}{11.04125}\selectfont\rmfamily\itshape] at (205.244,50.0824) {e};
\end{scope}
\path[fill={rgb,1:red,1;green,1;blue,1},fill opacity=1,draw={rgb,1:red,0;green,0;blue,0},draw opacity=1,line width=0.65bp,line cap=butt,line join=round,miter limit=10,even odd rule] (226.392,3.5) -- (263.8037,3.5) -- (263.8037,40.9117) -- (226.392,40.9117) -- cycle;
\begin{scope}
\node[anchor=base west,inner sep=0pt,outer sep=0pt,text={rgb,1:red,0;green,0;blue,0},rotate=0,font=\fontsize{11.04125}{11.04125}\selectfont\rmfamily\itshape] at (242.656,18.9059) {e};
\end{scope}
\path[fill={rgb,1:red,1;green,1;blue,1},fill opacity=1,draw={rgb,1:red,0;green,0;blue,0},draw opacity=1,line width=0.65bp,line cap=butt,line join=round,miter limit=10,even odd rule] (203.529,72.0883) -- (240.9407,72.0883) -- (240.9407,109.5) -- (203.529,109.5) -- cycle;
\begin{scope}
\node[anchor=base west,inner sep=0pt,outer sep=0pt,text={rgb,1:red,0;green,0;blue,0},rotate=0,font=\fontsize{11.04125}{11.04125}\selectfont\rmfamily\itshape] at (219.793,87.4941) {e};
\end{scope}
\path[draw={rgb,1:red,0;green,0;blue,0},draw opacity=1,line width=1.65255bp,line cap=butt,line join=round,miter limit=10] (188.98,34.6766) -- (226.3917,34.6766) -- (226.3917,72.0883) -- (188.98,72.0883) -- cycle;
\path[draw={rgb,1:red,0;green,0;blue,0},draw opacity=1,line width=1.65255bp,line cap=butt,line join=round,miter limit=10] (188.98,34.6766) -- (188.98,72.0883);
\path[fill={rgb,1:red,0;green,0;blue,0},fill opacity=1,even odd rule] (190.48,34.6766) .. controls (190.48,35.5051) and (189.809,36.1766) .. (188.98,36.1766) .. controls (188.152,36.1766) and (187.48,35.5051) .. (187.48,34.6766) .. controls (187.48,33.848) and (188.152,33.1766) .. (188.98,33.1766) .. controls (189.809,33.1766) and (190.48,33.848) .. (190.48,34.6766);
\path[fill={rgb,1:red,0;green,0;blue,0},fill opacity=1,even odd rule] (190.48,72.0883) .. controls (190.48,72.9168) and (189.809,73.5883) .. (188.98,73.5883) .. controls (188.152,73.5883) and (187.48,72.9168) .. (187.48,72.0883) .. controls (187.48,71.2598) and (188.152,70.5883) .. (188.98,70.5883) .. controls (189.809,70.5883) and (190.48,71.2598) .. (190.48,72.0883);
\end{scope}
\end{scope}
\end{tikzpicture}}&
\adjustbox{trim=166bp 2bp 16bp 1bp,clip,height=28mm}{
\begin{tikzpicture}[x=1bp,y=1bp]
\path[use as bounding box] (0,0) rectangle (282,112);
\begin{scope}
\clip (0,0) rectangle (282,112);
\begin{scope}
\path[fill={rgb,1:red,1;green,1;blue,1},fill opacity=1,draw={rgb,1:red,0;green,0;blue,0},draw opacity=1,line width=0.65bp,line cap=butt,line join=round,miter limit=10,even odd rule] (44.7156,24.2844) -- (61.3429,24.2844) -- (61.3429,40.9117) -- (44.7156,40.9117) -- cycle;
\begin{scope}
\node[anchor=base west,inner sep=0pt,outer sep=0pt,text={rgb,1:red,0;green,0;blue,0},rotate=0,font=\fontsize{11.04125}{11.04125}\selectfont\rmfamily\itshape] at (50.2793,29.298) {a};
\end{scope}
\path[fill={rgb,1:red,1;green,1;blue,1},fill opacity=1,draw={rgb,1:red,0;green,0;blue,0},draw opacity=1,line width=0.65bp,line cap=butt,line join=round,miter limit=10,even odd rule] (23.9313,24.2844) -- (44.7157,24.2844) -- (44.7157,45.0688) -- (23.9313,45.0688) -- cycle;
\begin{scope}
\node[anchor=base west,inner sep=0pt,outer sep=0pt,text={rgb,1:red,0;green,0;blue,0},rotate=0,font=\fontsize{11.04125}{11.04125}\selectfont\rmfamily\itshape] at (31.5734,31.3766) {b};
\end{scope}
\path[fill={rgb,1:red,1;green,1;blue,1},fill opacity=1,draw={rgb,1:red,0;green,0;blue,0},draw opacity=1,line width=0.65bp,line cap=butt,line join=round,miter limit=10,even odd rule] (17.6961,45.0688) -- (44.7156,45.0688) -- (44.7156,72.0883) -- (17.6961,72.0883) -- cycle;
\begin{scope}
\node[anchor=base west,inner sep=0pt,outer sep=0pt,text={rgb,1:red,0;green,0;blue,0},rotate=0,font=\fontsize{11.04125}{11.04125}\selectfont\rmfamily\itshape] at (28.7641,55.2785) {c};
\end{scope}
\path[fill={rgb,1:red,1;green,1;blue,1},fill opacity=1,draw={rgb,1:red,0;green,0;blue,0},draw opacity=1,line width=0.65bp,line cap=butt,line join=round,miter limit=10,even odd rule] (44.7156,40.9117) -- (75.8922,40.9117) -- (75.8922,72.0883) -- (44.7156,72.0883) -- cycle;
\begin{scope}
\node[anchor=base west,inner sep=0pt,outer sep=0pt,text={rgb,1:red,0;green,0;blue,0},rotate=0,font=\fontsize{11.04125}{11.04125}\selectfont\rmfamily\itshape] at (57.5539,53.2) {d};
\end{scope}
\path[fill={rgb,1:red,1;green,1;blue,1},fill opacity=1,draw={rgb,1:red,0;green,0;blue,0},draw opacity=1,line width=0.65bp,line cap=butt,line join=round,miter limit=10,even odd rule] (61.343,3.5) -- (98.7551,3.5) -- (98.7551,40.9117) -- (61.343,40.9117) -- cycle;
\begin{scope}
\node[anchor=base west,inner sep=0pt,outer sep=0pt,text={rgb,1:red,0;green,0;blue,0},rotate=0,font=\fontsize{11.04125}{11.04125}\selectfont\rmfamily\itshape] at (77.607,18.9059) {e};
\end{scope}
\path[fill={rgb,1:red,1;green,1;blue,1},fill opacity=1,draw={rgb,1:red,0;green,0;blue,0},draw opacity=1,line width=0.65bp,line cap=butt,line join=round,miter limit=10,even odd rule] (38.4805,72.0883) -- (75.8922,72.0883) -- (75.8922,109.5) -- (38.4805,109.5) -- cycle;
\begin{scope}
\node[anchor=base west,inner sep=0pt,outer sep=0pt,text={rgb,1:red,0;green,0;blue,0},rotate=0,font=\fontsize{11.04125}{11.04125}\selectfont\rmfamily\itshape] at (54.7441,87.4941) {e};
\end{scope}
\path[fill={rgb,1:red,1;green,1;blue,1},fill opacity=1,draw={rgb,1:red,0;green,0;blue,0},draw opacity=1,line width=0.65bp,line cap=butt,line join=round,miter limit=10,even odd rule] (75.8922,40.9117) -- (113.3039,40.9117) -- (113.3039,78.3234) -- (75.8922,78.3234) -- cycle;
\begin{scope}
\node[anchor=base west,inner sep=0pt,outer sep=0pt,text={rgb,1:red,0;green,0;blue,0},rotate=0,font=\fontsize{11.04125}{11.04125}\selectfont\rmfamily\itshape] at (92.1559,56.3176) {e};
\end{scope}
\path[draw={rgb,1:red,0;green,0;blue,0},draw opacity=1,line width=1.65255bp,line cap=butt,line join=round,miter limit=10] (44.7156,40.9117) -- (75.8922,40.9117) -- (75.8922,72.0883) -- (44.7156,72.0883) -- cycle;
\path[fill={rgb,1:red,1;green,1;blue,1},fill opacity=1,draw={rgb,1:red,0;green,0;blue,0},draw opacity=1,line width=0.65bp,line cap=butt,line join=round,miter limit=10,even odd rule] (172.353,55.4609) -- (188.9807,55.4609) -- (188.9807,72.0882) -- (172.353,72.0882) -- cycle;
\begin{scope}
\node[anchor=base west,inner sep=0pt,outer sep=0pt,text={rgb,1:red,0;green,0;blue,0},rotate=0,font=\fontsize{11.04125}{11.04125}\selectfont\rmfamily\itshape] at (177.917,60.4746) {a};
\end{scope}
\path[fill={rgb,1:red,1;green,1;blue,1},fill opacity=1,draw={rgb,1:red,0;green,0;blue,0},draw opacity=1,line width=0.65bp,line cap=butt,line join=round,miter limit=10,even odd rule] (168.196,34.6766) -- (188.9804,34.6766) -- (188.9804,55.461) -- (168.196,55.461) -- cycle;
\begin{scope}
\node[anchor=base west,inner sep=0pt,outer sep=0pt,text={rgb,1:red,0;green,0;blue,0},rotate=0,font=\fontsize{11.04125}{11.04125}\selectfont\rmfamily\itshape] at (175.838,41.7688) {b};
\end{scope}
\path[fill={rgb,1:red,1;green,1;blue,1},fill opacity=1,draw={rgb,1:red,0;green,0;blue,0},draw opacity=1,line width=0.65bp,line cap=butt,line join=round,miter limit=10,even odd rule] (168.196,7.65703) -- (195.2155,7.65703) -- (195.2155,34.67653) -- (168.196,34.67653) -- cycle;
\begin{scope}
\node[anchor=base west,inner sep=0pt,outer sep=0pt,text={rgb,1:red,0;green,0;blue,0},rotate=0,font=\fontsize{11.04125}{11.04125}\selectfont\rmfamily\itshape] at (179.264,17.8668) {c};
\end{scope}
\path[fill={rgb,1:red,1;green,1;blue,1},fill opacity=1,draw={rgb,1:red,0;green,0;blue,0},draw opacity=1,line width=0.65bp,line cap=butt,line join=round,miter limit=10,even odd rule] (195.216,3.5) -- (226.3926,3.5) -- (226.3926,34.6766) -- (195.216,34.6766) -- cycle;
\begin{scope}
\node[anchor=base west,inner sep=0pt,outer sep=0pt,text={rgb,1:red,0;green,0;blue,0},rotate=0,font=\fontsize{11.04125}{11.04125}\selectfont\rmfamily\itshape] at (208.054,15.7883) {d};
\end{scope}
\path[fill={rgb,1:red,1;green,1;blue,1},fill opacity=1,draw={rgb,1:red,0;green,0;blue,0},draw opacity=1,line width=0.65bp,line cap=butt,line join=round,miter limit=10,even odd rule] (172.353,72.0883) -- (203.5296,72.0883) -- (203.5296,103.2649) -- (172.353,103.2649) -- cycle;
\begin{scope}
\node[anchor=base west,inner sep=0pt,outer sep=0pt,text={rgb,1:red,0;green,0;blue,0},rotate=0,font=\fontsize{11.04125}{11.04125}\selectfont\rmfamily\itshape] at (185.191,84.3766) {d};
\end{scope}
\path[fill={rgb,1:red,1;green,1;blue,1},fill opacity=1,draw={rgb,1:red,0;green,0;blue,0},draw opacity=1,line width=0.65bp,line cap=butt,line join=round,miter limit=10,even odd rule] (226.392,40.9117) -- (257.5686,40.9117) -- (257.5686,72.0883) -- (226.392,72.0883) -- cycle;
\begin{scope}
\node[anchor=base west,inner sep=0pt,outer sep=0pt,text={rgb,1:red,0;green,0;blue,0},rotate=0,font=\fontsize{11.04125}{11.04125}\selectfont\rmfamily\itshape] at (239.23,53.2) {d};
\end{scope}
\path[fill={rgb,1:red,1;green,1;blue,1},fill opacity=1,draw={rgb,1:red,0;green,0;blue,0},draw opacity=1,line width=0.65bp,line cap=butt,line join=round,miter limit=10,even odd rule] (188.98,34.6766) -- (226.3917,34.6766) -- (226.3917,72.0883) -- (188.98,72.0883) -- cycle;
\begin{scope}
\node[anchor=base west,inner sep=0pt,outer sep=0pt,text={rgb,1:red,0;green,0;blue,0},rotate=0,font=\fontsize{11.04125}{11.04125}\selectfont\rmfamily\itshape] at (205.244,50.0824) {e};
\end{scope}
\path[fill={rgb,1:red,1;green,1;blue,1},fill opacity=1,draw={rgb,1:red,0;green,0;blue,0},draw opacity=1,line width=0.65bp,line cap=butt,line join=round,miter limit=10,even odd rule] (226.392,3.5) -- (263.8037,3.5) -- (263.8037,40.9117) -- (226.392,40.9117) -- cycle;
\begin{scope}
\node[anchor=base west,inner sep=0pt,outer sep=0pt,text={rgb,1:red,0;green,0;blue,0},rotate=0,font=\fontsize{11.04125}{11.04125}\selectfont\rmfamily\itshape] at (242.656,18.9059) {e};
\end{scope}
\path[fill={rgb,1:red,1;green,1;blue,1},fill opacity=1,draw={rgb,1:red,0;green,0;blue,0},draw opacity=1,line width=0.65bp,line cap=butt,line join=round,miter limit=10,even odd rule] (203.529,72.0883) -- (240.9407,72.0883) -- (240.9407,109.5) -- (203.529,109.5) -- cycle;
\begin{scope}
\node[anchor=base west,inner sep=0pt,outer sep=0pt,text={rgb,1:red,0;green,0;blue,0},rotate=0,font=\fontsize{11.04125}{11.04125}\selectfont\rmfamily\itshape] at (219.793,87.4941) {e};
\end{scope}
\path[draw={rgb,1:red,0;green,0;blue,0},draw opacity=1,line width=1.65255bp,line cap=butt,line join=round,miter limit=10] (188.98,34.6766) -- (226.3917,34.6766) -- (226.3917,72.0883) -- (188.98,72.0883) -- cycle;
\path[draw={rgb,1:red,0;green,0;blue,0},draw opacity=1,line width=1.65255bp,line cap=butt,line join=round,miter limit=10] (188.98,34.6766) -- (188.98,72.0883);
\path[fill={rgb,1:red,0;green,0;blue,0},fill opacity=1,even odd rule] (190.48,34.6766) .. controls (190.48,35.5051) and (189.809,36.1766) .. (188.98,36.1766) .. controls (188.152,36.1766) and (187.48,35.5051) .. (187.48,34.6766) .. controls (187.48,33.848) and (188.152,33.1766) .. (188.98,33.1766) .. controls (189.809,33.1766) and (190.48,33.848) .. (190.48,34.6766);
\path[fill={rgb,1:red,0;green,0;blue,0},fill opacity=1,even odd rule] (190.48,72.0883) .. controls (190.48,72.9168) and (189.809,73.5883) .. (188.98,73.5883) .. controls (188.152,73.5883) and (187.48,72.9168) .. (187.48,72.0883) .. controls (187.48,71.2598) and (188.152,70.5883) .. (188.98,70.5883) .. controls (189.809,70.5883) and (190.48,71.2598) .. (190.48,72.0883);
\end{scope}
\end{scope}
\end{tikzpicture}}\\
{\small (a) $a$ corona}&{\small (b) $b$ corona}&{\small (c) $c$ corona}&{\small (d) $d$ corona}&{\small (e) $e$ corona}
\end{tabular}
\caption{The corona system for the first construction in $\mathcal E_1$. In (a), the full sides of $a,b$ partition one side of $e$; the aligned edge segments in (b) and (c) give $a+d=b+c$ and $b+e=c+d$, respectively.}
\label{fig:hand-a}\label{fig:hand-b}\label{fig:hand-c}\label{fig:hand-de}
\end{figure}

Since all \(a,b,c,d\) tiles are vortices, a full vertex could only be formed by four \(e\) tiles, contrary to unilaterality. Thus every corona in this branch consists of the central tile and its edge-neighbors. Consider the corona system with the following tuple of signatures:
\[
\big(b.b.d.e\,;\ c.e.a.b.a.d\,;\ d.b.e.d.b.e\,;\ e.e.c.b.a.e\,;\ d.e.d.c.b.a.d.e\big).
\]
Equitransitivity makes the coronas of tiles of the same size congruent. Matching common tiles in adjacent coronas gives Figure~\ref{fig:hand-a}; we now determine the tile positions in order.

\noindent\textbf{The $a$ corona.}
Take an $e$ tile and the $a,b$ tiles whose full sides partition one of its sides, and use the $a$ tile as the center. After an isometry, we may place $e$ to the left of $a$ and $b$ above $a$. The bottom edges of $e,a$ and the top edges of $e,b$ are then aligned. By the vortex property of $a$ and the chosen corona, its right neighbor is another $b$ tile aligned with its top edge, and its bottom neighbor is a $d$ tile aligned with its right edge. The thick line in Figure~\ref{fig:hand-a}(a) gives $e=a+b$.

\noindent\textbf{The $b$ corona.}
Take the $b$ tile to the right of $a$ in Figure~\ref{fig:hand-a}(a) as the center. The tiles $a,d$ on the left and the other $b$ tile to the upper left are already fixed. The candidate $c$ tile is the sole neighbor along the central tile's bottom edge. Since $d$ extends past the central tile's lower-left corner, $c$ can extend only to the right; hence the left edges of $b,c$ are aligned, as in Figure~\ref{fig:hand-b}(b). Measured downward from the common top edge of $a,b$, the two columns have heights $a+d$ and $b+c$.

If $a+d>b+c$, both endpoints of the left side of $c$ lie in the interior of the seam along the left column. If $a+d<b+c$, both endpoints of the right side of $d$ lie in the interior of the seam along the right column. \revcurrent{These cases contradict the vortex properties of $c$ and $d$, respectively.} The two columns therefore have aligned bottom edges, giving
\[
a+d=b+c .
\]

\noindent\textbf{The $c$ corona.}
Consider this $c$ tile. Its top side already meets $b,e$, and the bottom edge of $e$ extends past the upper-right corner of $c$. Its right neighbor $d$ must therefore have its top edge aligned with that of $c$, as in Figure~\ref{fig:hand-c}(c). Measured rightward from the upper-left corner of $c$, the upper row consists of $b,e$ and the lower row of $c,d$. Since $b<c$, the top edge of $d$ already extends to the left along the seam.

\revcurrent{If $b+e>c+d$, the top edge of $d$ extends in both directions, contradicting its vortex property. If $b+e<c+d$, a tile of side length at least $a$ must be placed to the right of $e$, making the upper row at least $b+e+a=2e>c+d$ long, again contradicting the vortex property of $d$. Thus the right edges of $e,d$ are aligned, and}
\[
b+e=c+d .
\]

\noindent\textbf{The $d$ and $e$ coronas.}
Identify the unique $c$ neighbor in the $d$ corona with the $c$ tile already constructed. In the orientation of Figure~\ref{fig:hand-de}(d), $c$ occupies the upper part of the left side of $d$, and a $b$ tile meets the remaining lower segment of length $d-c=b-a$. Along the bottom side of $d$, an $a$ tile is placed first and an $e$ tile meets the remaining segment of length $d-a$; the top and right sides each meet an $e$ tile. Next, take $e$ as the center, place its adjoining $a,b$ tiles on the left, and match the common neighbors already determined. This yields Figure~\ref{fig:hand-de}(e). The $d$ tile at the right end of the bottom side is aligned with the right edge of the central tile, leaving a contact segment of length $e-d=c-b$ for the $c$ tile at the left end.

Solving $e=a+b$, $a+d=b+c$, and $b+e=c+d$ together gives $d=3b/2$ and $c=a+b/2$. Hence $d-c=b-a$ and $c-b=e-d=a-b/2$, so the five side lengths are strictly increasing if and only if $0<a<b<2a$. The resulting side-length family is
\begin{equation}\label{eq:e1}
\mathcal E_1:\qquad (a,b,c,d,e)=\left(a,b,a+\frac b2,\frac{3b}{2},a+b\right),
\qquad 0<a<b<2a .
\end{equation}

\begin{figure}[!htbp]\centering
\adjustbox{trim=92bp 30bp 228bp 14.5bp,clip,height=44mm}{\input{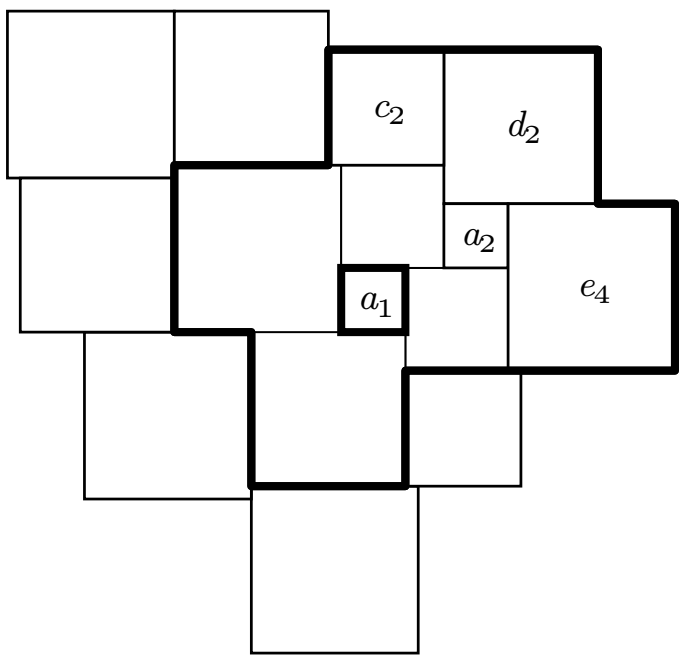}}
\caption{\revcurrent{The local configuration obtained by completing the coronas of the edge-neighbors. The thick line encloses the nine-tile region $F$.}}\label{fig:rings}
\end{figure}

\revcurrent{Choose any set of side lengths in~\eqref{eq:e1}. Starting with $a_1$ and its four edge-neighbors, complete the coronas of these neighbors to obtain the local configuration in Figure~\ref{fig:rings}. Let $F$ be the region formed by the nine tiles enclosed by the thick line: two each of sizes $a,b,d,e$ and one of size $c$.}

\begin{figure}[!htbp]\centering
\adjustbox{trim=127bp 16bp 0bp 0bp,clip,width=.56\linewidth}{\input{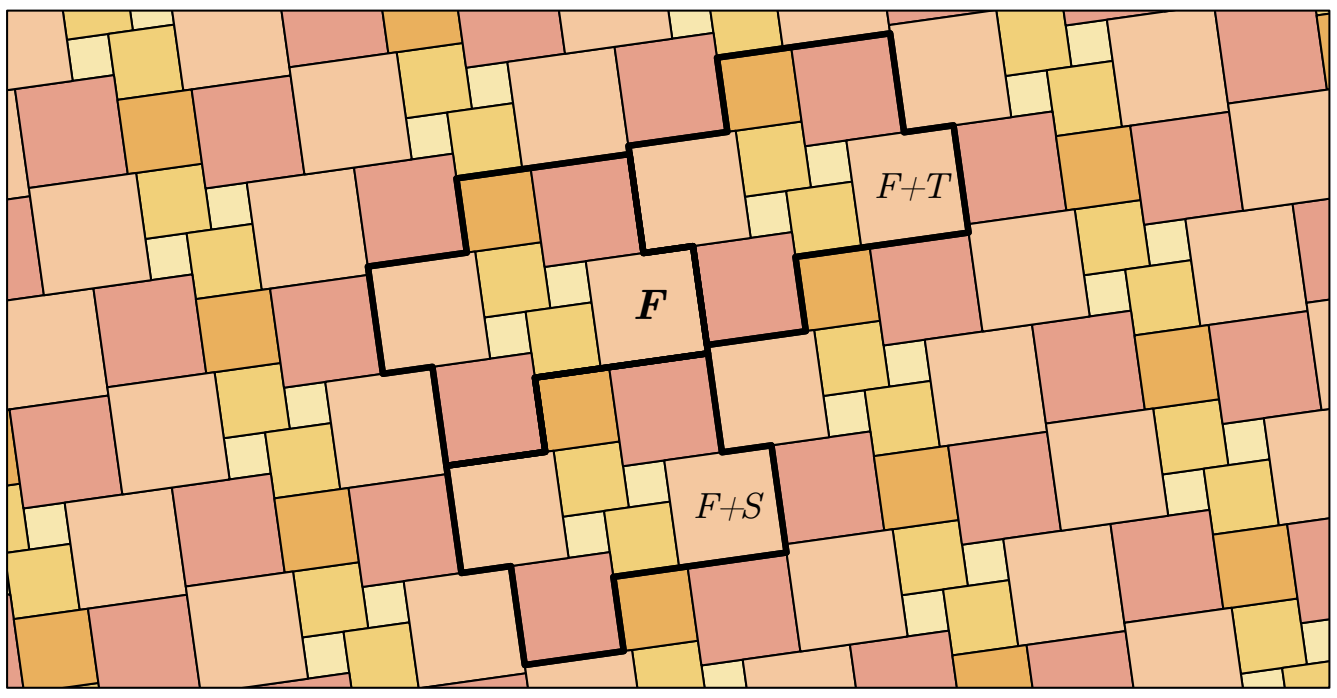}}
\caption{\revcurrent{The first tiling, generated by period translations of $F$. Thick lines mark $F$ and its translates.}}\label{fig:regions}
\end{figure}

\begingroup\color{black}
Continuing the extension using this corona system produces translated copies of $F$. Taking rightward and upward as the positive coordinate directions, the positions of corresponding tiles give two translation vectors
\[
S=\left(2a-\frac b2,-a-\frac{5b}{2}\right),\qquad
T=\left(a+\frac{7b}{2},2a\right).
\]
Write $\Lambda_0=\mathbb ZS+\mathbb ZT$. For every $0<a<b<2a$, the translates of $F$ have pairwise disjoint interiors and $\operatorname{area}(F)=|\det(S,T)|$. These copies therefore cover the plane, yielding the periodic tiling in Figure~\ref{fig:regions}.
\endgroup

\begingroup\color{black}
Every common edge segment between adjacent tiles of the same size is shorter than their side length, so the tiling is unilateral. The half-turn about the center of $c_2$ fixes $c_2$ and maps each representative of sizes $a,b,d,e$ to a period translate of the other representative of the same size. Together, this half-turn and the period translations act transitively on all tiles of each size, so the tiling is equitransitive.

The same side-length family admits two further periodic constructions, and all three are valid throughout $0<a<b<2a$. Their $a$ corona signatures are, respectively,
\[
b.b.d.e,\qquad b.d.d.e,\qquad b.d.e.e.
\]
The repeated sizes in these three signatures are $b,d,e$, respectively, so the corresponding tilings are pairwise noncongruent. Computational enumeration followed by identification under congruence shows that, for any fixed side lengths in $\mathcal E_1$ satisfying $3b\ne4a$, these are exactly the three tilings in branch $E$.
\endgroup

\subsubsection{Two additional tilings at the special ratio \texorpdfstring{$3:4:5:6:7$}{3:4:5:6:7}}\label{sec:e-special}
\begingroup\color{black}
When $3b=4a$, the preceding three tilings remain valid. There is also one tiling from the side-length family $\mathcal E_2$ and one tiling that exists only at this ratio.

\noindent\textbf{The additional tiling from $\mathcal E_2$.}
Consider another corona system with the following tuple of signatures:
\[
 \big(b.e.b.e\,;\ e.d.d.e.a\,;\ d.e.d.e\,;\ c.e.e.b.d.b.e\,;\ e.d.c.d.b.a.b.d\big).
\]
Match the common tiles in adjacent coronas. In Figure~\ref{fig:e2row}(a), measured downward from the upper-left corner of the central $b$ tile, the left column consists of $a,e$ and the right column of $b,d$, and their bottom edges are aligned. In Figure~\ref{fig:e2row}(b), measured upward from the lower-left corner of the central $d$ tile, the left column consists of $b,e$ and the right column of $d,c$, and their top edges are aligned. Hence
\[
a+e=b+d,\qquad c+d=b+e.
\]

\begin{figure}[!htbp]
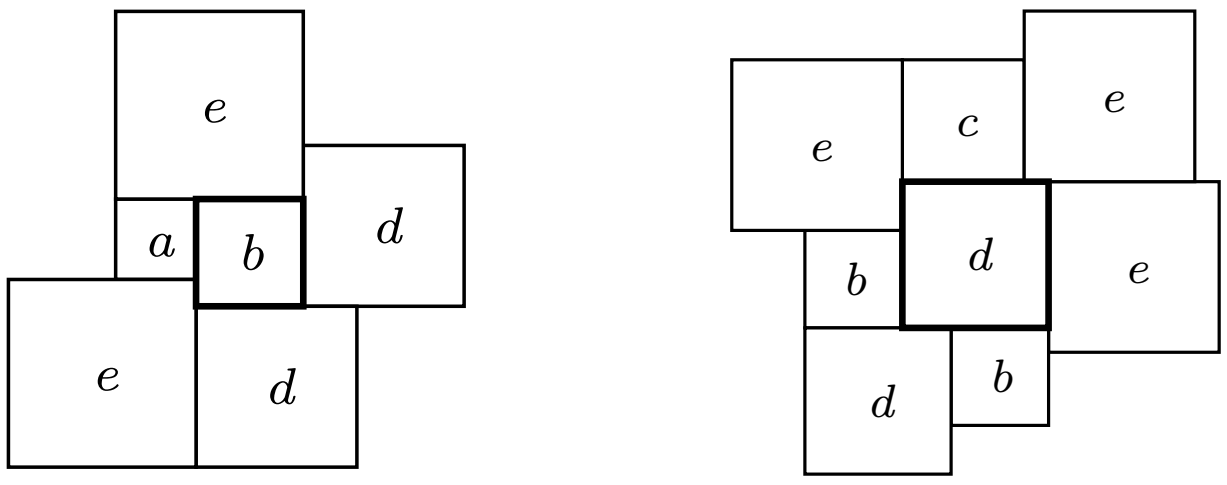
\centering
{\color{black}
\begin{tabular}{@{}c@{\hspace{12mm}}c@{}}
\adjustbox{trim=104bp 6bp 290bp 20bp,clip,height=34mm}{\input{figures/lineart/five_classification/mono/e2_corona_b.tex}}&
\adjustbox{trim=285bp 3bp 100bp 16bp,clip,height=34mm}{\input{figures/lineart/five_classification/mono/e2_corona_d.tex}}\\
{\small (a) $b$ corona}&{\small (b) $d$ corona}
\end{tabular}}
\caption{\revcurrent{Two seams determining the side lengths of $\mathcal E_2$. Thick outlines mark the central tiles. (a) Bottom alignment gives $a+e=b+d$; (b) top alignment gives $c+d=b+e$.}}\label{fig:e2row}
\end{figure}

Together with $e=a+b$, these equations give $c=2b-a$ and $d=2a$. The five side lengths are strictly increasing if and only if $0<a<b<3a/2$. Throughout this range, the corona system extends periodically to a unilateral and equitransitive tiling, yielding the side-length family
\[
 \mathcal E_2:\qquad (a,b,c,d,e)=(a,b,2b-a,2a,a+b),\qquad 0<a<b<3a/2.
\]

If a set of side lengths belongs to both $\mathcal E_1$ and $\mathcal E_2$, comparing the two expressions for $c$ gives
\[
a+\frac b2=2b-a,\qquad\text{that is,}\qquad 3b=4a.
\]
The two expressions for $d$ then also agree, both equaling $2a$. Thus the families share exactly one side-length ratio, $3:4:5:6:7$. At this ratio, the three tilings from $\mathcal E_1$ remain valid, and $\mathcal E_2$ provides one additional tiling, shown as \mbox{No.~04} in Figure~\ref{fig:e-atlas} of the appendix. Its $a$ corona signature is $b.e.b.e$, so it is noncongruent to each of the preceding three tilings.

\noindent\textbf{The tiling specific to this ratio.}
In addition to these four tilings, one further tiling occurs only at this ratio, with corona signature tuple
\[
 \big(b.d.e.e\,;\ c.c.e.a.d\,;\ d.d.b.c.b.e\,;\ e.c.d.c.b.a.e\,;\ e.d.a.e.d.c.b.a\big).
\]
Matching the common tiles in the first four coronas gives
\[
e=a+b,\qquad a+d=b+c,\qquad b+e=c+d.
\]
Thus $c=a+b/2$ and $d=3b/2$, so the side lengths belong to $\mathcal E_1$.

The additional constraint comes from the $e$ corona. In Figure~\ref{fig:only}(a), the left sides of $a_1,a_2$ are collinear with the left side of $e_0$. The vortex property forces $e_1,a_1$ to have aligned bottom edges and $d_1,a_2$ to have aligned top edges. On the left of the segment $PQ$, full sides of $e_1,d_1$ partition the segment; on the right, full sides of $a_1,e_0,a_2$ do so. Therefore
\[
e+d=a+e+a,\qquad d=2a.
\]
Combining this with $d=3b/2$ gives $3b=4a$. This corona system can therefore occur only at the side-length ratio $3:4:5:6:7$. At that ratio, the configuration extends periodically to the unilateral and equitransitive tiling shown in Figure~\ref{fig:only}(b).

\begin{figure}[!htbp]\centering
{\color{black}
\begin{tabular}{@{}c@{\hspace{15mm}}c@{}}
\begin{tikzpicture}[x=1.82mm,y=1.82mm,every node/.style={inner sep=0pt,font=\fontsize{7.5}{9}\selectfont}]
\definecolor{Atile}{gray}{1}
\definecolor{Btile}{gray}{1}
\definecolor{Ctile}{gray}{1}
\definecolor{Dtile}{gray}{1}
\definecolor{Etile}{gray}{1}
\definecolor{tileedge}{gray}{0}
\definecolor{edgemark}{gray}{0}
\foreach \x/\y/\s/\col/\lab in {
  -7/-3/7/Etile/e_1,-6/4/6/Dtile/d_1,0/0/7/Etile/e_0,
  0/-3/3/Atile/a_1,0/7/3/Atile/a_2,3/-4/4/Btile/b_1,
  -3/-9/6/Dtile/d_2,3/-9/5/Ctile/c_2,7/-4/5/Ctile/c_3,7/1/6/Dtile/d_3}
  {\draw[draw=tileedge,fill=\col,line width=.45pt] (\x,\y) rectangle ++(\s,\s);
   \node at ({\x+.5*\s},{\y+.5*\s}) {$\lab$};}
\draw[edgemark,line width=1.1pt] (0,-3)--(0,10);
\fill[edgemark] (0,-3) circle[radius=1.1pt] (0,10) circle[radius=1.1pt];
\node[anchor=south east,xshift=-1.3pt,yshift=.7pt] at (0,-3) {$P$};
\node[anchor=south,yshift=1.4pt] at (0,10) {$Q$};
\end{tikzpicture} &
\adjustbox{height=38mm}{\input{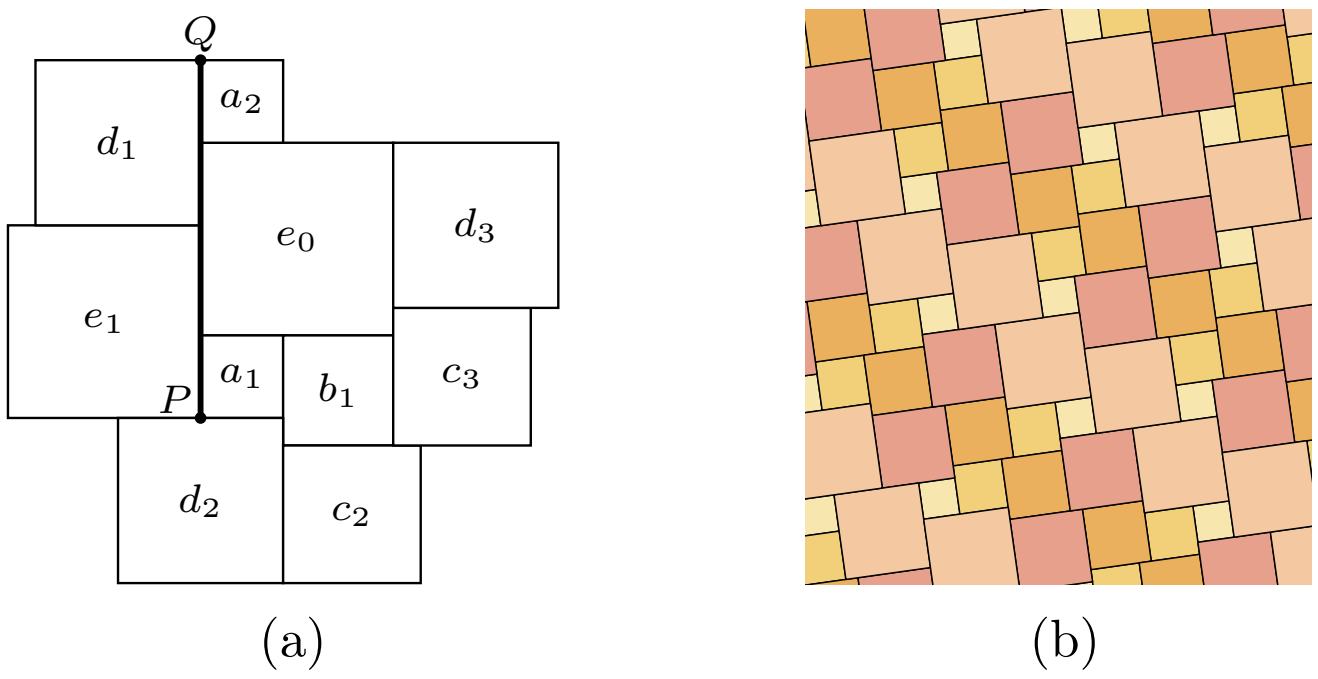}}\\
{\small (a)} & {\small (b)}
\end{tabular}}
\caption{\revcurrent{A tiling occurring only at the side-length ratio $3:4:5:6:7$. (a) The local configuration giving $d=2a$; (b) the corresponding periodic tiling.}}\label{fig:only}
\end{figure}

The $a$ corona signature of this tiling is $b.d.e.e$, which differs from those of the first two tilings in $\mathcal E_1$ and the tiling in $\mathcal E_2$. It remains to compare it with the third tiling in $\mathcal E_1$. The $e$ corona signatures of that tiling and the present construction are, respectively,
\[
d.e.d.c.b.a.e.a,\qquad e.d.a.e.d.c.b.a.
\]
Cyclically, the former contains the consecutive tiles $a.e.a$ and the latter does not, so these two tilings are also noncongruent.

Computational enumeration and identification under congruence further show that these are exactly the five tilings in branch $E$ at the side-length ratio $3:4:5:6:7$. Counts for general parameters and special ratios are given in Tables~\ref{tab:e-summary} and~\ref{tab:e-special}, respectively, in Appendix~\ref{app:five-tables}; all tilings appear in Figure~\ref{fig:e-atlas}.
\endgroup

\subsection{Branch \texorpdfstring{$D$}{D}}\label{sec:branch-d}
In branch $D$, the full sides of adjacent $a,b$ tiles partition one side of a $d$ tile, so $d=a+b$. By Theorem~\ref{thm:adjacent-sum}, every $d$ tile has such a side. \revcurrent{The program finds eleven two-parameter side-length families in branch $D$. We use $\mathcal D_6$ to illustrate their side-length relations and periodic constructions.}

\subsubsection{\revblue{Side-row restrictions and exclusion of sliding families}}

\begin{lemma}\label{lem:d-side}
\revcurrent{In branch $D$, all $a,b,c$ tiles are vortices. Each side of a $d$ tile has at most two edge-neighbors. Each side of an $e$ tile has two or three edge-neighbors; when there are three, the middle neighbor must be a $d$ tile.}
\end{lemma}
\begin{proof}
\begingroup\color{black}
Since $d=a+b$, Lemma~\ref{lem:full-edge} implies that all $a,b,c$ tiles are vortices. By Lemma~\ref{lem:side-neighbours}, an interior member of a side row must be a smaller non-vortex tile. Thus a side row of a $d$ tile has no interior member. An interior member of a side row of an $e$ tile can only be a $d$ tile, and two such tiles cannot occur consecutively, since they would share a full side. Moreover, $e$ is the largest side length, so each side of an $e$ tile has at least two edge-neighbors. The result follows.
\endgroup
\end{proof}

\begin{proposition}\label{prop:d-rigid}
\revblue{For fixed five side lengths, branch $D$ admits no sliding family.}
\end{proposition}
\begin{proof}
\begingroup\color{black}
We first show that the relative positions of edge-neighbors of tiles of each size admit only finitely many possibilities, and then use this to exclude continuous sliding.

Fix the position and orientation of an $a,b$, or $c$ tile. This tile is a vortex. Once its handedness, corona signature, and the grouping of that signature along its four sides are chosen, the subdivision points and neighbor positions along each side are determined successively by the side lengths, starting from the endpoint where a neighbor shares a corner. Lemma~\ref{lem:side-neighbours} bounds the number of members of each side row, and there are only five side lengths, so these choices are finite. Hence the relative positions of edge-neighbors of tiles of these three sizes admit only finitely many possibilities.

Fix a tile $d_0$ whose south side is partitioned by $a,b$ tiles from left to right. Once the coronas of these two tiles are chosen, the lowest neighbors on the east and west sides of $d_0$ are fixed. By Lemma~\ref{lem:d-side}, each of these sides has at most one further neighbor, whose position is determined by the known subdivision point and its side length. It remains to examine the positions of the top neighbors.

If a top neighbor shares an upper corner with $d_0$, its position is fixed. If there is an $a,b$, or $c$ tile along the top side, or if a top neighbor is edge-adjacent to an already positioned $a,b$, or $c$ tile on either side, the corona of that smaller tile also fixes the top neighbor's position. It therefore remains only to consider configurations in which the top neighbors overhang both upper corners of $d_0$ and have not yet been positioned by smaller-tile coronas.

In this case, the uppermost neighbors on the east and west sides have their top edges aligned with that of $d_0$. They cannot be $a,b$, or $c$ tiles, since then the top neighbors would already be positioned; nor can they be $d$ tiles, since they would share a full side with $d_0$. Each side is therefore covered by a single $e$ tile, denoted by $e_1,e_2$.

The $a$ tile to the south is a vortex, forcing its bottom edge to align with that of $e_1$. Hence
\[
e=d+a.
\]
The bottom edge of $e_2$ also lies a distance $a$ below the bottom edge of $d_0$, leaving a segment of length $b-a<b$ outside the $b$ tile. Both endpoints of this segment are constrained, so it can only be filled by full sides of $a$ tiles. Two consecutive $a$ tiles would violate unilaterality. Therefore
\[
b-a=a,\qquad b=2a,\quad d=3a,\quad e=4a.
\]

The top, right, and left neighbors of the original $a$ tile are $d,b,e$, respectively; the top and left neighbors of the newly added $a$ tile are $e,b$. The two $a$ tiles have the same handedness, so equitransitivity and matching corona signatures leave only the following possibilities for the original $a$ tile:
\[
d.b.b.e
\qquad\text{or}\qquad
d.b.e.e.
\]
If its signature were $d.b.b.e$, completing the coronas of these two $a$ tiles would produce another $a$ tile below the original $b$ tile, with $b$ tiles as its left, top, and right neighbors. This contradicts the fact that the original $a$ tile has only two $b$ edge-neighbors. Thus only the signature $d.b.e.e$ remains, fixing the three tiles at the bottom of Figure~\ref{fig:d-double}.

If the top side has one neighbor, it must be $e$; if it has two, they must be $d,e$. Set
\[
\delta=
\begin{cases}
0,&\text{if the top side has a single $e$ tile;}\\
1,&\text{if the top side has a $d$ tile and an $e$ tile.}
\end{cases}
\]
\endgroup

\begin{figure}[!htbp]\centering
\adjustbox{width=.72\linewidth}{\input{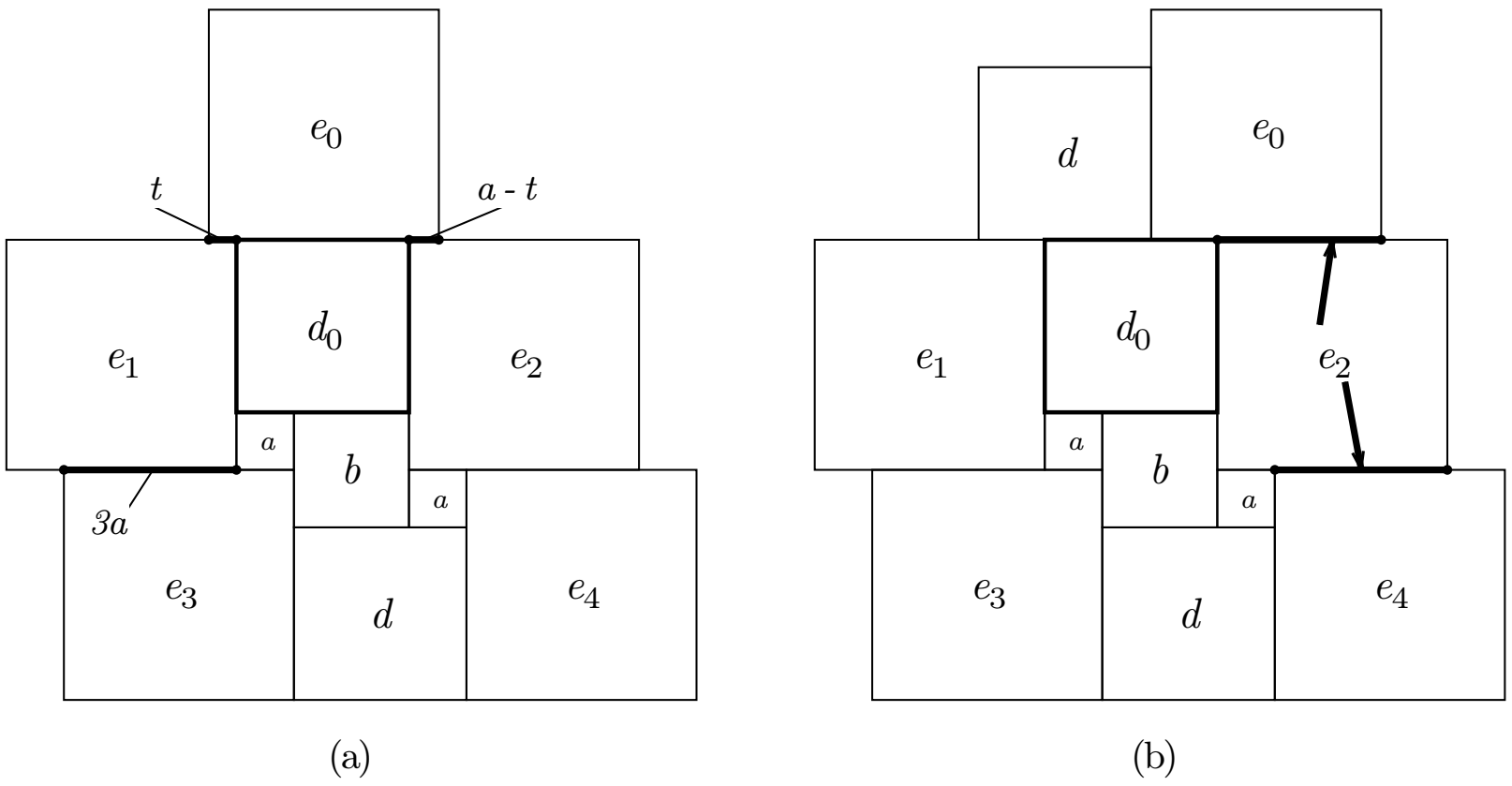}}
\caption{Two configurations in which the top neighbors overhang both upper corners of $d_0$. (a) One $e$ tile above. (b) One $d$ tile and one $e$ tile above. Thick lines mark the shared edge segments between tiles of the same size used in the comparison.}
\label{fig:d-double}\end{figure}

\begingroup\color{black}
We now exclude both configurations by counting neighbors. Each $a$ tile has one $b$, one $d$, and two $e$ edge-neighbors; each $b$ tile has two edge-neighbors of each of sizes $a,d,e$; each $d$ tile has one $a$, one $b$, three $e$, and $\delta$ edge-neighbors of size $d$.

By equitransitivity, no $a,b$, or $d$ tile is adjacent to a $c$ tile. Thus the corner-aligned edge-neighbor on each side of a vortex $c$ can only be $c$ or $e$. A $c$ neighbor would share a full side, so the neighbor must be $e$. Since $e>c$, a single $e$ tile covers the contact along each side. Consequently, every $c$ tile has exactly four $e$ edge-neighbors.

The corners of the vortices $a,b,c$ are not full vertices, nor are the four corners of the depicted tile $d_0$. By equitransitivity, every $d$ tile has this property. Four $e$ tiles meeting at a corner would violate unilaterality, so the tiling has no full vertices.

In the quotient by the full translation group, let $m,u,v$ denote the numbers of $a,c,e$ tiles, respectively. Following the notation of Proposition~\ref{prop:periodicity}, let $h=|G/\Lambda|$, and let $\kappa_s$ be the order of the stabilizer of an $s$ tile. A vortex stabilizer contains only rotations, and the unique $d$ edge-neighbor of an $a$ tile excludes all nonidentity rotations, so $\kappa_a=1$. Since $\kappa_c\le4$ and $\kappa_e\ge1$, we have
\[
m=h,\qquad
u=\frac{h}{\kappa_c}\ge\frac m4,\qquad
v=\frac{h}{\kappa_e}\le m.
\]

Double-counting edge-neighbor pairs between $a$ and $b$, and between $a$ and $d$, gives $m/2$ tiles of size $b$ and $m$ of size $d$. Suppose that each $e$ tile has $j$ edge-neighbors of size $e$. Counting from the smaller-tile side, the number of edge-neighbor pairs incident to $e$ tiles is
\[
2m+2\cdot\frac m2+3m+4u=6m+4u
\]
so the sum of the edge-neighbor counts over all $e$ tiles is $6m+4u+jv$.

By Proposition~\ref{prop:counting}, in the absence of full vertices, the mean number of edge-neighbors in the quotient by the full translation group is six. Hence
\[
(18+\delta)m+8u+jv
=6\left(\frac{5m}{2}+u+v\right),
\]
and therefore
\[
j
=6-\frac{(3+\delta)m+2u}{v}
\le\frac52-\delta.
\]
Since $j$ is an integer, $j\le2$ when $\delta=0$, and $j\le1$ when $\delta=1$.

In Figure~\ref{fig:d-double}(a), the top tile $e_0$ already has two edge-neighbors of the same size, $e_1,e_2$, with shared edge segments of lengths $t,a-t$, where $0<t<a$. However, $e_1,e_3$ share an edge segment of length $3a$. A symmetry of the tiling mapping $e_1$ to $e_0$ must preserve this contact length, whereas $e_0$ has no contact of length $3a$ with a tile of the same size, a contradiction.

In Figure~\ref{fig:d-double}(b), $e_2$ is edge-adjacent to both $e_0,e_4$, contradicting $j\le1$. If the top $e$ tile is on the left, the same comparison applies at $e_1$.

Thus none of these configurations with undetermined positions is possible, and the relative positions of the edge-neighbors of a $d$ tile admit only finitely many possibilities. Now consider an $e$ tile. If one side has two neighbors, they cannot both be $e$ tiles, so at least one is smaller; its corona fixes the subdivision point and the position of the other neighbor. If the side has three neighbors, the middle $d$ tile fixes the positions of the two end neighbors. Hence the center displacements to edge-neighbors, for tiles of every size, all belong to a single finite set.

Finally, fix the position and orientation of one tile to remove global translations and rotations. Every other tile can be reached by a finite chain of edge-neighbors, so its center position is a finite sum of admissible displacements. The set of all possible center positions is therefore at most countable. A continuous strip sliding motion would force at least one coordinate of some tile center to vary continuously through a nondegenerate interval, contradicting countability. Thus branch $D$ admits no sliding family.
\endgroup
\end{proof}

\subsubsection{The side-length family \texorpdfstring{$\mathcal D_6$}{D6} and its tilings}
\begingroup\color{black}
Consider the corona system with the following tuple of signatures:
\[
\bigl(b.d.b.d\,;\ c.e.d.a.d\,;\ d.b.e.d.b.e\,;\
a.b.e.e.c.b\,;\ b.d.e.d.c.b.d.e.d.c\bigr).
\]
Matching the common tiles in adjacent coronas gives the local configurations in Figure~\ref{fig:d6-seams}. The two seams determining the side lengths lie on the west side of $d_1$ and the south side of $e_1$.

In Figure~\ref{fig:d6-seams}(a), $b_2$ and $a_1$ have aligned bottom edges, and the top edge of $a_1$ is collinear with the bottom edge of $d_1$. Thus the contact segment between $b_2$ and $d_1$ has length $b-a$. The remaining segment on the west side of $d_1$ is exactly the full east side of $c_1$, so
\[
d=(b-a)+c.
\]
In Figure~\ref{fig:d6-seams}(b), the full top sides of $b_1,d_1$ meet end to end and partition the south side of $e_1$, giving
\[
e=b+d.
\]

\begin{figure}[!htbp]\centering
{\color{black}
\begin{tabular}{@{}c@{\hspace{12mm}}c@{}}
\begin{tikzpicture}
\node[anchor=south west,inner sep=0pt,outer sep=0pt] (dcrown) at (0,0)
  {\adjustbox{height=36mm}{
\begin{tikzpicture}[x=1bp,y=1bp]
\path[use as bounding box] (0,0) rectangle (136.08,127.4);
\begin{scope}
\clip (0,0) rectangle (136.08,127.4);
\begin{scope}
\path[fill={rgb,1:red,1;green,1;blue,1},fill opacity=1] (0,0) -- (136.077,0) -- (136.077,127.397) -- (0,127.397) -- cycle;
\begin{scope}
\clip (2.16016,2.16016) -- (133.91616,2.16016) -- (133.91616,125.23716) -- (2.16016,125.23716) -- cycle;
\path[fill={rgb,1:red,1;green,1;blue,1},fill opacity=1,draw={rgb,1:red,0;green,0;blue,0},draw opacity=1,line width=0.75bp,line cap=butt,line join=miter,miter limit=10] (34.1879,9.88477) -- (49.8109,9.88477) -- (49.8109,25.50817) -- (34.1879,25.50817) -- cycle;
\path[fill={rgb,1:red,1;green,1;blue,1},fill opacity=1,draw={rgb,1:red,0;green,0;blue,0},draw opacity=1,line width=0.75bp,line cap=butt,line join=miter,miter limit=10] (11.6207,9.88477) -- (34.1879,9.88477) -- (34.1879,32.45197) -- (11.6207,32.45197) -- cycle;
\path[fill={rgb,1:red,1;green,1;blue,1},fill opacity=1,draw={rgb,1:red,0;green,0;blue,0},draw opacity=1,line width=0.75bp,line cap=butt,line join=miter,miter limit=10] (49.8109,2.94102) -- (72.3781,2.94102) -- (72.3781,25.50822) -- (49.8109,25.50822) -- cycle;
\path[fill={rgb,1:red,1;green,1;blue,1},fill opacity=1,draw={rgb,1:red,0;green,0;blue,0},draw opacity=1,line width=0.75bp,line cap=butt,line join=miter,miter limit=10] (2.94102,32.452) -- (34.18792,32.452) -- (34.18792,63.6985) -- (2.94102,63.6985) -- cycle;
\path[fill={rgb,1:red,1;green,1;blue,1},fill opacity=1,draw={rgb,1:red,0;green,0;blue,0},draw opacity=1,line width=0.75bp,line cap=butt,line join=miter,miter limit=10] (25.5082,63.6984) -- (86.2652,63.6984) -- (86.2652,124.4554) -- (25.5082,124.4554) -- cycle;
\path[fill={rgb,1:red,1;green,1;blue,1},fill opacity=1,draw={rgb,1:red,0;green,0;blue,0},draw opacity=1,line width=0.75bp,line cap=butt,line join=miter,miter limit=10] (72.3781,2.94102) -- (133.1351,2.94102) -- (133.1351,63.69842) -- (72.3781,63.69842) -- cycle;
\path[fill={rgb,1:red,1;green,1;blue,1},fill opacity=1,draw={rgb,1:red,0;green,0;blue,0},draw opacity=1,line width=1.448635bp,line cap=butt,line join=miter,miter limit=10] (34.1879,25.5082) -- (72.3781,25.5082) -- (72.3781,63.6984) -- (34.1879,63.6984) -- cycle;
\path[draw={rgb,1:red,0;green,0;blue,0},draw opacity=1,line width=1.448635bp,line cap=butt,line join=round,miter limit=10] (34.1879,25.5082) -- (34.1879,32.452);
\end{scope}
\begin{scope}
\clip (27.7879,19.1082) -- (40.5879,19.1082) -- (40.5879,31.9082) -- (27.7879,31.9082) -- cycle;
\path[fill={rgb,1:red,0;green,0;blue,0},fill opacity=1,draw={rgb,1:red,0;green,0;blue,0},draw opacity=1,line width=1bp,line cap=butt,line join=round,miter limit=10] (34.1879,24.1082) .. controls (34.559,24.1082) and (34.9152,24.2555) .. (35.1777,24.5184) .. controls (35.4402,24.7809) and (35.5879,25.1367) .. (35.5879,25.5082) .. controls (35.5879,25.8793) and (35.4402,26.2355) .. (35.1777,26.498) .. controls (34.9152,26.7605) and (34.559,26.9082) .. (34.1879,26.9082) .. controls (33.8164,26.9082) and (33.4602,26.7605) .. (33.1977,26.498) .. controls (32.9352,26.2355) and (32.7879,25.8793) .. (32.7879,25.5082) .. controls (32.7879,25.1367) and (32.9352,24.7809) .. (33.1977,24.5184) .. controls (33.4602,24.2555) and (33.8164,24.1082) .. (34.1879,24.1082) -- cycle;
\end{scope}
\begin{scope}
\clip (27.7879,26.052) -- (40.5879,26.052) -- (40.5879,38.852) -- (27.7879,38.852) -- cycle;
\path[fill={rgb,1:red,0;green,0;blue,0},fill opacity=1,draw={rgb,1:red,0;green,0;blue,0},draw opacity=1,line width=1bp,line cap=butt,line join=round,miter limit=10] (34.1879,31.052) .. controls (34.559,31.052) and (34.9152,31.1992) .. (35.1777,31.4617) .. controls (35.4402,31.7242) and (35.5879,32.0805) .. (35.5879,32.452) .. controls (35.5879,32.823) and (35.4402,33.1793) .. (35.1777,33.4418) .. controls (34.9152,33.7043) and (34.559,33.852) .. (34.1879,33.852) .. controls (33.8164,33.852) and (33.4602,33.7043) .. (33.1977,33.4418) .. controls (32.9352,33.1793) and (32.7879,32.823) .. (32.7879,32.452) .. controls (32.7879,32.0805) and (32.9352,31.7242) .. (33.1977,31.4617) .. controls (33.4602,31.1992) and (33.8164,31.052) .. (34.1879,31.052) -- cycle;
\end{scope}
\begin{scope}
\clip (2.16016,2.16016) -- (133.91616,2.16016) -- (133.91616,125.23716) -- (2.16016,125.23716) -- cycle;
\path[draw={rgb,1:red,0;green,0;blue,0},draw opacity=1,line width=1.448635bp,line cap=butt,line join=round,miter limit=10] (34.1879,32.452) -- (34.1879,63.6984);
\end{scope}
\begin{scope}
\clip (27.7879,26.052) -- (40.5879,26.052) -- (40.5879,38.852) -- (27.7879,38.852) -- cycle;
\path[fill={rgb,1:red,0;green,0;blue,0},fill opacity=1,draw={rgb,1:red,0;green,0;blue,0},draw opacity=1,line width=1bp,line cap=butt,line join=round,miter limit=10] (34.1879,31.052) .. controls (34.559,31.052) and (34.9152,31.1992) .. (35.1777,31.4617) .. controls (35.4402,31.7242) and (35.5879,32.0805) .. (35.5879,32.452) .. controls (35.5879,32.823) and (35.4402,33.1793) .. (35.1777,33.4418) .. controls (34.9152,33.7043) and (34.559,33.852) .. (34.1879,33.852) .. controls (33.8164,33.852) and (33.4602,33.7043) .. (33.1977,33.4418) .. controls (32.9352,33.1793) and (32.7879,32.823) .. (32.7879,32.452) .. controls (32.7879,32.0805) and (32.9352,31.7242) .. (33.1977,31.4617) .. controls (33.4602,31.1992) and (33.8164,31.052) .. (34.1879,31.052) -- cycle;
\end{scope}
\begin{scope}
\clip (27.7879,57.2984) -- (40.5879,57.2984) -- (40.5879,70.0984) -- (27.7879,70.0984) -- cycle;
\path[fill={rgb,1:red,0;green,0;blue,0},fill opacity=1,draw={rgb,1:red,0;green,0;blue,0},draw opacity=1,line width=1bp,line cap=butt,line join=round,miter limit=10] (34.1879,62.2984) .. controls (34.559,62.2984) and (34.9152,62.4461) .. (35.1777,62.7086) .. controls (35.4402,62.9711) and (35.5879,63.327) .. (35.5879,63.6984) .. controls (35.5879,64.0695) and (35.4402,64.4258) .. (35.1777,64.6883) .. controls (34.9152,64.9508) and (34.559,65.0984) .. (34.1879,65.0984) .. controls (33.8164,65.0984) and (33.4602,64.9508) .. (33.1977,64.6883) .. controls (32.9352,64.4258) and (32.7879,64.0695) .. (32.7879,63.6984) .. controls (32.7879,63.327) and (32.9352,62.9711) .. (33.1977,62.7086) .. controls (33.4602,62.4461) and (33.8164,62.2984) .. (34.1879,62.2984) -- cycle;
\end{scope}
\begin{scope}
\node[anchor=base west,inner sep=0pt,outer sep=0pt,text={rgb,1:red,0;green,0;blue,0},rotate=0,font=\fontsize{10.0375}{10.0375}\selectfont\rmfamily\itshape] at (37.4992,15.5324) {a};
\node[anchor=base west,inner sep=0pt,outer sep=0pt,text={rgb,1:red,0;green,0;blue,0},rotate=0,font=\fontsize{7.02625}{7.02625}\selectfont\rmfamily\upshape] at (42.50936,14.21053) {1};
\node[anchor=base west,inner sep=0pt,outer sep=0pt,text={rgb,1:red,0;green,0;blue,0},rotate=0,font=\fontsize{10.0375}{10.0375}\selectfont\rmfamily\itshape] at (18.40426,18.58241) {b};
\node[anchor=base west,inner sep=0pt,outer sep=0pt,text={rgb,1:red,0;green,0;blue,0},rotate=0,font=\fontsize{7.02625}{7.02625}\selectfont\rmfamily\upshape] at (23.40426,17.26054) {2};
\node[anchor=base west,inner sep=0pt,outer sep=0pt,text={rgb,1:red,0;green,0;blue,0},rotate=0,font=\fontsize{10.0375}{10.0375}\selectfont\rmfamily\itshape] at (56.59446,11.63866) {b};
\node[anchor=base west,inner sep=0pt,outer sep=0pt,text={rgb,1:red,0;green,0;blue,0},rotate=0,font=\fontsize{7.02625}{7.02625}\selectfont\rmfamily\upshape] at (61.59446,10.31679) {1};
\node[anchor=base west,inner sep=0pt,outer sep=0pt,text={rgb,1:red,0;green,0;blue,0},rotate=0,font=\fontsize{10.0375}{10.0375}\selectfont\rmfamily\itshape] at (14.06436,45.91089) {c};
\node[anchor=base west,inner sep=0pt,outer sep=0pt,text={rgb,1:red,0;green,0;blue,0},rotate=0,font=\fontsize{7.02625}{7.02625}\selectfont\rmfamily\upshape] at (18.5042,44.58902) {1};
\node[anchor=base west,inner sep=0pt,outer sep=0pt,text={rgb,1:red,0;green,0;blue,0},rotate=0,font=\fontsize{10.0375}{10.0375}\selectfont\rmfamily\itshape] at (51.3866,91.91282) {e};
\node[anchor=base west,inner sep=0pt,outer sep=0pt,text={rgb,1:red,0;green,0;blue,0},rotate=0,font=\fontsize{7.02625}{7.02625}\selectfont\rmfamily\upshape] at (55.82644,90.59095) {2};
\node[anchor=base west,inner sep=0pt,outer sep=0pt,text={rgb,1:red,0;green,0;blue,0},rotate=0,font=\fontsize{10.0375}{10.0375}\selectfont\rmfamily\itshape] at (98.25654,31.15575) {e};
\node[anchor=base west,inner sep=0pt,outer sep=0pt,text={rgb,1:red,0;green,0;blue,0},rotate=0,font=\fontsize{7.02625}{7.02625}\selectfont\rmfamily\upshape] at (102.69638,29.83388) {1};
\node[anchor=base west,inner sep=0pt,outer sep=0pt,text={rgb,1:red,0;green,0;blue,0},rotate=0,font=\fontsize{10.0375}{10.0375}\selectfont\rmfamily\itshape] at (48.78268,42.01708) {d};
\node[anchor=base west,inner sep=0pt,outer sep=0pt,text={rgb,1:red,0;green,0;blue,0},rotate=0,font=\fontsize{7.02625}{7.02625}\selectfont\rmfamily\upshape] at (53.78268,40.69521) {1};
\end{scope}
\end{scope}
\end{scope}
\end{tikzpicture}}};
\begin{scope}[x={(dcrown.south east)},y={(dcrown.north west)}]
\draw[black,line width=.35pt,-{Stealth[length=1mm,width=.6mm]}]
  (.325,.2675)--(.2512338,.2274733);
\node[anchor=west,inner sep=0pt,font=\scriptsize,text=black] at (.34,.275) {$b-a$};
\end{scope}
\end{tikzpicture}&
\adjustbox{height=36mm}{
\begin{tikzpicture}[x=1bp,y=1bp]
\path[use as bounding box] (0,0) rectangle (149.3,127.4);
\begin{scope}
\clip (0,0) rectangle (149.3,127.4);
\begin{scope}
\path[fill={rgb,1:red,1;green,1;blue,1},fill opacity=1] (0,0) -- (149.302,0) -- (149.302,127.397) -- (0,127.397) -- cycle;
\begin{scope}
\clip (2.16016,2.16016) -- (147.14116,2.16016) -- (147.14116,125.23716) -- (2.16016,125.23716) -- cycle;
\path[fill={rgb,1:red,1;green,1;blue,1},fill opacity=1,draw={rgb,1:red,0;green,0;blue,0},draw opacity=1,line width=0.75bp,line cap=butt,line join=miter,miter limit=10] (80.8113,87.6566) -- (98.609,87.6566) -- (98.609,105.4543) -- (80.8113,105.4543) -- cycle;
\path[fill={rgb,1:red,1;green,1;blue,1},fill opacity=1,draw={rgb,1:red,0;green,0;blue,0},draw opacity=1,line width=0.75bp,line cap=butt,line join=miter,miter limit=10] (50.6926,21.9426) -- (68.4903,21.9426) -- (68.4903,39.7403) -- (50.6926,39.7403) -- cycle;
\path[fill={rgb,1:red,1;green,1;blue,1},fill opacity=1,draw={rgb,1:red,0;green,0;blue,0},draw opacity=1,line width=0.75bp,line cap=butt,line join=miter,miter limit=10] (98.609,80.8113) -- (123.2516,80.8113) -- (123.2516,105.4543) -- (98.609,105.4543) -- cycle;
\path[fill={rgb,1:red,1;green,1;blue,1},fill opacity=1,draw={rgb,1:red,0;green,0;blue,0},draw opacity=1,line width=0.75bp,line cap=butt,line join=miter,miter limit=10] (26.0496,21.9426) -- (50.6926,21.9426) -- (50.6926,46.5856) -- (26.0496,46.5856) -- cycle;
\path[fill={rgb,1:red,1;green,1;blue,1},fill opacity=1,draw={rgb,1:red,0;green,0;blue,0},draw opacity=1,line width=0.75bp,line cap=butt,line join=miter,miter limit=10] (98.609,50.6926) -- (128.7278,50.6926) -- (128.7278,80.8114) -- (98.609,80.8114) -- cycle;
\path[fill={rgb,1:red,1;green,1;blue,1},fill opacity=1,draw={rgb,1:red,0;green,0;blue,0},draw opacity=1,line width=0.75bp,line cap=butt,line join=miter,miter limit=10] (50.6926,87.6566) -- (80.8114,87.6566) -- (80.8114,117.7754) -- (50.6926,117.7754) -- cycle;
\path[fill={rgb,1:red,1;green,1;blue,1},fill opacity=1,draw={rgb,1:red,0;green,0;blue,0},draw opacity=1,line width=0.75bp,line cap=butt,line join=miter,miter limit=10] (68.4902,9.62109) -- (98.609,9.62109) -- (98.609,39.74019) -- (68.4902,39.74019) -- cycle;
\path[fill={rgb,1:red,1;green,1;blue,1},fill opacity=1,draw={rgb,1:red,0;green,0;blue,0},draw opacity=1,line width=0.75bp,line cap=butt,line join=miter,miter limit=10] (20.5734,46.5855) -- (50.6925,46.5855) -- (50.6925,76.7043) -- (20.5734,76.7043) -- cycle;
\path[fill={rgb,1:red,1;green,1;blue,1},fill opacity=1,draw={rgb,1:red,0;green,0;blue,0},draw opacity=1,line width=0.75bp,line cap=butt,line join=miter,miter limit=10] (98.609,2.77617) -- (146.5254,2.77617) -- (146.5254,50.69257) -- (98.609,50.69257) -- cycle;
\path[fill={rgb,1:red,1;green,1;blue,1},fill opacity=1,draw={rgb,1:red,0;green,0;blue,0},draw opacity=1,line width=0.75bp,line cap=butt,line join=miter,miter limit=10] (2.77617,76.7043) -- (50.69257,76.7043) -- (50.69257,124.6207) -- (2.77617,124.6207) -- cycle;
\path[fill={rgb,1:red,1;green,1;blue,1},fill opacity=1,draw={rgb,1:red,0;green,0;blue,0},draw opacity=1,line width=1.448635bp,line cap=butt,line join=miter,miter limit=10] (50.6926,39.7402) -- (98.609,39.7402) -- (98.609,87.6566) -- (50.6926,87.6566) -- cycle;
\path[draw={rgb,1:red,0;green,0;blue,0},draw opacity=1,line width=1.448635bp,line cap=butt,line join=round,miter limit=10] (50.6926,39.7402) -- (98.609,39.7402);
\end{scope}
\begin{scope}
\clip (44.2926,33.3402) -- (57.0926,33.3402) -- (57.0926,46.1402) -- (44.2926,46.1402) -- cycle;
\path[fill={rgb,1:red,0;green,0;blue,0},fill opacity=1,draw={rgb,1:red,0;green,0;blue,0},draw opacity=1,line width=1bp,line cap=butt,line join=round,miter limit=10] (50.6926,38.3402) .. controls (51.0637,38.3402) and (51.4199,38.4875) .. (51.6824,38.7504) .. controls (51.9449,39.0129) and (52.0926,39.3688) .. (52.0926,39.7402) .. controls (52.0926,40.1113) and (51.9449,40.4676) .. (51.6824,40.7301) .. controls (51.4199,40.9926) and (51.0637,41.1402) .. (50.6926,41.1402) .. controls (50.3211,41.1402) and (49.9652,40.9926) .. (49.7027,40.7301) .. controls (49.4398,40.4676) and (49.2926,40.1113) .. (49.2926,39.7402) .. controls (49.2926,39.3688) and (49.4398,39.0129) .. (49.7027,38.7504) .. controls (49.9652,38.4875) and (50.3211,38.3402) .. (50.6926,38.3402) -- cycle;
\end{scope}
\begin{scope}
\clip (92.209,33.3402) -- (105.009,33.3402) -- (105.009,46.1402) -- (92.209,46.1402) -- cycle;
\path[fill={rgb,1:red,0;green,0;blue,0},fill opacity=1,draw={rgb,1:red,0;green,0;blue,0},draw opacity=1,line width=1bp,line cap=butt,line join=round,miter limit=10] (98.609,38.3402) .. controls (98.9801,38.3402) and (99.3363,38.4875) .. (99.5988,38.7504) .. controls (99.8613,39.0129) and (100.009,39.3688) .. (100.009,39.7402) .. controls (100.009,40.1113) and (99.8613,40.4676) .. (99.5988,40.7301) .. controls (99.3363,40.9926) and (98.9801,41.1402) .. (98.609,41.1402) .. controls (98.2375,41.1402) and (97.8816,40.9926) .. (97.6191,40.7301) .. controls (97.3566,40.4676) and (97.209,40.1113) .. (97.209,39.7402) .. controls (97.209,39.3688) and (97.3566,39.0129) .. (97.6191,38.7504) .. controls (97.8816,38.4875) and (98.2375,38.3402) .. (98.609,38.3402) -- cycle;
\end{scope}
\begin{scope}
\node[anchor=base west,inner sep=0pt,outer sep=0pt,text={rgb,1:red,0;green,0;blue,0},rotate=0,font=\fontsize{10.0375}{10.0375}\selectfont\rmfamily\itshape] at (87.2102,93.9695) {b};
\node[anchor=base west,inner sep=0pt,outer sep=0pt,text={rgb,1:red,0;green,0;blue,0},rotate=0,font=\fontsize{10.0375}{10.0375}\selectfont\rmfamily\itshape] at (55.0915,28.2554) {b};
\node[anchor=base west,inner sep=0pt,outer sep=0pt,text={rgb,1:red,0;green,0;blue,0},rotate=0,font=\fontsize{7.02625}{7.02625}\selectfont\rmfamily\upshape] at (60.0915,26.93353) {1};
\node[anchor=base west,inner sep=0pt,outer sep=0pt,text={rgb,1:red,0;green,0;blue,0},rotate=0,font=\fontsize{10.0375}{10.0375}\selectfont\rmfamily\itshape] at (108.4306,90.96873) {c};
\node[anchor=base west,inner sep=0pt,outer sep=0pt,text={rgb,1:red,0;green,0;blue,0},rotate=0,font=\fontsize{10.0375}{10.0375}\selectfont\rmfamily\itshape] at (33.8712,32.10003) {c};
\node[anchor=base west,inner sep=0pt,outer sep=0pt,text={rgb,1:red,0;green,0;blue,0},rotate=0,font=\fontsize{7.02625}{7.02625}\selectfont\rmfamily\upshape] at (38.31104,30.77816) {2};
\node[anchor=base west,inner sep=0pt,outer sep=0pt,text={rgb,1:red,0;green,0;blue,0},rotate=0,font=\fontsize{10.0375}{10.0375}\selectfont\rmfamily\itshape] at (111.16844,63.16606) {d};
\node[anchor=base west,inner sep=0pt,outer sep=0pt,text={rgb,1:red,0;green,0;blue,0},rotate=0,font=\fontsize{10.0375}{10.0375}\selectfont\rmfamily\itshape] at (63.25204,100.13016) {d};
\node[anchor=base west,inner sep=0pt,outer sep=0pt,text={rgb,1:red,0;green,0;blue,0},rotate=0,font=\fontsize{10.0375}{10.0375}\selectfont\rmfamily\itshape] at (79.04974,22.09496) {d};
\node[anchor=base west,inner sep=0pt,outer sep=0pt,text={rgb,1:red,0;green,0;blue,0},rotate=0,font=\fontsize{7.02625}{7.02625}\selectfont\rmfamily\upshape] at (84.04974,20.77309) {1};
\node[anchor=base west,inner sep=0pt,outer sep=0pt,text={rgb,1:red,0;green,0;blue,0},rotate=0,font=\fontsize{10.0375}{10.0375}\selectfont\rmfamily\itshape] at (33.13334,59.05899) {d};
\node[anchor=base west,inner sep=0pt,outer sep=0pt,text={rgb,1:red,0;green,0;blue,0},rotate=0,font=\fontsize{10.0375}{10.0375}\selectfont\rmfamily\itshape] at (118.06734,24.57029) {e};
\node[anchor=base west,inner sep=0pt,outer sep=0pt,text={rgb,1:red,0;green,0;blue,0},rotate=0,font=\fontsize{7.02625}{7.02625}\selectfont\rmfamily\upshape] at (122.50718,23.24842) {2};
\node[anchor=base west,inner sep=0pt,outer sep=0pt,text={rgb,1:red,0;green,0;blue,0},rotate=0,font=\fontsize{10.0375}{10.0375}\selectfont\rmfamily\itshape] at (24.23448,98.49842) {e};
\node[anchor=base west,inner sep=0pt,outer sep=0pt,text={rgb,1:red,0;green,0;blue,0},rotate=0,font=\fontsize{10.0375}{10.0375}\selectfont\rmfamily\itshape] at (70.15088,61.53432) {e};
\node[anchor=base west,inner sep=0pt,outer sep=0pt,text={rgb,1:red,0;green,0;blue,0},rotate=0,font=\fontsize{7.02625}{7.02625}\selectfont\rmfamily\upshape] at (74.59072,60.21245) {1};
\end{scope}
\end{scope}
\end{scope}
\end{tikzpicture}}\\
{\small (a) $d$ corona}&{\small (b) $e$ corona}
\end{tabular}}
\caption{\revcurrent{Two seams determining the side lengths of $\mathcal D_6$. (a) The partition of the west side of $d_1$ gives $d=(b-a)+c$; (b) the partition of the south side of $e_1$ gives $e=b+d$.}}\label{fig:d6-seams}
\end{figure}
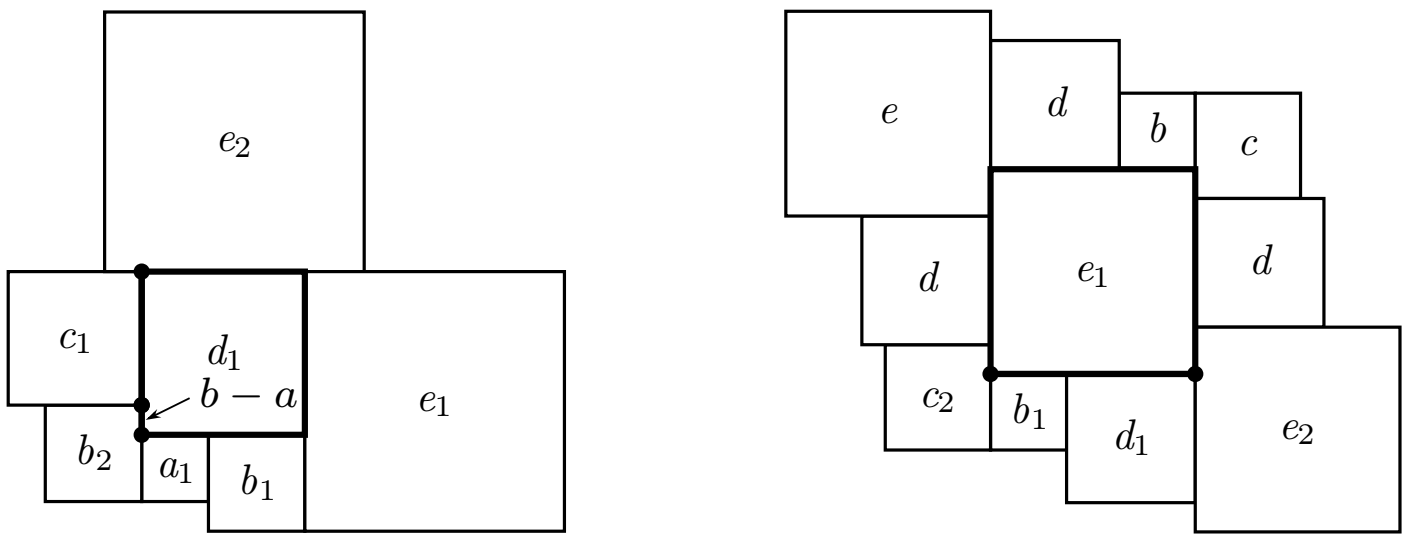

Combining these equations with the branch condition $d=a+b$ gives $c=2a$ and $e=a+2b$. The five side lengths are strictly increasing if and only if $0<a<b<2a$, so the corresponding side-length family is
\begin{equation}\label{eq:d6}
\mathcal D_6:\qquad (a,b,c,d,e)=(a,b,2a,a+b,a+2b),\qquad 0<a<b<2a.
\end{equation}

This corona system admits a periodic extension throughout $0<a<b<2a$. Rotate the configuration clockwise through $90^\circ$ and continue assembling it to obtain the seven-tile region $F$ in Figure~\ref{fig:d6-first-plane}(a), containing one tile of each size $a,c,e$ and two of each size $b,d$. Repeating the assembly in two independent directions produces translates of $F$ with disjoint interiors that cover the plane, yielding the periodic tiling in Figure~\ref{fig:d6-first-plane}(b).

\begin{figure}[!htbp]\centering
{\color{black}\adjustbox{width=.78\linewidth}{\input{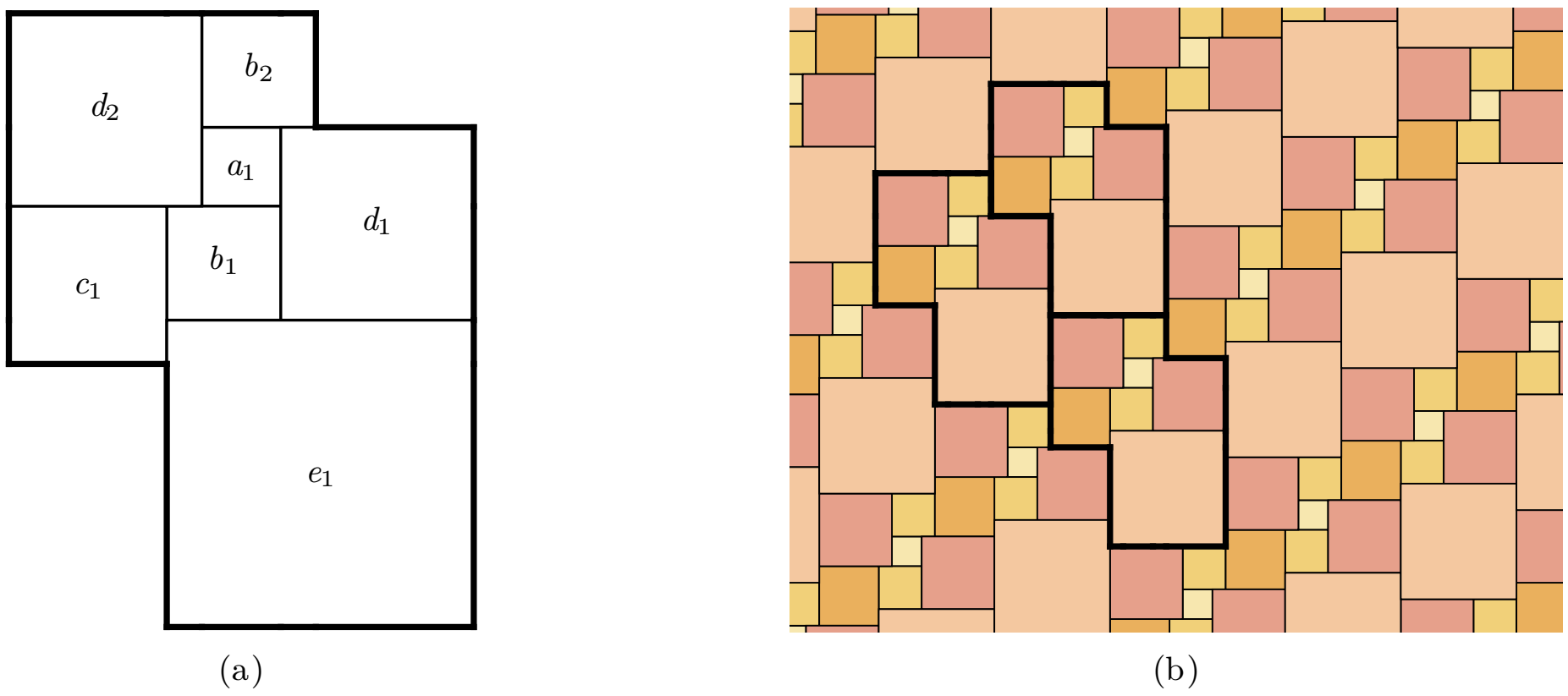}}}
\caption{\revcurrent{The periodic construction from the chosen corona system. (a) The seven-tile fundamental domain $F$; (b) the tiling generated by translates of $F$, with three such translates outlined in thick lines.}}\label{fig:d6-first-plane}
\end{figure}

In this construction, edge contacts between tiles of the same size occur only between $e$ tiles. Their common edge segments have length $2(b-a)$, strictly less than $e=a+2b$, so unilaterality holds. The half-turn about the center of $a_1$ exchanges $b_1,b_2$ and $d_1,d_2$, respectively, and maps $c_1,e_1$ to their period translates. This half-turn and the period translations therefore act transitively on all tiles of each size, making the tiling equitransitive.

Besides the tiling in Figure~\ref{fig:d6-first-plane}, computational enumeration followed by identification under congruence yields five further tilings. All six are valid throughout $0<a<b<2a$ and are shown as \mbox{Nos.~13--18} in Figure~\ref{fig:d-atlas} of the appendix. When $2b\ne3a$, they constitute all tilings in branch $D$ for the given side lengths.

The enumeration also yields another side-length family,
\[
\mathcal D_2:\qquad (a,b,c,d,e)=(a,b,2b-a,a+b,a+2b),\qquad 0<a<b<2a.
\]
Its expressions for $a,b,d,e$ agree with those of $\mathcal D_6$. Equating the two expressions for $c$ gives
\[
2b-a=2a,\qquad\text{that is,}\qquad 2b=3a.
\]
Thus the families share exactly one side-length ratio, $2:3:4:5:8$. At this ratio, the six tilings in $\mathcal D_6$ remain valid, and $\mathcal D_2$ provides one further tiling noncongruent to all six, shown as \mbox{No.~02} in Figure~\ref{fig:d-atlas} of the appendix. Computational enumeration and identification under congruence show that these are exactly the seven tilings in branch $D$ at this ratio.

The complete side-length classification and counts at special ratios for this branch appear in Tables~\ref{tab:d-families-hand} and~\ref{tab:d-special-hand}, respectively, and all tilings are shown in Figure~\ref{fig:d-atlas} of the appendix.
\endgroup

\subsection{The \texorpdfstring{$C$}{C} branch}\label{sec:branch-c}
In the $C$ branch, the full sides of two adjacent tiles of sizes $a$ and $b$ partition a side of a $c$-tile, so $c=a+b$. By Theorem~\ref{thm:adjacent-sum}, every $c$-tile has such a side. Both $a$- and $b$-tiles are vortices. By Corollary~\ref{cor:side-row-ranges}, each side of a $c$-tile has at most two edge-neighbors, each side of a $d$-tile has at most three, and each side of an $e$-tile has between two and five. \revcurrent{The program yields thirty-two two-parameter side-length families and the isolated ratio \mbox{$2:5:7:11:13$} in the $C$ branch. We use $\mathcal C_1$ to examine how the corona structure changes with the parameters and how sliding occurs at a special ratio.}

\subsubsection{The side-length family \texorpdfstring{$\mathcal C_1$}{C1} and its tilings}
\begingroup\color{black}
\captionsetup{font={small,color=black},labelfont={color=black}}

Consider the corona system with the following tuple of signatures:
\[
\bigl(b.c.d.e\,;\ a.e.c.a.e.c\,;\ e.e.e.d.a.b\,;\
      a.c.e.a.c.e\,;\ c.b.a.d.c.e.c.e\bigr).
\]
Matching the tiles shared by adjacent coronas gives the local configurations in Figure~\ref{fig:c1-eight-crowns}. The full sides of $a_1,b_1$ partition the west side of $c_2$, so $c=a+b$. To the north of $c_2$, the right sides of $e'$ and $c_2$ are aligned. The bottom side of $e'$ consists of the entire top side of $c_2$ and the remainder of the top side of $b_1$ after removing a segment of length $a$. Thus
\[
e=c+(b-a).
\]
To the west of $d_1$, the bottom side of $e_1$ is aligned with that of $d_1$, and its top side with that of $a_1$, so $e=d+a$. These relations give the side-length family
\begin{equation}\label{eq:c1-family}
\mathcal C_1:\qquad (a,b,c,d,e)=(a,b,a+b,2b-a,2b).
\end{equation}
The strict ordering $a<b<c<d<e$ is equivalent to $a>0,\ b>2a$. In the current corona system, $d_1$ occupies a segment of length $d-a$ on the south side of $c_2$, leaving a segment of length
\[
c-(d-a)=3a-b.
\]
This segment must have positive length, so the parameter range for this corona system is
\[
2a<b<3a.
\]

\begin{figure}[!htbp]\centering
\adjustbox{height=44mm}{
\begin{tikzpicture}[x=1bp,y=1bp]
\path[use as bounding box] (0,0) rectangle (138.08,167.33);
\begin{scope}
\clip (0,0) rectangle (138.08,167.33);
\begin{scope}
\path[fill={rgb,1:red,1;green,1;blue,1},fill opacity=1] (0,0) -- (138.077,0) -- (138.077,167.328) -- (0,167.328) -- cycle;
\begin{scope}
\clip (2.51992,2.51992) -- (135.55592,2.51992) -- (135.55592,164.80792) -- (2.51992,164.80792) -- cycle;
\path[fill={rgb,1:red,1;green,1;blue,1},fill opacity=1,draw={rgb,1:red,0;green,0;blue,0},draw opacity=1,line width=0.72bp,line cap=butt,line join=miter,miter limit=10] (16.3852,104.14) -- (74.8887,104.14) -- (74.8887,162.6431) -- (16.3852,162.6431) -- cycle;
\path[fill={rgb,1:red,1;green,1;blue,1},fill opacity=1,draw={rgb,1:red,0;green,0;blue,0},draw opacity=1,line width=0.72bp,line cap=butt,line join=miter,miter limit=10] (74.8887,63.1879) -- (133.3918,63.1879) -- (133.3918,121.691) -- (74.8887,121.691) -- cycle;
\path[fill={rgb,1:red,1;green,1;blue,1},fill opacity=1,draw={rgb,1:red,0;green,0;blue,0},draw opacity=1,line width=0.72bp,line cap=butt,line join=miter,miter limit=10] (69.0383,4.68477) -- (127.5414,4.68477) -- (127.5414,63.18787) -- (69.0383,63.18787) -- cycle;
\path[fill={rgb,1:red,1;green,1;blue,1},fill opacity=1,draw={rgb,1:red,0;green,0;blue,0},draw opacity=1,line width=0.72bp,line cap=butt,line join=miter,miter limit=10] (22.2355,16.3852) -- (69.0382,16.3852) -- (69.0382,63.1879) -- (22.2355,63.1879) -- cycle;
\path[fill={rgb,1:red,1;green,1;blue,1},fill opacity=1,draw={rgb,1:red,0;green,0;blue,0},draw opacity=1,line width=0.72bp,line cap=butt,line join=miter,miter limit=10] (22.2355,63.1879) -- (33.9363,63.1879) -- (33.9363,74.8887) -- (22.2355,74.8887) -- cycle;
\path[fill={rgb,1:red,1;green,1;blue,1},fill opacity=1,draw={rgb,1:red,0;green,0;blue,0},draw opacity=1,line width=0.72bp,line cap=butt,line join=miter,miter limit=10] (4.68477,74.8887) -- (33.93637,74.8887) -- (33.93637,104.1403) -- (4.68477,104.1403) -- cycle;
\path[fill={rgb,1:red,1;green,1;blue,1},fill opacity=1,draw={rgb,1:red,0;green,0;blue,0},draw opacity=1,line width=2.230715bp,line cap=butt,line join=miter,miter limit=10] (33.9363,63.1879) -- (74.8886,63.1879) -- (74.8886,104.1402) -- (33.9363,104.1402) -- cycle;
\path[draw={rgb,1:red,0;green,0;blue,0},draw opacity=1,line width=2.230715bp,line cap=rect,line join=round,miter limit=10] (16.3852,104.14) -- (74.8887,104.14);
\end{scope}
\begin{scope}
\clip (10.3852,98.1402) -- (22.3852,98.1402) -- (22.3852,110.1402) -- (10.3852,110.1402) -- cycle;
\path[fill={rgb,1:red,0;green,0;blue,0},fill opacity=1,draw={rgb,1:red,0;green,0;blue,0},draw opacity=1,line width=1bp,line cap=butt,line join=round,miter limit=10] (16.3852,103.14) .. controls (16.6504,103.14) and (16.9047,103.246) .. (17.0922,103.433) .. controls (17.2801,103.621) and (17.3852,103.875) .. (17.3852,104.14) .. controls (17.3852,104.405) and (17.2801,104.66) .. (17.0922,104.847) .. controls (16.9047,105.035) and (16.6504,105.14) .. (16.3852,105.14) .. controls (16.1199,105.14) and (15.8656,105.035) .. (15.6781,104.847) .. controls (15.4906,104.66) and (15.3852,104.405) .. (15.3852,104.14) .. controls (15.3852,103.875) and (15.4906,103.621) .. (15.6781,103.433) .. controls (15.8656,103.246) and (16.1199,103.14) .. (16.3852,103.14) -- cycle;
\end{scope}
\begin{scope}
\clip (68.8887,98.1402) -- (80.8887,98.1402) -- (80.8887,110.1402) -- (68.8887,110.1402) -- cycle;
\path[fill={rgb,1:red,0;green,0;blue,0},fill opacity=1,draw={rgb,1:red,0;green,0;blue,0},draw opacity=1,line width=1bp,line cap=butt,line join=round,miter limit=10] (74.8887,103.14) .. controls (75.1539,103.14) and (75.4082,103.246) .. (75.5957,103.433) .. controls (75.7832,103.621) and (75.8887,103.875) .. (75.8887,104.14) .. controls (75.8887,104.405) and (75.7832,104.66) .. (75.5957,104.847) .. controls (75.4082,105.035) and (75.1539,105.14) .. (74.8887,105.14) .. controls (74.6234,105.14) and (74.3688,105.035) .. (74.1813,104.847) .. controls (73.9938,104.66) and (73.8887,104.405) .. (73.8887,104.14) .. controls (73.8887,103.875) and (73.9938,103.621) .. (74.1813,103.433) .. controls (74.3688,103.246) and (74.6234,103.14) .. (74.8887,103.14) -- cycle;
\end{scope}
\begin{scope}
\node[anchor=base west,inner sep=0pt,outer sep=0pt,text={rgb,1:red,0;green,0;blue,0},rotate=0,font=\fontsize{12.045}{12.045}\selectfont\rmfamily\itshape] at (40.6367,130.143) {e};
\node[anchor=base west,inner sep=0pt,outer sep=0pt,text={rgb,1:red,0;green,0;blue,0},rotate=0,font=\fontsize{8.4315}{8.4315}\selectfont\rmfamily\upshape] at (46.70623,134.3805) {$\prime$};
\node[anchor=base west,inner sep=0pt,outer sep=0pt,text={rgb,1:red,0;green,0;blue,0},rotate=0,font=\fontsize{12.045}{12.045}\selectfont\rmfamily\itshape] at (97.64023,89.2953) {e};
\node[anchor=base west,inner sep=0pt,outer sep=0pt,text={rgb,1:red,0;green,0;blue,0},rotate=0,font=\fontsize{8.4315}{8.4315}\selectfont\rmfamily\upshape] at (103.70976,93.5328) {+};
\node[anchor=base west,inner sep=0pt,outer sep=0pt,text={rgb,1:red,0;green,0;blue,0},rotate=0,font=\fontsize{12.045}{12.045}\selectfont\rmfamily\itshape] at (91.78986,30.9797) {e};
\node[anchor=base west,inner sep=0pt,outer sep=0pt,text={rgb,1:red,0;green,0;blue,0},rotate=0,font=\fontsize{8.4315}{8.4315}\selectfont\rmfamily\upshape] at (97.85939,35.2172) {$-$};
\node[anchor=base west,inner sep=0pt,outer sep=0pt,text={rgb,1:red,0;green,0;blue,0},rotate=0,font=\fontsize{12.045}{12.045}\selectfont\rmfamily\itshape] at (40.13669,37.27072) {d};
\node[anchor=base west,inner sep=0pt,outer sep=0pt,text={rgb,1:red,0;green,0;blue,0},rotate=0,font=\fontsize{8.4315}{8.4315}\selectfont\rmfamily\upshape] at (46.13669,35.68166) {1};
\node[anchor=base west,inner sep=0pt,outer sep=0pt,text={rgb,1:red,0;green,0;blue,0},rotate=0,font=\fontsize{9.03375}{9.03375}\selectfont\rmfamily\itshape] at (23.58589,66.70976) {a};
\node[anchor=base west,inner sep=0pt,outer sep=0pt,text={rgb,1:red,0;green,0;blue,0},rotate=0,font=\fontsize{6.323625}{6.323625}\selectfont\rmfamily\upshape] at (28.09487,65.51913) {1};
\node[anchor=base west,inner sep=0pt,outer sep=0pt,text={rgb,1:red,0;green,0;blue,0},rotate=0,font=\fontsize{12.045}{12.045}\selectfont\rmfamily\itshape] at (13.81047,86.99843) {b};
\node[anchor=base west,inner sep=0pt,outer sep=0pt,text={rgb,1:red,0;green,0;blue,0},rotate=0,font=\fontsize{8.4315}{8.4315}\selectfont\rmfamily\upshape] at (19.81047,85.40937) {1};
\node[anchor=base west,inner sep=0pt,outer sep=0pt,text={rgb,1:red,0;green,0;blue,0},rotate=0,font=\fontsize{12.045}{12.045}\selectfont\rmfamily\itshape] at (48.91247,81.05429) {c};
\node[anchor=base west,inner sep=0pt,outer sep=0pt,text={rgb,1:red,0;green,0;blue,0},rotate=0,font=\fontsize{8.4315}{8.4315}\selectfont\rmfamily\upshape] at (54.2402,79.46523) {2};
\end{scope}
\end{scope}
\end{scope}
\end{tikzpicture}}\hspace{12mm}
\adjustbox{height=44mm}{
\begin{tikzpicture}[x=1bp,y=1bp]
\path[use as bounding box] (0,0) rectangle (210.15,167.33);
\begin{scope}
\clip (0,0) rectangle (210.15,167.33);
\begin{scope}
\path[fill={rgb,1:red,1;green,1;blue,1},fill opacity=1] (0,0) -- (210.148,0) -- (210.148,167.328) -- (0,167.328) -- cycle;
\begin{scope}
\clip (2.51992,2.51992) -- (207.62792,2.51992) -- (207.62792,164.80792) -- (2.51992,164.80792) -- cycle;
\path[fill={rgb,1:red,1;green,1;blue,1},fill opacity=1,draw={rgb,1:red,0;green,0;blue,0},draw opacity=1,line width=0.72bp,line cap=butt,line join=miter,miter limit=10] (76.5273,112.211) -- (90.8007,112.211) -- (90.8007,126.4844) -- (76.5273,126.4844) -- cycle;
\path[fill={rgb,1:red,1;green,1;blue,1},fill opacity=1,draw={rgb,1:red,0;green,0;blue,0},draw opacity=1,line width=0.72bp,line cap=butt,line join=miter,miter limit=10] (90.8008,112.211) -- (140.7574,112.211) -- (140.7574,162.168) -- (90.8008,162.168) -- cycle;
\path[fill={rgb,1:red,1;green,1;blue,1},fill opacity=1,draw={rgb,1:red,0;green,0;blue,0},draw opacity=1,line width=0.72bp,line cap=butt,line join=miter,miter limit=10] (133.621,40.8441) -- (204.9878,40.8441) -- (204.9878,112.2105) -- (133.621,112.2105) -- cycle;
\path[fill={rgb,1:red,1;green,1;blue,1},fill opacity=1,draw={rgb,1:red,0;green,0;blue,0},draw opacity=1,line width=0.72bp,line cap=butt,line join=miter,miter limit=10] (119.347,40.8441) -- (133.6204,40.8441) -- (133.6204,55.1171) -- (119.347,55.1171) -- cycle;
\path[fill={rgb,1:red,1;green,1;blue,1},fill opacity=1,draw={rgb,1:red,0;green,0;blue,0},draw opacity=1,line width=0.72bp,line cap=butt,line join=miter,miter limit=10] (69.3906,5.16055) -- (119.3472,5.16055) -- (119.3472,55.11715) -- (69.3906,55.11715) -- cycle;
\path[fill={rgb,1:red,1;green,1;blue,1},fill opacity=1,draw={rgb,1:red,0;green,0;blue,0},draw opacity=1,line width=0.72bp,line cap=butt,line join=miter,miter limit=10] (5.16055,55.1172) -- (76.52735,55.1172) -- (76.52735,126.484) -- (5.16055,126.484) -- cycle;
\path[fill={rgb,1:red,1;green,1;blue,1},fill opacity=1,draw={rgb,1:red,0;green,0;blue,0},draw opacity=1,line width=2.230715bp,line cap=butt,line join=miter,miter limit=10] (76.5273,55.1172) -- (133.6207,55.1172) -- (133.6207,112.2106) -- (76.5273,112.2106) -- cycle;
\path[draw={rgb,1:red,0;green,0;blue,0},draw opacity=1,line width=2.230715bp,line cap=rect,line join=round,miter limit=10] (76.5273,55.1172) -- (76.5273,126.484);
\end{scope}
\begin{scope}
\clip (70.5273,49.1172) -- (82.5273,49.1172) -- (82.5273,61.1172) -- (70.5273,61.1172) -- cycle;
\path[fill={rgb,1:red,0;green,0;blue,0},fill opacity=1,draw={rgb,1:red,0;green,0;blue,0},draw opacity=1,line width=1bp,line cap=butt,line join=round,miter limit=10] (76.5273,54.1172) .. controls (76.7926,54.1172) and (77.0469,54.2227) .. (77.2344,54.4102) .. controls (77.4219,54.5977) and (77.5273,54.852) .. (77.5273,55.1172) .. controls (77.5273,55.3824) and (77.4219,55.6367) .. (77.2344,55.8242) .. controls (77.0469,56.0121) and (76.7926,56.1172) .. (76.5273,56.1172) .. controls (76.2621,56.1172) and (76.0078,56.0121) .. (75.8203,55.8242) .. controls (75.6328,55.6367) and (75.5273,55.3824) .. (75.5273,55.1172) .. controls (75.5273,54.852) and (75.6328,54.5977) .. (75.8203,54.4102) .. controls (76.0078,54.2227) and (76.2621,54.1172) .. (76.5273,54.1172) -- cycle;
\end{scope}
\begin{scope}
\clip (70.5273,120.484) -- (82.5273,120.484) -- (82.5273,132.484) -- (70.5273,132.484) -- cycle;
\path[fill={rgb,1:red,0;green,0;blue,0},fill opacity=1,draw={rgb,1:red,0;green,0;blue,0},draw opacity=1,line width=1bp,line cap=butt,line join=round,miter limit=10] (76.5273,125.484) .. controls (76.7926,125.484) and (77.0469,125.589) .. (77.2344,125.777) .. controls (77.4219,125.964) and (77.5273,126.219) .. (77.5273,126.484) .. controls (77.5273,126.749) and (77.4219,127.004) .. (77.2344,127.191) .. controls (77.0469,127.379) and (76.7926,127.484) .. (76.5273,127.484) .. controls (76.2621,127.484) and (76.0078,127.379) .. (75.8203,127.191) .. controls (75.6328,127.004) and (75.5273,126.749) .. (75.5273,126.484) .. controls (75.5273,126.219) and (75.6328,125.964) .. (75.8203,125.777) .. controls (76.0078,125.589) and (76.2621,125.484) .. (76.5273,125.484) -- cycle;
\end{scope}
\begin{scope}
\node[anchor=base west,inner sep=0pt,outer sep=0pt,text={rgb,1:red,0;green,0;blue,0},rotate=0,font=\fontsize{9.03375}{9.03375}\selectfont\rmfamily\itshape] at (79.1641,117.019) {a};
\node[anchor=base west,inner sep=0pt,outer sep=0pt,text={rgb,1:red,0;green,0;blue,0},rotate=0,font=\fontsize{6.323625}{6.323625}\selectfont\rmfamily\upshape] at (83.67308,115.82837) {1};
\node[anchor=base west,inner sep=0pt,outer sep=0pt,text={rgb,1:red,0;green,0;blue,0},rotate=0,font=\fontsize{12.045}{12.045}\selectfont\rmfamily\itshape] at (110.27898,134.57957) {c};
\node[anchor=base west,inner sep=0pt,outer sep=0pt,text={rgb,1:red,0;green,0;blue,0},rotate=0,font=\fontsize{8.4315}{8.4315}\selectfont\rmfamily\upshape] at (115.60711,132.99051) {2};
\node[anchor=base west,inner sep=0pt,outer sep=0pt,text={rgb,1:red,0;green,0;blue,0},rotate=0,font=\fontsize{12.045}{12.045}\selectfont\rmfamily\itshape] at (162.80441,73.57101) {e};
\node[anchor=base west,inner sep=0pt,outer sep=0pt,text={rgb,1:red,0;green,0;blue,0},rotate=0,font=\fontsize{8.4315}{8.4315}\selectfont\rmfamily\upshape] at (168.87394,77.80851) {$-$};
\node[anchor=base west,inner sep=0pt,outer sep=0pt,text={rgb,1:red,0;green,0;blue,0},rotate=0,font=\fontsize{9.03375}{9.03375}\selectfont\rmfamily\itshape] at (121.98414,45.65221) {a};
\node[anchor=base west,inner sep=0pt,outer sep=0pt,text={rgb,1:red,0;green,0;blue,0},rotate=0,font=\fontsize{6.323625}{6.323625}\selectfont\rmfamily\upshape] at (126.49312,44.46158) {2};
\node[anchor=base west,inner sep=0pt,outer sep=0pt,text={rgb,1:red,0;green,0;blue,0},rotate=0,font=\fontsize{12.045}{12.045}\selectfont\rmfamily\itshape] at (89.36932,26.89048) {c};
\node[anchor=base west,inner sep=0pt,outer sep=0pt,text={rgb,1:red,0;green,0;blue,0},rotate=0,font=\fontsize{8.4315}{8.4315}\selectfont\rmfamily\upshape] at (95.43885,31.12798) {$\prime$};
\node[anchor=base west,inner sep=0pt,outer sep=0pt,text={rgb,1:red,0;green,0;blue,0},rotate=0,font=\fontsize{12.045}{12.045}\selectfont\rmfamily\itshape] at (35.34435,88.19128) {e};
\node[anchor=base west,inner sep=0pt,outer sep=0pt,text={rgb,1:red,0;green,0;blue,0},rotate=0,font=\fontsize{8.4315}{8.4315}\selectfont\rmfamily\upshape] at (40.67208,86.60222) {1};
\node[anchor=base west,inner sep=0pt,outer sep=0pt,text={rgb,1:red,0;green,0;blue,0},rotate=0,font=\fontsize{12.045}{12.045}\selectfont\rmfamily\itshape] at (99.57438,81.14831) {d};
\node[anchor=base west,inner sep=0pt,outer sep=0pt,text={rgb,1:red,0;green,0;blue,0},rotate=0,font=\fontsize{8.4315}{8.4315}\selectfont\rmfamily\upshape] at (105.57438,79.55925) {1};
\end{scope}
\end{scope}
\end{scope}
\end{tikzpicture}}
\caption{The coronas centered at $c_2$ (left) and $d_1$ (right) in the eight-tile construction. Thick lines mark the bottom side of $e'$ and the east side of $e_1$, respectively.}
\label{fig:c1-eight-crowns}
\end{figure}
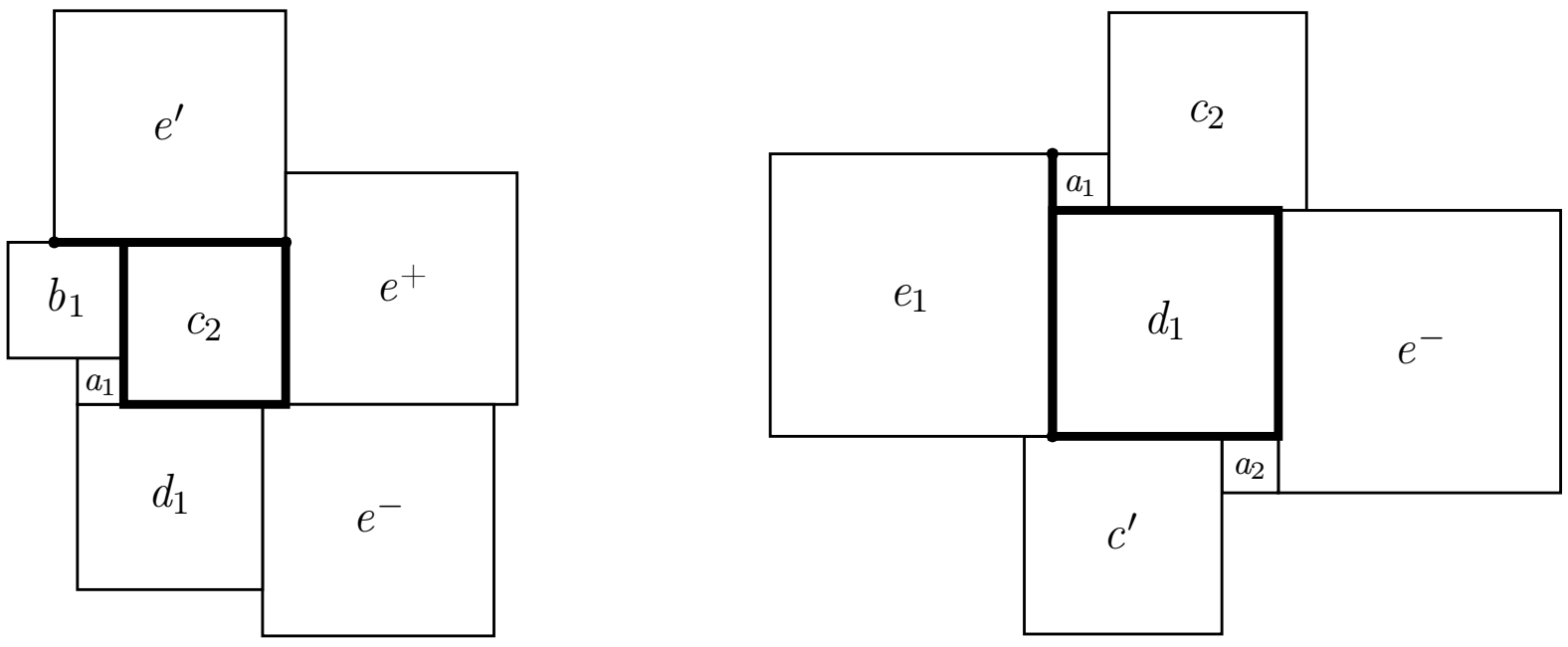

Within this range, further assembly of the coronas gives the eight-tile fundamental region $F_8$ in Figure~\ref{fig:c1-planes}(a), containing two tiles of each of sizes $a,c,e$ and one of each of sizes $b,d$.

Another corona system exists in the same range, with signature tuple
\[
\bigl(b.c.d.e\,;\ a.e.c.a.e.c\,;\ e.d.c.d.a.b\,;\
      a.c.c.e.e.e\,;\ e.d.e.d.c.b.a.d\bigr).
\]
This system gives the same side-length relations but a different local assembly: to the east of $c_1$, the eastern neighbor of $a_1$, place a tile $d_2$ with its bottom side aligned with that of $c_1$. The remaining segment of length $3a-b$ on the bottom side of $c_1$ meets $c_2$. Continuing the assembly gives the nine-tile fundamental region $F_9$ in Figure~\ref{fig:c1-planes}(c), containing two tiles of each of sizes $a,c,d,e$ and one $b$-tile.

\begin{figure}[!htbp]\centering
\adjustbox{width=.94\linewidth}{\input{figures/lineart/five_classification/figures/c1_comparison.tex}}
\caption{The eight- and nine-tile constructions for the side-length family $\mathcal C_1$ on either side of $b=3a$. Arrows indicate the contact segments that change.}
\label{fig:c1-planes}
\end{figure}

As Figure~\ref{fig:c1-planes} shows, the contact segment of length $3a-b$ shrinks as $b$ increases, and its endpoints coincide at $b=3a$. For $b>3a$, their order is reversed and a new contact segment of length $b-3a$ appears. In the eight-tile construction (Figure~\ref{fig:c1-planes}(a),(b)), the original $c$--$e$ contact becomes a $d$--$e$ contact, changing the corona signatures of $c,d,e$. In the nine-tile construction (Figure~\ref{fig:c1-planes}(c),(d)), the original $c$--$c$ contact becomes a $d$--$d$ contact, changing only the corona signatures of $c,d$. The $a$- and $b$-corona signatures remain unchanged in both constructions. Continuing the assembly with the modified contacts again gives eight- and nine-tile periodic constructions for $b>3a$.

Corresponding boundary portions of these fundamental regions match under translation, and their copies cover the plane without overlap. Checking each contact segment shows that no two tiles share a full side in either open interval, so the resulting tilings are unilateral. They also admit a global half-turn about the center of a $b$-tile. Modulo the period lattice, this half-turn interchanges the two representatives of each of sizes $a,c,e$. It also interchanges the two $d$-representatives in the nine-tile construction, while the eight-tile construction has only one $d$-representative. Together with the period translations, this proves equitransitivity for each tile size in both constructions.

The four cases above are distinguished by the edge-neighbor configuration of a $c$-tile. For $2a<b<3a$, each $c$-tile has six edge-neighbors; for $b>3a$, it has five. Within either parameter interval, each $c$-tile has one $d$-type edge-neighbor in the eight-tile construction and two in the nine-tile construction. Enumeration followed by identification of congruent tilings shows that, for a fixed generic set of side lengths in either interval, these are exactly the two tilings. Across both intervals, this gives four tilings, corresponding to \mbox{panels 001--004} of Figure~\ref{fig:c-atlas} in the appendix.

At $b=3a$, two $e$-tiles in the eight-tile construction share a full side, so this construction ceases to be unilateral. The nine-tile construction remains valid and admits two kinds of strip sliding at this ratio.

\endgroup

\subsubsection{\texorpdfstring{\rev{Two strip-sliding constructions at $b=3a$}}{Two strip-sliding constructions at b=3a}}\label{sec:c-motion}
\begingroup\color{black}
\captionsetup{font={small,color=black},labelfont={color=black}}

At this critical ratio, the side lengths are
\[
(a,b,c,d,e)=(1,3,4,5,6).
\]
The eight-tile construction is no longer unilateral because two $e$-tiles share a full side. The periodic representatives of the nine-tile construction, however, form a rectangle $F$ of width $d+e=2c+b=11$ and height $e+c+d=15$. Arranging aligned copies of this rectangle gives the tiling in Figure~\ref{fig:c-two-slides}(a).

Take the full vertex marked in Figure~\ref{fig:c-two-slides}(a) as the origin $O$. Choose the horizontal and vertical fault lines through $O$ as the $x$- and $y$-axes, with positive directions to the right and upward. The reference rectangle above and to the right of the origin is
\[
F=[0,11]\times[0,15].
\]
Repeating $F$ vertically or horizontally gives vertical or horizontal strips, respectively.

In the following constructions, the same offset rule is applied to every strip in the plane. For vertical sliding, each strip is shifted upward by $y$ relative to its left neighbor; for horizontal sliding, each strip is shifted to the right by $x$ relative to the strip below it. Once one strip is fixed, this rule determines the positions of all remaining strips successively. Keeping the coordinate system fixed, we examine the vertical and horizontal seams through $O$ in turn.

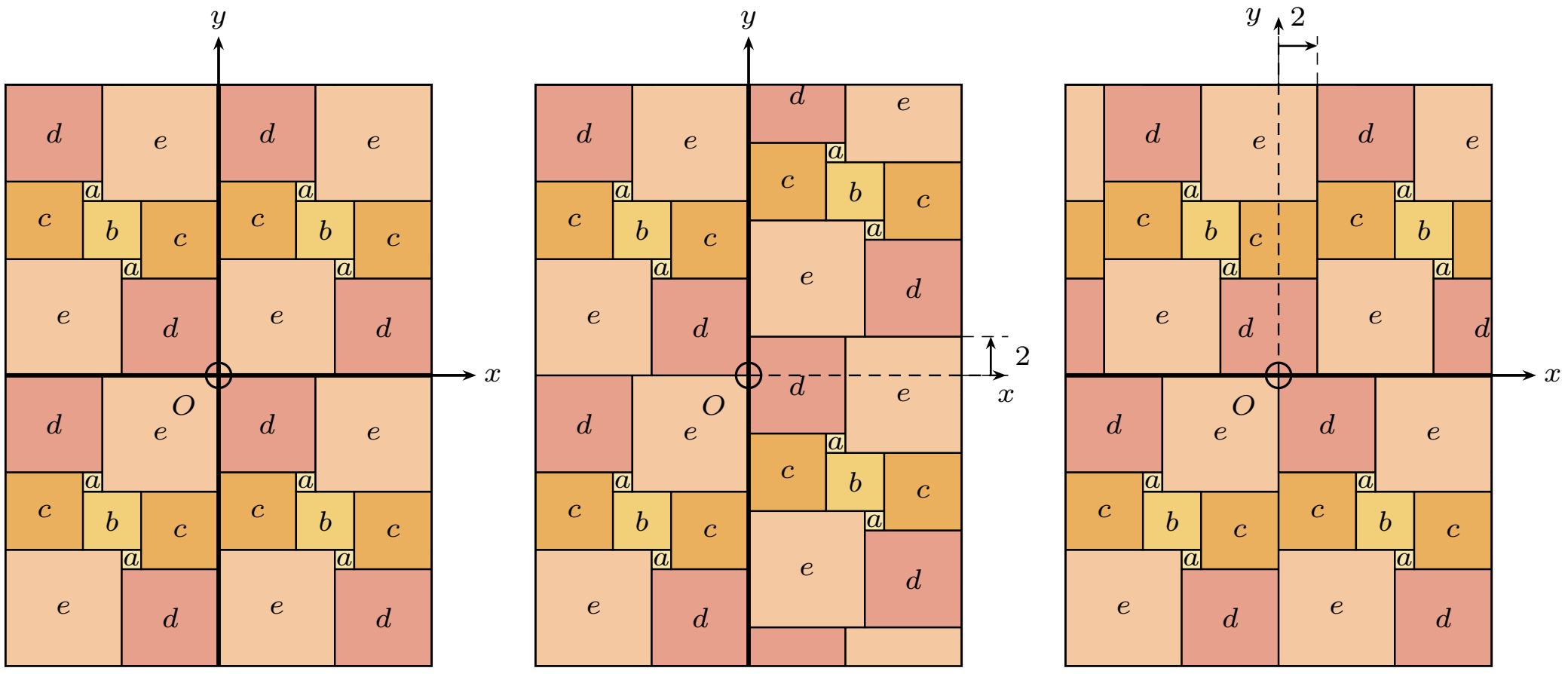
\begin{figure}[!htbp]\centering
\begingroup
\color{black}
\definecolor{cslidea}{HTML}{F7E7AF}
\definecolor{cslideb}{HTML}{F1D079}
\definecolor{cslidec}{HTML}{EAB05D}
\definecolor{cslided}{HTML}{E6A08B}
\definecolor{cslidee}{HTML}{F4C8A0}
\begin{tikzpicture}[
  x=.17cm,y=.17cm,
  draw=black,text=black,
  line join=miter,line cap=butt,
  every node/.style={text=black,fill=none,inner sep=0pt,
    font=\fontsize{7}{8}\selectfont}
]
  \path[use as bounding box] (0,-3.5) rectangle (77,35);
  \foreach \panel/\panelshift/\horizontalshift/\verticalshift in {
    0/0/0/0,1/4.65/0/2,2/9.3/2/0}{
    \begin{scope}[xshift=\panelshift cm]
      \begin{scope}
        \clip (0,0) rectangle (22,30);
        \foreach \m in {-1,0,1,2}{
          \foreach \n in {-1,0,1,2}{
            \foreach \px/\py/\side/\tilelabel in {
              0/0/6/e,6/0/5/d,6/5/1/a,
              0/6/4/c,4/6/3/b,7/5/4/c,
              4/9/1/a,0/10/5/d,5/9/6/e}{
              \pgfmathsetmacro{\tilex}{11*\m+\horizontalshift*\n+\px}
              \pgfmathsetmacro{\tiley}{15*\n+\verticalshift*\m+\py}
              \edef\slidetilecolor{cslide\tilelabel}
              \draw[fill=\slidetilecolor,line width=.45pt]
                (\tilex,\tiley) rectangle ({\tilex+\side},{\tiley+\side});
              \pgfmathsetmacro{\labelx}{\tilex+\side/2}
              \pgfmathsetmacro{\labely}{\tiley+\side/2}
              \ifnum\panel=2
                \pgfmathsetmacro{\labelx}{\labelx-((abs(\labelx-11)<.6)&&(\labely>15))*1.2}
              \fi
              \pgfmathtruncatemacro{\showlabel}{
                (\labelx>.4)&&(\labelx<21.6)&&(\labely>.4)&&(\labely<29.6)}
              \ifnum\showlabel=1
                \node at (\labelx,\labely) {$\tilelabel$};
              \fi
            }
          }
        }
      \end{scope}
      \draw[line width=.5pt] (0,0) rectangle (22,30);
      \ifcase\panel
        \draw[line width=1.1pt] (11,0)--(11,30) (0,15)--(22,15);
        \draw[-{Stealth[length=1.2mm,width=.9mm]},line width=.7pt]
          (11,15)--(24.3,15) node[anchor=west,xshift=1.5pt] {$x$};
        \draw[-{Stealth[length=1.2mm,width=.9mm]},line width=.7pt]
          (11,15)--(11,32.5) node[anchor=south,yshift=1.5pt] {$y$};
        \draw[line width=.6pt] (11,15) circle[radius=.65];
        \node[anchor=north east] at (9.9,14) {$O$};
        \node[font=\small] at (11,-2.4) {(a) $\mathcal T_0=\mathcal U_0$};
      \or
        \draw[line width=1.1pt] (11,0)--(11,30);
        \draw[densely dashed,-{Stealth[length=1.2mm,width=.9mm]},line width=.45pt]
          (11,15)--(24.3,15);
        \node[anchor=north] at (24.3,14.3) {$x$};
        \draw[-{Stealth[length=1.2mm,width=.9mm]},line width=.7pt]
          (11,15)--(11,32.5) node[anchor=south,yshift=1.5pt] {$y$};
        \draw[line width=.6pt] (11,15) circle[radius=.65];
        \node[anchor=north east] at (9.9,14) {$O$};
        \draw[densely dashed,line width=.3pt] (22,15)--(24.4,15) (22,17)--(24.4,17);
        \draw[-{Stealth[length=1.1mm,width=.85mm]},line width=.5pt]
          (23.5,15)--(23.5,17);
        \node[anchor=west] at (24.7,16) {$2$};
        \node[font=\small] at (11,-2.4) {(b) $\mathcal T_2$};
      \or
        \draw[line width=1.1pt] (0,15)--(22,15);
        \draw[-{Stealth[length=1.2mm,width=.9mm]},line width=.7pt]
          (11,15)--(24.3,15) node[anchor=west,xshift=1.5pt] {$x$};
        \draw[densely dashed,-{Stealth[length=1.2mm,width=.9mm]},line width=.45pt]
          (11,15)--(11,33.5);
        \node[anchor=east] at (10.2,33.5) {$y$};
        \draw[line width=.6pt] (11,15) circle[radius=.65];
        \node[anchor=north east] at (9.9,14) {$O$};
        \draw[densely dashed,line width=.3pt] (11,30)--(11,32.5) (13,30)--(13,32.5);
        \draw[-{Stealth[length=1.1mm,width=.85mm]},line width=.5pt]
          (11,32)--(13,32);
        \node[anchor=south] at (12,33) {$2$};
        \node[font=\small] at (11,-2.4) {(c) $\mathcal U_2$};
      \fi
    \end{scope}
  }
\end{tikzpicture}
\endgroup
\caption{The common aligned construction and the two strip-sliding constructions.}
\label{fig:c-two-slides}
\end{figure}

\noindent\textbf{Vertical sliding.}
Fix the strip to the left of the $y$-axis. In the right strip, move the lower left corner of the $e$-tile originally based at $O$ to $(0,y)$, and denote the resulting tiling by $\mathcal T_y$. Each strip has vertical period $15$, and displacements differing by $15$ give the same tiling. It therefore suffices to take
\[
0\le y<15.
\]
Here $y=0$ is the aligned position, and $y=2$ shifts the right strip upward by two units.

Moving upward along the seam from the origin, the left strip contains $d,c,e$ tiles in that order, whose sides occupy
\[
[0,5],\qquad[5,9],\qquad[9,15].
\]
The right strip contains $e,c,d$ tiles in that order; after sliding, their sides occupy
\[
[y,y+6],\qquad[y+6,y+10],\qquad[y+10,y+15].
\]
Comparing sides of equal length across the seam modulo the vertical period $15$ shows that full-side contacts of types $d$--$d$, $e$--$e$, and $c$--$c$ occur at $y=5,9,14$, respectively. Within a strip, the only edge contacts between tiles of the same size are $e$--$e$ segments of length $1$. Thus the parameter range allowed by unilaterality is exactly
\[
y\in[0,5)\cup(5,9)\cup(9,14)\cup(14,15).
\]

\noindent\textbf{Horizontal sliding.}
Fix the strip below the $x$-axis. In the upper strip, move the lower left corner of the $e$-tile originally based at $O$ to $(x,0)$, and denote the resulting tiling by $\mathcal U_x$. Each strip has horizontal period $11$, and displacements differing by $11$ give the same tiling. It therefore suffices to take
\[
0\le x<11.
\]
Here $x=0$ is the aligned position, and $x=2$ shifts the upper strip to the right by two units.

Moving to the right along the seam from the origin, the $d$- and $e$-sides of the lower strip occupy
\[
[0,5],\qquad[5,11],
\]
whereas the $e$- and $d$-sides of the upper strip occupy
\[
[x,x+6],\qquad[x+6,x+11].
\]
Modulo the horizontal period $11$, full-side contacts between tiles of the same size occur simultaneously for both sizes only at $x=5$. Within a strip, the only edge contacts between tiles of the same size are $c$--$c$ segments of length $3$. Thus the parameter range allowed by unilaterality is exactly
\[
x\in[0,5)\cup(5,11).
\]

For either sliding direction, the tilings in different admissible intervals are distinct, but the internal strip configuration and arrangement rule remain unchanged. They differ only in the relative translations of adjacent strips. We therefore count the vertical and horizontal constructions as one sliding family each.

\noindent\textbf{Equitransitivity and identification up to congruence.}
Offsetting the strips along the fault lines still covers the plane without overlap. The rectangle $F$ is invariant under a half-turn about the center of its $b$-tile, which interchanges the two representatives of every other size. Since adjacent strips have the same relative offset, this half-turn also interchanges corresponding strips on opposite sides of the central strip and hence preserves the entire tiling. Together with the period translations, it gives equitransitivity for each tile size in both constructions. Moreover, the $a$- and $b$-tiles remain adjacent within each strip, so all these tilings belong to the $C$ branch.

Each $b$-tile has $c$-tiles as edge-neighbors only on its left and right sides, aligned at the bottom on the left and at the top on the right. Consequently, a congruence between two such tilings can only be a translation or a half-turn. Each copy of $F$ contains just one $b$-tile. Comparing the centers of $b$-tiles in adjacent strips determines $y$ modulo $15$ or $x$ modulo $11$, respectively. Thus distinct parameters within the chosen range give noncongruent tilings in each sliding family.

If the two families contain congruent tilings, such a tiling must have both a horizontal period of length $11$ and a vertical period of length $15$. The positions of the $b$-tile centers then give $x=y=0$. Hence the two families intersect only at the aligned tiling $\mathcal T_0=\mathcal U_0$, and are counted separately according to their distinct strip constructions.

At the ratio $1:3:4:5:6$, the families $\mathcal C_1,\mathcal C_{17},\mathcal C_{23}$ intersect. Enumeration and identification up to congruence show that, besides the two sliding families above, $\mathcal C_{17}$ and $\mathcal C_{23}$ give four and five tilings, respectively, and four further tilings occur only at this ratio. This gives thirteen tilings, or fifteen classes when the two sliding families are included.

The parameter ranges and counts for the individual families appear in Table~\ref{tab:c-families} in the appendix, the counts at special ratios in Table~\ref{tab:c-special}, and all constructions in Figure~\ref{fig:c-atlas}.

\endgroup

\subsection{The \texorpdfstring{$N$}{N} branch}\label{sec:branch-n}
In the $N$ branch, $a$- and $b$-tiles are not edge-adjacent. \revcurrent{The program yields thirty-eight two-parameter side-length families and the isolated ratio \mbox{$1:3:6:9:11$} in this branch. We first analyze the two possibilities for the smallest non-vortex tile, using $\mathcal N_1,\mathcal N_{21}$ to illustrate the side-length relations and periodic constructions. We then use $\mathcal N_3$ to discuss changes in the coronas and strip sliding.}

\subsubsection{\revcurrent{Two cases for the smallest non-vortex tile and representative constructions}}
\begingroup\color{black}
\captionsetup{font={small,color=black},labelfont={color=black}}

By Corollaries~\ref{cor:min-nonvortex} and~\ref{cor:N-vortices}, the smallest non-vortex tile in the $N$ branch must be a $d$-tile or an $e$-tile, and one of its sides is partitioned by the full sides of exactly two smaller tiles of different sizes. If the smallest non-vortex tile has size $d$, then, since $a$- and $b$-tiles are not adjacent, we must have
\[
d=a+c\qquad\text{or}\qquad d=b+c.
\]
If the $d$-tiles are also vortices, the smallest non-vortex tile has size $e$, and the corresponding full-edge partition gives
\[
e\in\{a+c,\ a+d,\ b+c,\ b+d,\ c+d\}.
\]

A full-edge partition must be distinguished from a numerical relation among side lengths. For example, the family $\mathcal N_{17}$ satisfies $c=a+b$, but no side of a $c$-tile is partitioned by the full sides of an $a$-tile and a $b$-tile. We give representative constructions for the two cases above.

\noindent\textbf{The smallest non-vortex tile has size $d$ ($\mathcal N_1$).}
Consider the corona system with the following tuple of signatures:
\[
\bigl(c.c.d.e\,;\ e.c.e.c\,;\ d.a.c.a.e.b.e\,;\
      a.c.e.a.c.e\,;\ b.c.a.d.c.b.c.a.d.c\bigr).
\]
Match the tiles shared by adjacent coronas and consider the two coronas in Figure~\ref{fig:nf-crowns}. The bottom sides of $a_1,c_2$ partition the top side of $d_1$, so
\[
d=a+c.
\]
At the top side of $e_1$, the rows $b_1,c_1$ and $e_1,a_1$ have matching left and right endpoints. At its right side, the columns $e_1,b_2$ and $a_1,d_1,c_3$ have matching top and bottom endpoints. Comparing the row widths and column heights gives
\[
b+c=e+a,\qquad e+b=a+d+c.
\]

\begin{figure}[!htbp]\centering
\adjustbox{height=44mm}{\input{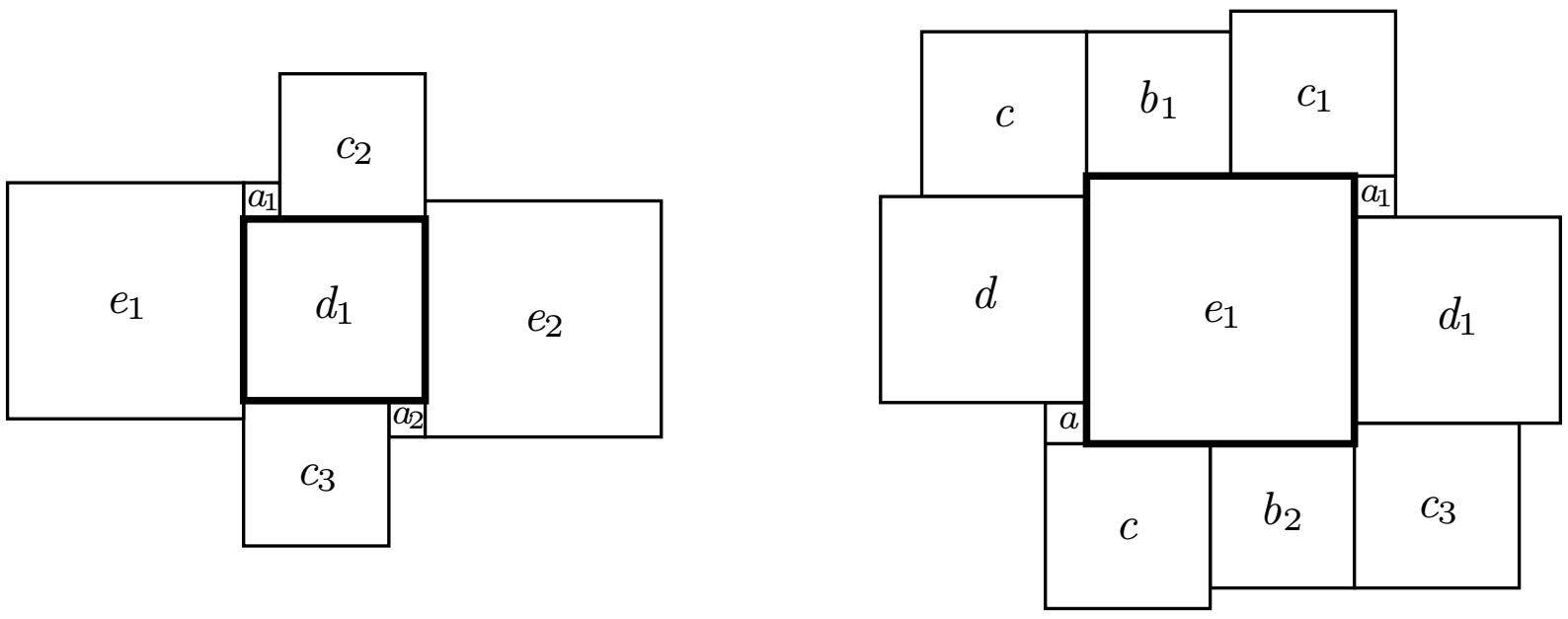}}
\caption{The two coronas used to derive the side lengths of $\mathcal N_1$. Thick lines outline the central tiles $d_1,e_1$, respectively.}\label{fig:nf-crowns}
\end{figure}

Solving these relations, the strict ordering condition is equivalent to $b>3a$, giving the family
\begin{equation}\label{eq:nf-one}
\mathcal N_1:\quad (a,b,c,d,e)=(a,b,2b-3a,2b-2a,3b-4a),\qquad b>3a.
\end{equation}

Complete this corona system to obtain the seven-tile region $F$ in Figure~\ref{fig:nf-region}, with two tiles of each of sizes $a,c$ and one of each of sizes $b,d,e$. Repeating $F$ in the arrangement shown yields copies whose boundaries match segment by segment and which cover the plane without overlap, producing a periodic tiling.

The only adjacent tiles of the same size are $c$-tiles, whose common segment has length $c-a<c$; hence the tiling is unilateral. A half-turn about the center of $d_1$ preserves the tiling, interchanges the two $a$-tiles, and maps one $c$-tile to a period translate of the other. Each of the remaining sizes occurs once in $F$. Together with the period translations, this gives equitransitivity for each tile size. Each $a$-tile has two $c$-tiles, one $d$-tile, and one $e$-tile as edge-neighbors, so the tiling belongs to the $N$ branch.

\begin{figure}[!htbp]\centering
\adjustbox{width=.82\linewidth}{\input{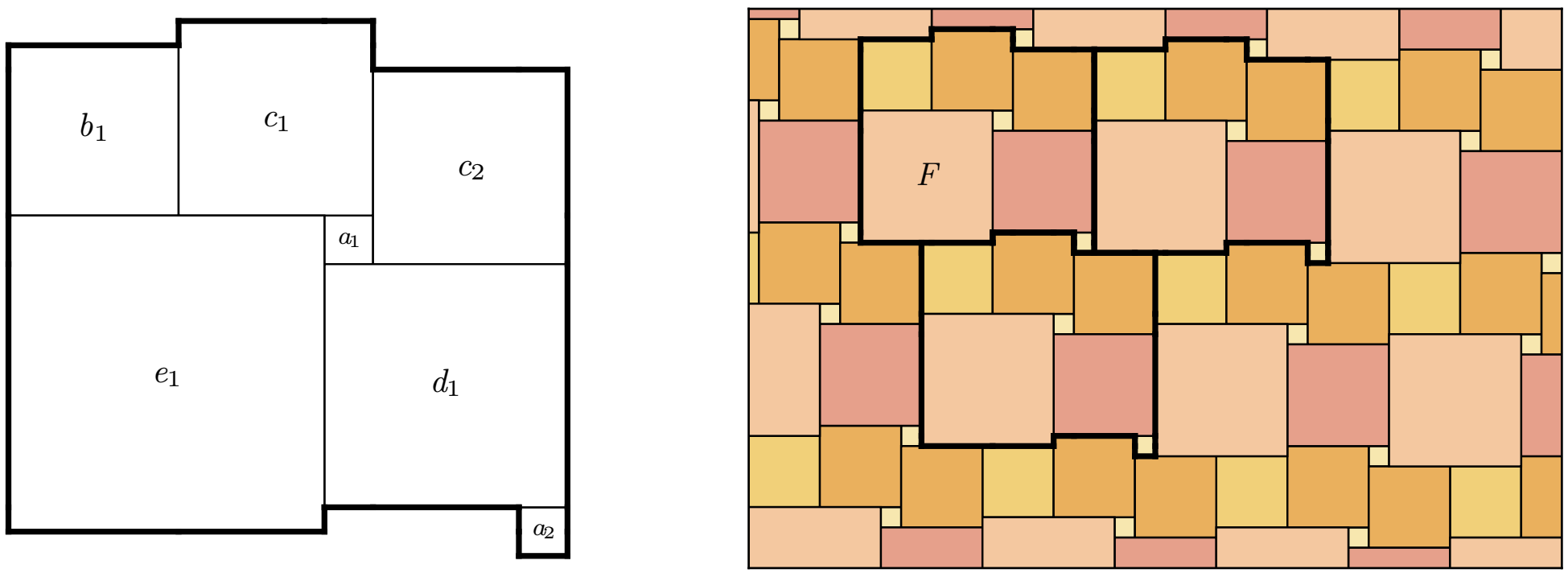}}
\caption{The periodic tiling (right) obtained from the seven-tile region $F$ (left). Thick lines outline $F$ and its translates.}\label{fig:nf-region}
\end{figure}

\noindent\textbf{The smallest non-vortex tile has size $e$ ($\mathcal N_{21}$).}
Consider the corona system with the following tuple of signatures:
\[
\bigl(d.e.d.e\,;\ c.e.c.e\,;\ b.e.d.d.e\,;\
      a.e.c.d.c.e.e\,;\ a.d.c.b.c.d.e.d\bigr).
\]
Here the $d$-tiles are vortices. Matching the tiles shared by adjacent coronas gives Figure~\ref{fig:nf-n21}(a). The top sides of $d_0,a_0$ partition the bottom side of $e_2$, while the bottom sides of $c_0,b_0$ partition the top side of $e_1$. Hence
\[
e=a+d=b+c.
\]
In Figure~\ref{fig:nf-n21}(a), the height difference between the dashed line and the bottom side of $e_0$ is $a+e-d$ when measured on the $d_0$ side, and $c-b$ when measured on the side of the bottom-aligned tiles $c_0,b_0$. Thus
\[
c-b=a+e-d=2a.
\]
Solving these relations, the strict ordering condition is equivalent to $b>a$, giving
\begin{equation}\label{eq:nf-twentyone}
\mathcal N_{21}:\quad (a,b,c,d,e)=(a,b,2a+b,a+2b,2a+2b),\qquad b>a.
\end{equation}

The eight-tile region in Figure~\ref{fig:nf-n21}(b) contains one tile of each of sizes $a,b$ and two of each of sizes $c,d,e$. It extends periodically as shown in Figure~\ref{fig:nf-n21}(c). Adjacent tiles of the same size share $d$--$d$ segments of length $b-a$ or $e$--$e$ segments of length $3a+b$. Since $b>a$, both are shorter than the corresponding tile side. A half-turn about the center of a $b$-tile preserves the tiling and, modulo period translations, interchanges the two representatives of each of sizes $c,d,e$. The tiling is therefore unilateral and equitransitive for each tile size. Each $a$-tile has two $d$-tiles and two $e$-tiles as edge-neighbors, so the tiling belongs to the $N$ branch.

\begin{figure}[!htbp]\centering
\adjustbox{width=.94\linewidth}{\input{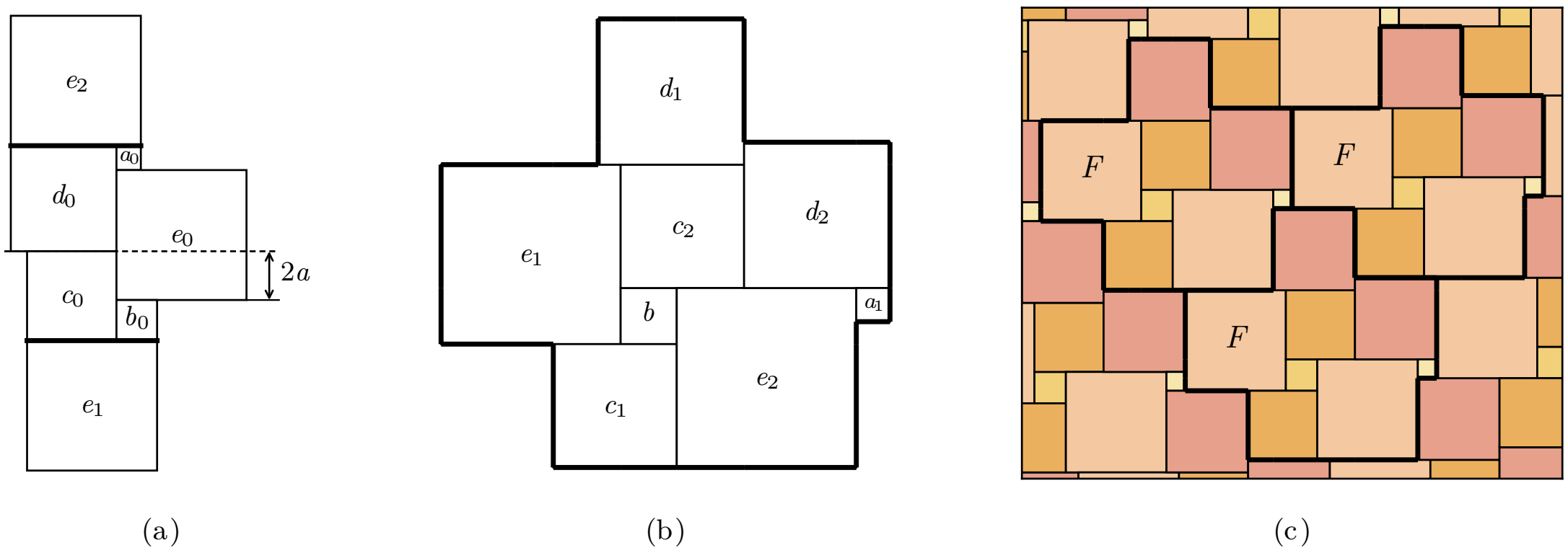}}
\caption{(a) Full-edge partitions and height comparison; (b) the eight-tile region $F$; (c) the periodic tiling. Thick lines mark the full-edge partitions in (a), outline $F$ in (b), and outline three adjacent translates in (c).}\label{fig:nf-n21}
\end{figure}

All constructions for these two families appear in Figure~\ref{fig:n-atlas} in the appendix. We next use $\mathcal N_3$ to examine the changes in coronas induced by varying side-length parameters and the strip sliding that occurs at a critical ratio.

\endgroup

\subsubsection{Corona changes in \texorpdfstring{$\mathcal N_3$}{N3} and sliding at a critical ratio}\label{sec:n-motion}
\begingroup\color{black}
\captionsetup{font={small,color=black},labelfont={color=black}}

For the side-length family
\[
\mathcal N_3:\quad
(a,b,c,d,e)=(a,b,2b-2a,2b-a,3b-3a),\qquad b>2a
\]
consider the following nine-tile periodic construction. Group an $e$-tile with the $d$-tile to its right whose top side is aligned with it. Adjacent groups have horizontal displacement $e+d=5b-4a$, while the right group has vertical offset $b-3a$ relative to the left group. The edge-adjacency at their junction changes with the sign of this offset, as shown in Figure~\ref{fig:n-step}.

For $2a<b<3a$, two $d$-tiles are edge-adjacent along a segment of length $3a-b$. For $b>3a$, two $e$-tiles instead share a segment of length $b-3a$. At $b=3a$, the top sides of the two groups are aligned, and horizontal repetition produces a fault line.

\begin{figure}[!htbp]\centering
\adjustbox{width=\linewidth}{\input{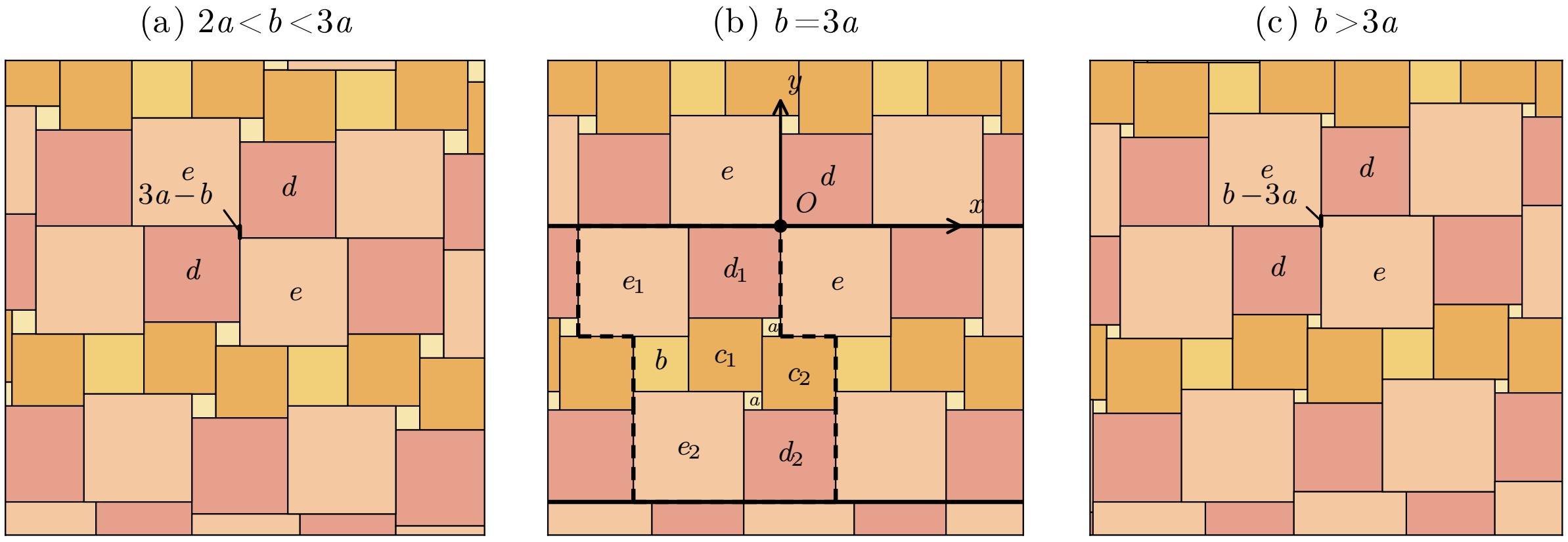}}
\caption{Patches of the periodic tilings from the same nine-tile construction in three side-length cases.}
\label{fig:n-step}
\end{figure}

Now fix $b=3a$ and set $a=1$, so that
\[
(a,b,c,d,e)=(1,3,4,5,6).
\]
In Figure~\ref{fig:n-step}(b), the bottom sides of $e_2,d_2$ at the base of the patch $F$ are aligned. The columns through $b,c_1$ satisfy
\[
e+b+e=e+c+d=15,
\]
so the top sides of $e_1,d_1$ are aligned as well. Repeating $F$ to the left and right as shown produces a strip of height $15$ and horizontal period $e+d=11$. Take the full vertex marked in Figure~\ref{fig:n-step}(b) as the origin $O$, the horizontal fault line through $O$ as the $x$-axis, and the perpendicular through $O$ as the $y$-axis, with positive directions to the right and upward.

Apply the same offset rule to every horizontal strip in the plane: each strip is shifted to the right by $x$ from its position in the original construction relative to the strip below it. Once one strip is fixed, this rule determines the positions of all remaining strips successively. Keeping the coordinate system fixed, we examine the horizontal seam through $O$.

\noindent\textbf{Horizontal sliding.}
Fix the strip below the $x$-axis. In the upper strip, move the lower right corner of the $e$-tile originally at $O$ to $(x,0)$, and denote the resulting tiling by $\mathcal V_x$. Each strip has horizontal period $11$, and displacements differing by $11$ give the same tiling. It therefore suffices to take
\[
0\le x<11.
\]
Here $x=0$ gives the original construction, and $x=2$ shifts the upper strip to the right by two units, as in Figure~\ref{fig:nm-strip}.

\begin{figure}[!htbp]\centering
\adjustbox{width=.40\linewidth}{\input{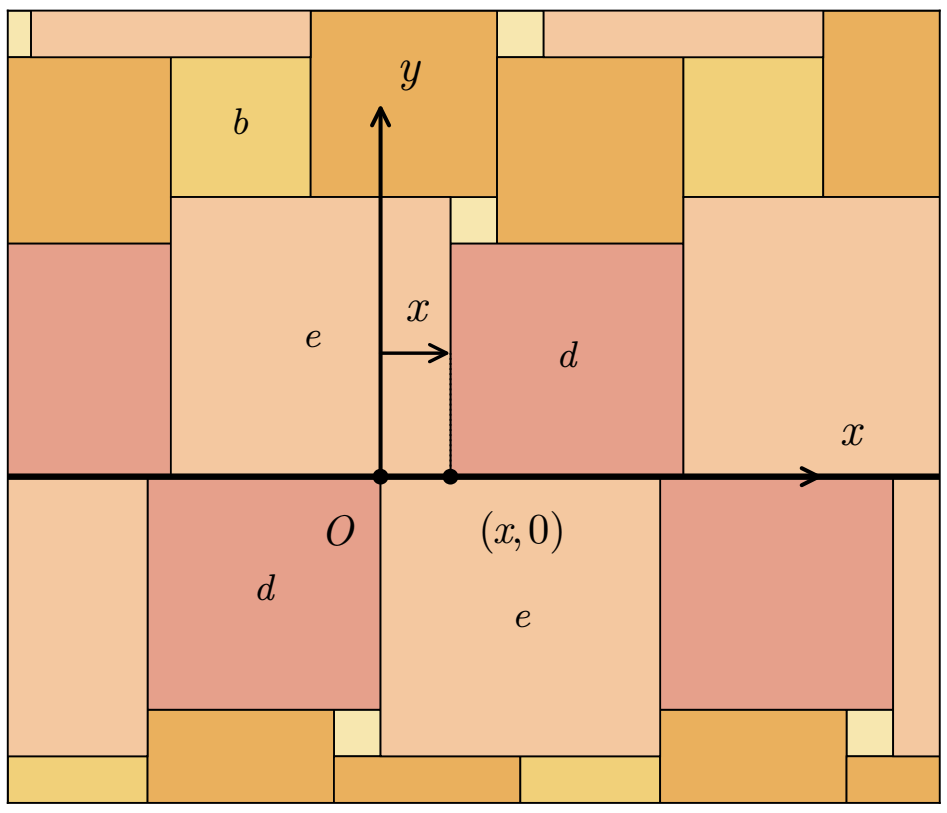}}
\caption{Sliding near the horizontal seam. The lower right corner of the upper strip's $e$-tile, originally at $O$, moves to $(x,0)$. The thick horizontal line is the strip boundary; the dashed lines and arrow indicate the relative displacement.}
\label{fig:nm-strip}
\end{figure}

Moving to the right along the seam from the origin, the $e$- and $d$-sides of the lower strip occupy
\[
[0,6],\qquad[6,11],
\]
whereas the $d$- and $e$-sides of the upper strip occupy
\[
[x,x+5],\qquad[x+5,x+11].
\]
Modulo the horizontal period $11$, full-side contacts between tiles of the same size occur simultaneously for both sizes only at $x=6$. Within a strip, only $c$-tiles are edge-adjacent to tiles of the same size, and their common segment has length $3<4=c$, consistent with unilaterality. Thus the parameter range allowed by unilaterality is exactly
\[
x\in[0,6)\cup(6,11).
\]

\Needspace{5\baselineskip}
Within the admissible range, subdivision points on opposite sides of the seam align only at $x=0,1$. At $x=0$, the full vertices shown in Figure~\ref{fig:n-step}(b) occur. Sliding to the right from this position removes the original $d$--$d$ corner contact and creates a new $e$--$e$ edge contact. At $x=1$, another $e$--$e$ contact segment shrinks to a point; further rightward sliding creates a new $d$--$d$ edge contact. Both critical positions remain unilateral, and their corner contacts are still included in the coronas.

Although the tilings in different admissible intervals are distinct, the internal strip configuration and arrangement rule remain unchanged, and the tilings differ only in the relative translations of adjacent strips. They therefore form one sliding family.

\noindent\textbf{Equitransitivity and identification up to congruence.}
Offsetting the strips along the fault lines still covers the plane without overlap. A half-turn about the center of a $b$-tile preserves its strip and, modulo horizontal translations, interchanges the two representatives of each of sizes $a,c,d,e$. Since adjacent strips have the same relative offset, this half-turn also interchanges corresponding strips on opposite sides of the central strip and hence preserves the entire tiling. Together with the period translations, it gives equitransitivity for each tile size. Each $a$-tile always has two $c$-tiles, one $d$-tile, and one $e$-tile as edge-neighbors. Thus $a$- and $b$-tiles remain nonadjacent along edges within the strips, and the resulting tilings belong to the $N$ branch.

Each $b$-tile has $c$-tiles as edge-neighbors only on its left and right sides, aligned at the bottom on the right and at the top on the left. Consequently, a congruence between two such tilings can only be a translation or a half-turn. Each copy of $F$ contains just one $b$-tile. Comparing the centers of $b$-tiles in adjacent strips determines $x$ modulo $11$ from their horizontal offset $x+2\pmod{11}$. Hence distinct parameters within the chosen range give noncongruent tilings.

At the ratio $1:3:4:5:6$, the families $\mathcal N_3,\mathcal N_{17},\mathcal N_{38}$ intersect. Enumeration and identification up to congruence show that, besides the sliding family above, $\mathcal N_{17}$ and $\mathcal N_{38}$ give one and three tilings, respectively, and three further tilings occur only at this ratio. This gives seven tilings, or eight classes when the sliding family is included.

The parameter ranges and counts for the individual families appear in Table~\ref{tab:n-families} in the appendix, and the origins and counts of tilings at special ratios appear in Table~\ref{tab:n-special}.

\endgroup

\Needspace{9\baselineskip}
\subsection{\rev{Summary of the classification}}\label{sec:five-summary}
The $E,D,C,N$ branches yield $4,11,32,38$ two-parameter side-length families, respectively, for a total of $85$.
In addition, the $C$ branch gives the isolated ratio $\mathcal C_{33}$ ($2:5:7:11:13$),
and the $N$ branch gives the isolated ratio $\mathcal N_{39}$ ($1:3:6:9:11$). Counting separately within each branch gives $85+2$ side-length types.

Comparing all side-length types reveals the following coincident types in the $C$ and $N$ branches.
\[
\begin{array}{@{}c@{\qquad}cccccc@{}}
C\text{ branch} & \mathcal C_{9} & \mathcal C_{12} & \mathcal C_{13} & \mathcal C_{23} & \mathcal C_{24} & \mathcal C_{29} \\
N\text{ branch} & \mathcal N_{11} & \mathcal N_{13} & \mathcal N_{14} & \mathcal N_{17} & \mathcal N_{18} & \mathcal N_{20}
\end{array}
\]
In each pair, the five side lengths have identical expressions and the parameter range is $0<a<b$. In the $C$ branch, every $c$-tile has a side partitioned by the full sides of adjacent $a$- and $b$-tiles.
\rev{In the $N$ branch, $a$- and $b$-tiles are not edge-adjacent.} Thus the tilings in the two branches are classified separately, whereas each coincident side-length type is counted only once.
Identifying these six pairs leaves $85-6=79$ two-parameter side-length families and $2$ isolated ratios for unilateral equitransitive tilings by squares of five sizes, giving $79+2$ side-length types.

\rev{\revblue{Over the full admissible range of side-length parameters, identifying duplicate types yields $353$ classes of tilings, including $4$ sliding families.}}

\section{Conclusions and further questions}
\label{sec:conclusion}

We have completed the classification of the side lengths and tilings of unilateral equitransitive square tilings with five sizes, and have supplemented and corrected some results in the existing four-size classification. Corona analysis, computer enumeration, and global verification give unified counts for the tilings in each side-length family and at special ratios, together with a classification of continuous sliding. These results consolidate the classification of unilateral equitransitive square tilings with a small number of sizes.

As the number of sizes increases, the numbers of candidate coronas and compatible combinations grow further. Building on the present classification, future work may seek structural principles valid for an arbitrary number of sizes, translating the explicit constructions and computational results into geometric conditions suitable for deciding existence and proving classification results.

One immediate direction is to characterize structurally the continuous deformations possible at fixed side lengths. After factoring out global translations and rotations, the relationships among strips, fault lines, and symmetry actions may lead to general criteria for continuous sliding to preserve unilaterality and equitransitivity. The sliding families and their intersections obtained here provide concrete examples for investigating when continuous deformations arise, their admissible ranges, and the relationships between different sliding directions.

\par\medskip
\begingroup\color{sectionthreerevision}
\noindent\textbf{Code and supplementary materials.}
The program and reproducibility materials associated with this article are available at
\par\nobreak\noindent
\url{https://github.com/szt344/five-size-tilings-downloads}.
\par\endgroup

\par\medskip
\noindent\textbf{Statement on the use of AI.}
In this study, the authors used Codex (OpenAI) to assist with parts of the programming, mathematical research, and manuscript preparation. The authors take responsibility for the entire content of this article, including the mathematical statements, proofs, computational results, and references.

\appendix

\newlength{\classificationbodywidth}
\newcommand{\classificationtablestyle}[1]{%
  \setlength{\LTpre}{5pt}%
  \setlength{\LTpost}{5pt}%
  \small
  \setlength{\tabcolsep}{4pt}%
  \renewcommand{\arraystretch}{1.06}%
  \setlength{\classificationbodywidth}{\dimexpr\linewidth-#1\tabcolsep\relax}%
  \setlength{\LTleft}{0pt plus 1fill}%
  \setlength{\LTright}{0pt plus 1fill}%
  \setlength{\LTcapwidth}{\linewidth}%
}

\section{Classification and Enumeration Tables for Tilings with Four and Five Sizes}
\label{app:five-tables}
\label{app:classification-tables}
\setcounter{table}{0}
\renewcommand{\thetable}{\thesection.\arabic{table}}
\renewcommand{\theHtable}{\thesection.\arabic{table}}
\setcounter{figure}{0}
\renewcommand{\thefigure}{\thesection.\arabic{figure}}
\renewcommand{\theHfigure}{\thesection.\arabic{figure}}

\revblue{The tables of general families count the constructions within each family; tilings occurring only at special ratios are listed separately. Tiling counts exclude the sliding families listed separately, and each sliding family contributes one class to the total.}

\Needspace{10\baselineskip}
\subsection{Tilings with four sizes}
\label{app:four-tables}
\noindent

\begingroup
\classificationtablestyle{8}
\begin{longtable}{@{}>{\centering\arraybackslash}p{0.08\classificationbodywidth}>{\centering\arraybackslash}p{0.36\classificationbodywidth}>{\centering\arraybackslash}p{0.20\classificationbodywidth}>{\centering\arraybackslash}p{0.18\classificationbodywidth}>{\centering\arraybackslash}p{0.18\classificationbodywidth}@{}}
\caption{Parameter ranges and tiling counts for four sizes}\label{tab:four-families}\\
\toprule
\tablehead{@{}c}{Family} & \tablehead{c}{$(a,b,c,d)$} & \tablehead{c}{Parameter\\conditions} & \tablehead{c}{Tilings} & \tablehead{c@{}}{Distinct types\\over all\\parameters}\\
\midrule
\endfirsthead
\multicolumn{5}{c}{Table~\thetable\quad Parameter ranges and tiling counts for four sizes (continued)}\\[5pt]
\toprule
\tablehead{@{}c}{Family} & \tablehead{c}{$(a,b,c,d)$} & \tablehead{c}{Parameter\\conditions} & \tablehead{c}{Tilings} & \tablehead{c@{}}{Distinct types\\over all\\parameters}\\
\midrule
\endhead
\bottomrule
\endfoot
\bottomrule
\endlastfoot
$\mathcal{A}$ & $(a,b,a+b,2a+b)$ & $a<b<2a$ & 12 & 15 \\*
 &  & $b=2a$ & 11 &  \\*
 &  & $b>2a$ & 12 &  \\
$\mathcal{B}$ & $(a,b,a+b,a+2b)$ & $a<b$ & 12 & 12 \\
$\mathcal{C}$ & $(a,b,a+b,2a+2b)$ & $a<b$ & 3 & 3 \\
$\mathcal{D}$ & $(a,b,a+b,2b)$ & $a<b<2a$ & 3 & 6 \\*
 &  & $b=2a$ & 2 &  \\*
 &  & $b>2a$ & 3 &  \\
$\mathcal{E}$ & $(a,b,2a,a+b)$ & $a<b<2a$ & 3 & 3 \\
$\mathcal{F}$ & $(a,2a,c,a+c)$ & $c>2a$ & 3 & 3 \\
\end{longtable}
\endgroup

\noindent

\Needspace{8\baselineskip}
\begingroup
\classificationtablestyle{10}
\setlength{\tabcolsep}{3pt}
\setlength{\classificationbodywidth}{\dimexpr\linewidth-10\tabcolsep\relax}
\begin{longtable}{@{}>{\centering\arraybackslash}p{0.16\classificationbodywidth}>{\centering\arraybackslash}p{0.21\classificationbodywidth}>{\centering\arraybackslash}p{0.31\classificationbodywidth}>{\centering\arraybackslash}p{0.13\classificationbodywidth}>{\centering\arraybackslash}p{0.10\classificationbodywidth}>{\centering\arraybackslash}p{0.09\classificationbodywidth}@{}}
\caption{Sources and counts of four-size tilings at special ratios}\label{tab:four-special}\\
\toprule
\tablehead{@{}c}{Ratios\\$a:b:c:d$} & \tablehead{c}{Families} & \tablehead{c}{Inherited tilings:\\counts and sources} & \tablehead{c}{Additional\\tilings} & \tablehead{c}{Sliding\\families} & \tablehead{c@{}}{Total\\classes}\\
\midrule
\endfirsthead
\multicolumn{6}{c}{Table~\thetable\quad Sources and counts of four-size tilings at special ratios (continued)}\\[5pt]
\toprule
\tablehead{@{}c}{Ratios\\$a:b:c:d$} & \tablehead{c}{Families} & \tablehead{c}{Inherited tilings:\\counts and sources} & \tablehead{c}{Additional\\tilings} & \tablehead{c}{Sliding\\families} & \tablehead{c@{}}{Total\\classes}\\
\midrule
\endhead
\bottomrule
\endfoot
\bottomrule
\endlastfoot
$1{:}2{:}3{:}4$ & $\mathcal{A},\ \mathcal{D},\ \mathcal{F}$ & $\mathcal{A}(9),\ \mathcal{F}(3)$ & 12 & 1 & 25 \\
$1{:}2{:}3{:}5$ & $\mathcal{B}$ & $\mathcal{B}(12)$ & 3 & 0 & 15 \\
$1{:}2{:}3{:}6$ & $\mathcal{C}$ & $\mathcal{C}(3)$ & 1 & 0 & 4 \\
$1{:}2{:}4{:}5$ & $\mathcal{F}$ & $\mathcal{F}(3)$ & 1 & 0 & 4 \\
$1{:}3{:}4{:}5$ & $\mathcal{A}$ & $\mathcal{A}(12)$ & 1 & 0 & 13 \\
$2{:}3{:}5{:}6$ & $\mathcal{D}$ & $\mathcal{D}(3)$ & 1 & 0 & 4 \\
\end{longtable}
\endgroup

\begingroup\small
\setlength{\parindent}{0pt}
\setlength{\parskip}{3pt}
\par\noindent
\revblue{Over all parameter ranges, the general families contribute $42$ distinct tiling types.} There are $19$ additional tilings at special ratios and $1$ \rev{sliding family}, giving $42+19+1=62$ classes.
\par\endgroup

\par\begingroup
\setlength{\parindent}{0pt}
\setlength{\parskip}{0pt}
\setlength{\tabcolsep}{1.2pt}
\par\addvspace{3pt}
\noindent\begin{minipage}{\linewidth}\centering
\captionsetup{position=top,skip=4pt}
\captionof{figure}{Atlas of tilings with four sizes}
\label{fig:four-atlas}
\begin{tabular}{@{}cccccc@{}}
\begin{minipage}[t]{.158\linewidth}\centering
\adjustbox{width=21mm}{\input{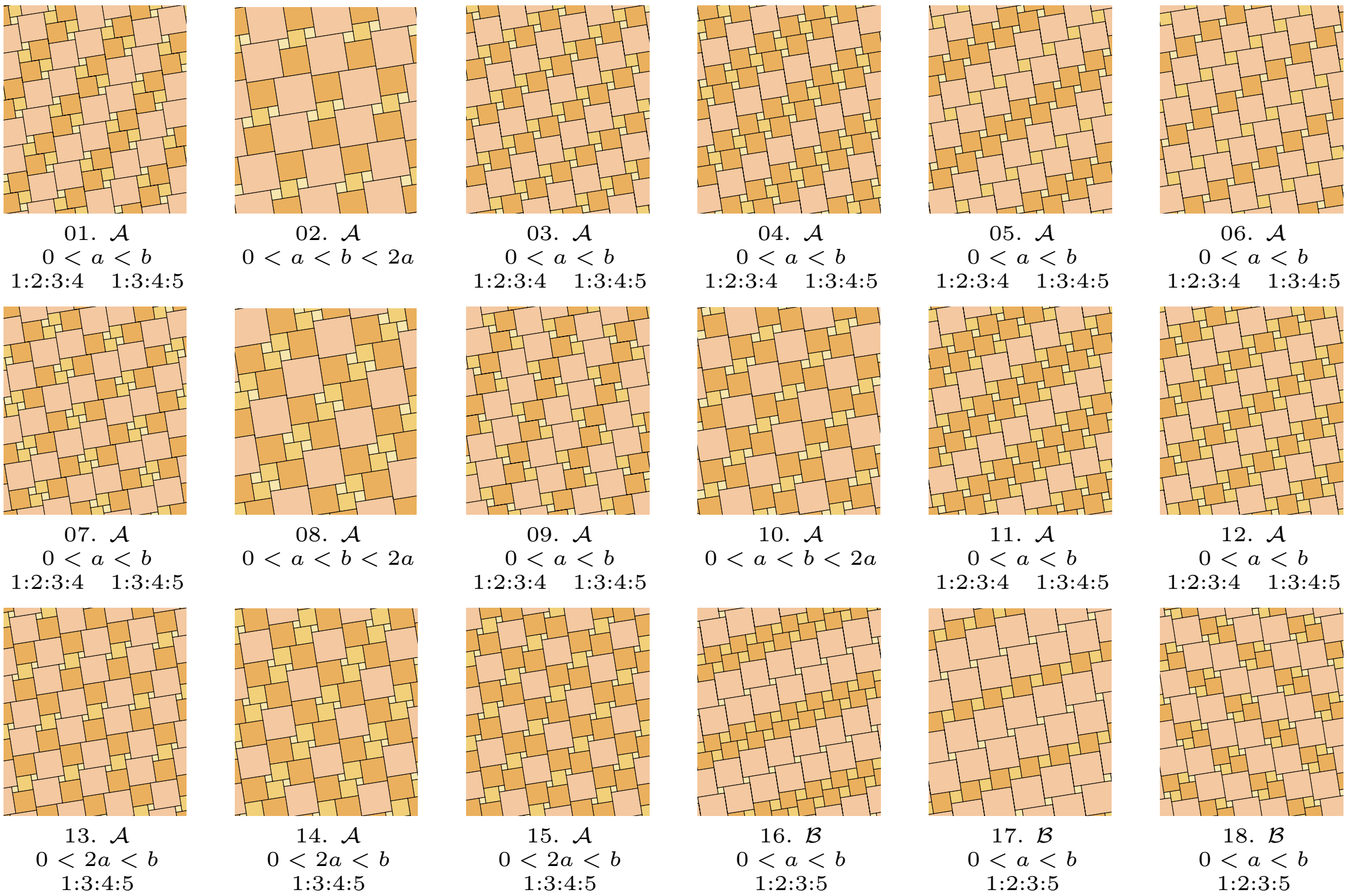}}\par\vspace{1pt}
{\fontsize{6.8}{7.6}\selectfont \strut 01. $\mathcal A$\\\strut $0<a<b$\\\strut $1{:}2{:}3{:}4\quad 1{:}3{:}4{:}5$\par}
\end{minipage} &
\begin{minipage}[t]{.158\linewidth}\centering
\adjustbox{width=21mm}{\input{figures/appendix/four_atlas62/atlas_02.tex}}\par\vspace{1pt}
{\fontsize{6.8}{7.6}\selectfont \strut 02. $\mathcal A$\\\strut $0<a<b<2a$\par}
\end{minipage} &
\begin{minipage}[t]{.158\linewidth}\centering
\adjustbox{width=21mm}{\input{figures/appendix/four_atlas62/atlas_03.tex}}\par\vspace{1pt}
{\fontsize{6.8}{7.6}\selectfont \strut 03. $\mathcal A$\\\strut $0<a<b$\\\strut $1{:}2{:}3{:}4\quad 1{:}3{:}4{:}5$\par}
\end{minipage} &
\begin{minipage}[t]{.158\linewidth}\centering
\adjustbox{width=21mm}{\input{figures/appendix/four_atlas62/atlas_04.tex}}\par\vspace{1pt}
{\fontsize{6.8}{7.6}\selectfont \strut 04. $\mathcal A$\\\strut $0<a<b$\\\strut $1{:}2{:}3{:}4\quad 1{:}3{:}4{:}5$\par}
\end{minipage} &
\begin{minipage}[t]{.158\linewidth}\centering
\adjustbox{width=21mm}{\input{figures/appendix/four_atlas62/atlas_05.tex}}\par\vspace{1pt}
{\fontsize{6.8}{7.6}\selectfont \strut 05. $\mathcal A$\\\strut $0<a<b$\\\strut $1{:}2{:}3{:}4\quad 1{:}3{:}4{:}5$\par}
\end{minipage} &
\begin{minipage}[t]{.158\linewidth}\centering
\adjustbox{width=21mm}{\input{figures/appendix/four_atlas62/atlas_06.tex}}\par\vspace{1pt}
{\fontsize{6.8}{7.6}\selectfont \strut 06. $\mathcal A$\\\strut $0<a<b$\\\strut $1{:}2{:}3{:}4\quad 1{:}3{:}4{:}5$\par}
\end{minipage}
\end{tabular}
\end{minipage}\par
\vspace{1mm}
\noindent\begin{minipage}{\linewidth}\centering
\begin{tabular}{@{}cccccc@{}}
\begin{minipage}[t]{.158\linewidth}\centering
\adjustbox{width=21mm}{\input{figures/appendix/four_atlas62/atlas_07.tex}}\par\vspace{1pt}
{\fontsize{6.8}{7.6}\selectfont \strut 07. $\mathcal A$\\\strut $0<a<b$\\\strut $1{:}2{:}3{:}4\quad 1{:}3{:}4{:}5$\par}
\end{minipage} &
\begin{minipage}[t]{.158\linewidth}\centering
\adjustbox{width=21mm}{\input{figures/appendix/four_atlas62/atlas_08.tex}}\par\vspace{1pt}
{\fontsize{6.8}{7.6}\selectfont \strut 08. $\mathcal A$\\\strut $0<a<b<2a$\par}
\end{minipage} &
\begin{minipage}[t]{.158\linewidth}\centering
\adjustbox{width=21mm}{\input{figures/appendix/four_atlas62/atlas_09.tex}}\par\vspace{1pt}
{\fontsize{6.8}{7.6}\selectfont \strut 09. $\mathcal A$\\\strut $0<a<b$\\\strut $1{:}2{:}3{:}4\quad 1{:}3{:}4{:}5$\par}
\end{minipage} &
\begin{minipage}[t]{.158\linewidth}\centering
\adjustbox{width=21mm}{\input{figures/appendix/four_atlas62/atlas_10.tex}}\par\vspace{1pt}
{\fontsize{6.8}{7.6}\selectfont \strut 10. $\mathcal A$\\\strut $0<a<b<2a$\par}
\end{minipage} &
\begin{minipage}[t]{.158\linewidth}\centering
\adjustbox{width=21mm}{\input{figures/appendix/four_atlas62/atlas_11.tex}}\par\vspace{1pt}
{\fontsize{6.8}{7.6}\selectfont \strut 11. $\mathcal A$\\\strut $0<a<b$\\\strut $1{:}2{:}3{:}4\quad 1{:}3{:}4{:}5$\par}
\end{minipage} &
\begin{minipage}[t]{.158\linewidth}\centering
\adjustbox{width=21mm}{\input{figures/appendix/four_atlas62/atlas_12.tex}}\par\vspace{1pt}
{\fontsize{6.8}{7.6}\selectfont \strut 12. $\mathcal A$\\\strut $0<a<b$\\\strut $1{:}2{:}3{:}4\quad 1{:}3{:}4{:}5$\par}
\end{minipage}
\end{tabular}
\end{minipage}\par
\vspace{1mm}
\noindent\begin{minipage}{\linewidth}\centering
\begin{tabular}{@{}cccccc@{}}
\begin{minipage}[t]{.158\linewidth}\centering
\adjustbox{width=21mm}{\input{figures/appendix/four_atlas62/atlas_13.tex}}\par\vspace{1pt}
{\fontsize{6.8}{7.6}\selectfont \strut 13. $\mathcal A$\\\strut $0<2a<b$\\\strut $1{:}3{:}4{:}5$\par}
\end{minipage} &
\begin{minipage}[t]{.158\linewidth}\centering
\adjustbox{width=21mm}{\input{figures/appendix/four_atlas62/atlas_14.tex}}\par\vspace{1pt}
{\fontsize{6.8}{7.6}\selectfont \strut 14. $\mathcal A$\\\strut $0<2a<b$\\\strut $1{:}3{:}4{:}5$\par}
\end{minipage} &
\begin{minipage}[t]{.158\linewidth}\centering
\adjustbox{width=21mm}{\input{figures/appendix/four_atlas62/atlas_15.tex}}\par\vspace{1pt}
{\fontsize{6.8}{7.6}\selectfont \strut 15. $\mathcal A$\\\strut $0<2a<b$\\\strut $1{:}3{:}4{:}5$\par}
\end{minipage} &
\begin{minipage}[t]{.158\linewidth}\centering
\adjustbox{width=21mm}{\input{figures/appendix/four_atlas62/atlas_16.tex}}\par\vspace{1pt}
{\fontsize{6.8}{7.6}\selectfont \strut 16. $\mathcal B$\\\strut $0<a<b$\\\strut $1{:}2{:}3{:}5$\par}
\end{minipage} &
\begin{minipage}[t]{.158\linewidth}\centering
\adjustbox{width=21mm}{\input{figures/appendix/four_atlas62/atlas_17.tex}}\par\vspace{1pt}
{\fontsize{6.8}{7.6}\selectfont \strut 17. $\mathcal B$\\\strut $0<a<b$\\\strut $1{:}2{:}3{:}5$\par}
\end{minipage} &
\begin{minipage}[t]{.158\linewidth}\centering
\adjustbox{width=21mm}{\input{figures/appendix/four_atlas62/atlas_18.tex}}\par\vspace{1pt}
{\fontsize{6.8}{7.6}\selectfont \strut 18. $\mathcal B$\\\strut $0<a<b$\\\strut $1{:}2{:}3{:}5$\par}
\end{minipage}
\end{tabular}
\end{minipage}\par
\vspace{1mm}
\noindent\begin{minipage}{\linewidth}\centering
\begin{tabular}{@{}cccccc@{}}
\begin{minipage}[t]{.158\linewidth}\centering
\adjustbox{width=21mm}{\input{figures/appendix/four_atlas62/atlas_19.tex}}\par\vspace{1pt}
{\fontsize{6.8}{7.6}\selectfont \strut 19. $\mathcal B$\\\strut $0<a<b$\\\strut $1{:}2{:}3{:}5$\par}
\end{minipage} &
\begin{minipage}[t]{.158\linewidth}\centering
\adjustbox{width=21mm}{\input{figures/appendix/four_atlas62/atlas_20.tex}}\par\vspace{1pt}
{\fontsize{6.8}{7.6}\selectfont \strut 20. $\mathcal B$\\\strut $0<a<b$\\\strut $1{:}2{:}3{:}5$\par}
\end{minipage} &
\begin{minipage}[t]{.158\linewidth}\centering
\adjustbox{width=21mm}{\input{figures/appendix/four_atlas62/atlas_21.tex}}\par\vspace{1pt}
{\fontsize{6.8}{7.6}\selectfont \strut 21. $\mathcal B$\\\strut $0<a<b$\\\strut $1{:}2{:}3{:}5$\par}
\end{minipage} &
\begin{minipage}[t]{.158\linewidth}\centering
\adjustbox{width=21mm}{\input{figures/appendix/four_atlas62/atlas_22.tex}}\par\vspace{1pt}
{\fontsize{6.8}{7.6}\selectfont \strut 22. $\mathcal B$\\\strut $0<a<b$\\\strut $1{:}2{:}3{:}5$\par}
\end{minipage} &
\begin{minipage}[t]{.158\linewidth}\centering
\adjustbox{width=21mm}{\input{figures/appendix/four_atlas62/atlas_23.tex}}\par\vspace{1pt}
{\fontsize{6.8}{7.6}\selectfont \strut 23. $\mathcal B$\\\strut $0<a<b$\\\strut $1{:}2{:}3{:}5$\par}
\end{minipage} &
\begin{minipage}[t]{.158\linewidth}\centering
\adjustbox{width=21mm}{\input{figures/appendix/four_atlas62/atlas_24.tex}}\par\vspace{1pt}
{\fontsize{6.8}{7.6}\selectfont \strut 24. $\mathcal B$\\\strut $0<a<b$\\\strut $1{:}2{:}3{:}5$\par}
\end{minipage}
\end{tabular}
\end{minipage}\par
\vspace{1mm}
\noindent\begin{minipage}{\linewidth}\centering
\begin{tabular}{@{}cccccc@{}}
\begin{minipage}[t]{.158\linewidth}\centering
\adjustbox{width=21mm}{\input{figures/appendix/four_atlas62/atlas_25.tex}}\par\vspace{1pt}
{\fontsize{6.8}{7.6}\selectfont \strut 25. $\mathcal B$\\\strut $0<a<b$\\\strut $1{:}2{:}3{:}5$\par}
\end{minipage} &
\begin{minipage}[t]{.158\linewidth}\centering
\adjustbox{width=21mm}{\input{figures/appendix/four_atlas62/atlas_26.tex}}\par\vspace{1pt}
{\fontsize{6.8}{7.6}\selectfont \strut 26. $\mathcal B$\\\strut $0<a<b$\\\strut $1{:}2{:}3{:}5$\par}
\end{minipage} &
\begin{minipage}[t]{.158\linewidth}\centering
\adjustbox{width=21mm}{\input{figures/appendix/four_atlas62/atlas_27.tex}}\par\vspace{1pt}
{\fontsize{6.8}{7.6}\selectfont \strut 27. $\mathcal B$\\\strut $0<a<b$\\\strut $1{:}2{:}3{:}5$\par}
\end{minipage} &
\begin{minipage}[t]{.158\linewidth}\centering
\adjustbox{width=21mm}{\input{figures/appendix/four_atlas62/atlas_28.tex}}\par\vspace{1pt}
{\fontsize{6.8}{7.6}\selectfont \strut 28. $\mathcal C$\\\strut $0<a<b$\\\strut $1{:}2{:}3{:}6$\par}
\end{minipage} &
\begin{minipage}[t]{.158\linewidth}\centering
\adjustbox{width=21mm}{\input{figures/appendix/four_atlas62/atlas_29.tex}}\par\vspace{1pt}
{\fontsize{6.8}{7.6}\selectfont \strut 29. $\mathcal C$\\\strut $0<a<b$\\\strut $1{:}2{:}3{:}6$\par}
\end{minipage} &
\begin{minipage}[t]{.158\linewidth}\centering
\adjustbox{width=21mm}{\input{figures/appendix/four_atlas62/atlas_30.tex}}\par\vspace{1pt}
{\fontsize{6.8}{7.6}\selectfont \strut 30. $\mathcal C$\\\strut $0<a<b$\\\strut $1{:}2{:}3{:}6$\par}
\end{minipage}
\end{tabular}
\end{minipage}\par
\vspace{1mm}
\noindent\begin{minipage}{\linewidth}\centering
\begin{tabular}{@{}cccccc@{}}
\begin{minipage}[t]{.158\linewidth}\centering
\adjustbox{width=21mm}{\input{figures/appendix/four_atlas62/atlas_31.tex}}\par\vspace{1pt}
{\fontsize{6.8}{7.6}\selectfont \strut 31. $\mathcal D$\\\strut $0<a<b<2a$\\\strut $2{:}3{:}5{:}6$\par}
\end{minipage} &
\begin{minipage}[t]{.158\linewidth}\centering
\adjustbox{width=21mm}{\input{figures/appendix/four_atlas62/atlas_32.tex}}\par\vspace{1pt}
{\fontsize{6.8}{7.6}\selectfont \strut 32. $\mathcal D$\\\strut $0<a<b<2a$\\\strut $2{:}3{:}5{:}6$\par}
\end{minipage} &
\begin{minipage}[t]{.158\linewidth}\centering
\adjustbox{width=21mm}{\input{figures/appendix/four_atlas62/atlas_33.tex}}\par\vspace{1pt}
{\fontsize{6.8}{7.6}\selectfont \strut 33. $\mathcal D$\\\strut $0<a<b<2a$\\\strut $2{:}3{:}5{:}6$\par}
\end{minipage} &
\begin{minipage}[t]{.158\linewidth}\centering
\adjustbox{width=21mm}{\input{figures/appendix/four_atlas62/atlas_34.tex}}\par\vspace{1pt}
{\fontsize{6.8}{7.6}\selectfont \strut 34. $\mathcal D$\\\strut $0<2a<b$\par}
\end{minipage} &
\begin{minipage}[t]{.158\linewidth}\centering
\adjustbox{width=21mm}{\input{figures/appendix/four_atlas62/atlas_35.tex}}\par\vspace{1pt}
{\fontsize{6.8}{7.6}\selectfont \strut 35. $\mathcal D$\\\strut $0<2a<b$\par}
\end{minipage} &
\begin{minipage}[t]{.158\linewidth}\centering
\adjustbox{width=21mm}{\input{figures/appendix/four_atlas62/atlas_36.tex}}\par\vspace{1pt}
{\fontsize{6.8}{7.6}\selectfont \strut 36. $\mathcal D$\\\strut $0<2a<b$\par}
\end{minipage}
\end{tabular}
\end{minipage}\par
\vspace{1mm}
\noindent\begin{minipage}{\linewidth}\centering
\begin{tabular}{@{}cccccc@{}}
\begin{minipage}[t]{.158\linewidth}\centering
\adjustbox{width=21mm}{\input{figures/appendix/four_atlas62/atlas_37.tex}}\par\vspace{1pt}
{\fontsize{6.8}{7.6}\selectfont \strut 37. $\mathcal E$\\\strut $0<a<b<2a$\par}
\end{minipage} &
\begin{minipage}[t]{.158\linewidth}\centering
\adjustbox{width=21mm}{\input{figures/appendix/four_atlas62/atlas_38.tex}}\par\vspace{1pt}
{\fontsize{6.8}{7.6}\selectfont \strut 38. $\mathcal E$\\\strut $0<a<b<2a$\par}
\end{minipage} &
\begin{minipage}[t]{.158\linewidth}\centering
\adjustbox{width=21mm}{\input{figures/appendix/four_atlas62/atlas_39.tex}}\par\vspace{1pt}
{\fontsize{6.8}{7.6}\selectfont \strut 39. $\mathcal E$\\\strut $0<a<b<2a$\par}
\end{minipage} &
\begin{minipage}[t]{.158\linewidth}\centering
\adjustbox{width=21mm}{\input{figures/appendix/four_atlas62/atlas_40.tex}}\par\vspace{1pt}
{\fontsize{6.8}{7.6}\selectfont \strut 40. $\mathcal F$\\\strut $0<2a<c$\\\strut $1{:}2{:}3{:}4\quad 1{:}2{:}4{:}5$\par}
\end{minipage} &
\begin{minipage}[t]{.158\linewidth}\centering
\adjustbox{width=21mm}{\input{figures/appendix/four_atlas62/atlas_41.tex}}\par\vspace{1pt}
{\fontsize{6.8}{7.6}\selectfont \strut 41. $\mathcal F$\\\strut $0<2a<c$\\\strut $1{:}2{:}3{:}4\quad 1{:}2{:}4{:}5$\par}
\end{minipage} &
\begin{minipage}[t]{.158\linewidth}\centering
\adjustbox{width=21mm}{\input{figures/appendix/four_atlas62/atlas_42.tex}}\par\vspace{1pt}
{\fontsize{6.8}{7.6}\selectfont \strut 42. $\mathcal F$\\\strut $0<2a<c$\\\strut $1{:}2{:}3{:}4\quad 1{:}2{:}4{:}5$\par}
\end{minipage}
\end{tabular}
\end{minipage}\par
\vspace{1mm}
\noindent\begin{minipage}{\linewidth}\centering
\begin{tabular}{@{}cccccc@{}}
\begin{minipage}[t]{.158\linewidth}\centering
\adjustbox{width=21mm}{\input{figures/appendix/four_atlas62/atlas_43.tex}}\par\vspace{1pt}
{\fontsize{6.8}{7.6}\selectfont \strut 43. $1:2:3:4$\\\strut\par}
\end{minipage} &
\begin{minipage}[t]{.158\linewidth}\centering
\adjustbox{width=21mm}{\input{figures/appendix/four_atlas62/atlas_44.tex}}\par\vspace{1pt}
{\fontsize{6.8}{7.6}\selectfont \strut 44. $1:2:3:4$\\\strut\par}
\end{minipage} &
\begin{minipage}[t]{.158\linewidth}\centering
\adjustbox{width=21mm}{\input{figures/appendix/four_atlas62/atlas_45.tex}}\par\vspace{1pt}
{\fontsize{6.8}{7.6}\selectfont \strut 45. $1:2:3:4$\\\strut\par}
\end{minipage} &
\begin{minipage}[t]{.158\linewidth}\centering
\adjustbox{width=21mm}{\input{figures/appendix/four_atlas62/atlas_46.tex}}\par\vspace{1pt}
{\fontsize{6.8}{7.6}\selectfont \strut 46. $1:2:3:4$\\\strut\par}
\end{minipage} &
\begin{minipage}[t]{.158\linewidth}\centering
\adjustbox{width=21mm}{\input{figures/appendix/four_atlas62/atlas_47.tex}}\par\vspace{1pt}
{\fontsize{6.8}{7.6}\selectfont \strut 47. $1:2:3:4$\\\strut\par}
\end{minipage} &
\begin{minipage}[t]{.158\linewidth}\centering
\adjustbox{width=21mm}{\input{figures/appendix/four_atlas62/atlas_48.tex}}\par\vspace{1pt}
{\fontsize{6.8}{7.6}\selectfont \strut 48. $1:2:3:4$\\\strut\par}
\end{minipage}
\end{tabular}
\end{minipage}\par
\vspace{1mm}
\noindent\begin{minipage}{\linewidth}
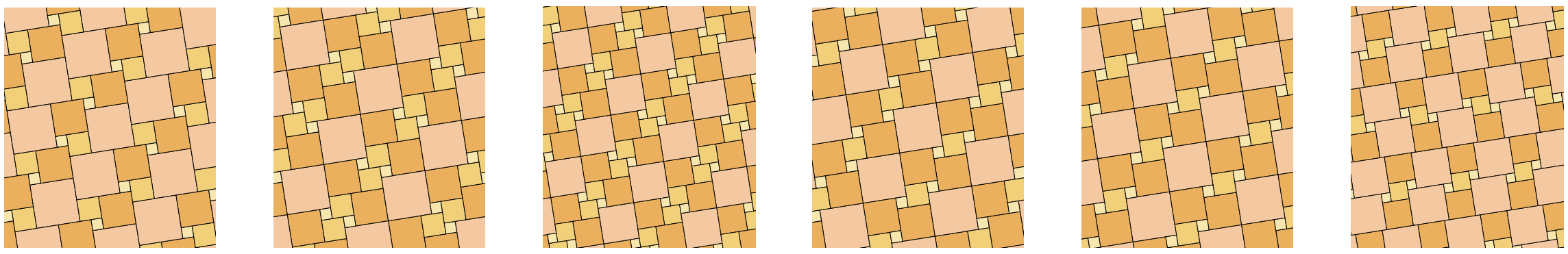
\centering
\begin{tabular}{@{}cccccc@{}}
\begin{minipage}[t]{.158\linewidth}\centering
\adjustbox{width=21mm}{\input{figures/appendix/four_atlas62/atlas_49.tex}}\par\vspace{1pt}
{\fontsize{6.8}{7.6}\selectfont \strut 49. $1:2:3:4$\\\strut\par}
\end{minipage} &
\begin{minipage}[t]{.158\linewidth}\centering
\adjustbox{width=21mm}{\input{figures/appendix/four_atlas62/atlas_50.tex}}\par\vspace{1pt}
{\fontsize{6.8}{7.6}\selectfont \strut 50. $1:2:3:4$\\\strut\par}
\end{minipage} &
\begin{minipage}[t]{.158\linewidth}\centering
\adjustbox{width=21mm}{\input{figures/appendix/four_atlas62/atlas_51.tex}}\par\vspace{1pt}
{\fontsize{6.8}{7.6}\selectfont \strut 51. $1:2:3:4$\\\strut\par}
\end{minipage} &
\begin{minipage}[t]{.158\linewidth}\centering
\adjustbox{width=21mm}{\input{figures/appendix/four_atlas62/atlas_52.tex}}\par\vspace{1pt}
{\fontsize{6.8}{7.6}\selectfont \strut 52. $1:2:3:4$\\\strut\par}
\end{minipage} &
\begin{minipage}[t]{.158\linewidth}\centering
\adjustbox{width=21mm}{\input{figures/appendix/four_atlas62/atlas_53.tex}}\par\vspace{1pt}
{\fontsize{6.8}{7.6}\selectfont \strut 53. $1:2:3:4$\\\strut\par}
\end{minipage} &
\begin{minipage}[t]{.158\linewidth}\centering
\adjustbox{width=21mm}{\input{figures/appendix/four_atlas62/atlas_54.tex}}\par\vspace{1pt}
{\fontsize{6.8}{7.6}\selectfont \strut 54. $1:2:3:4$\\\strut\par}
\end{minipage}
\end{tabular}
\end{minipage}\par
\vspace{1mm}
\noindent\begin{minipage}{\linewidth}
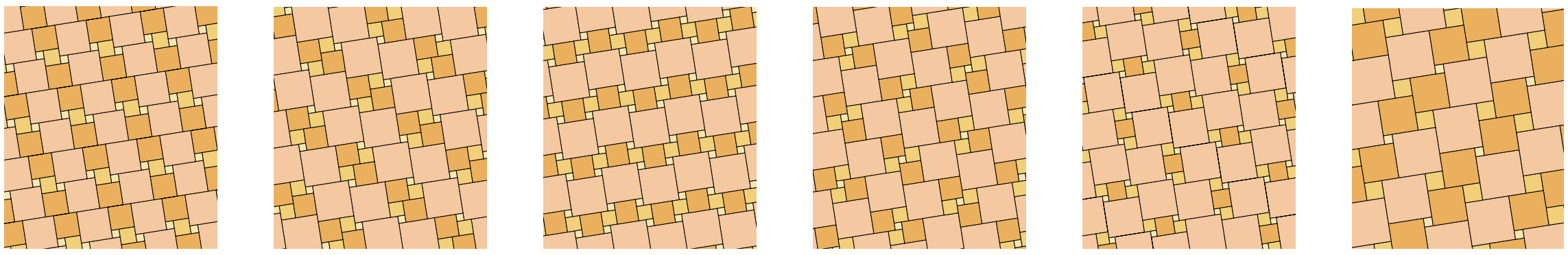
\centering
\begin{tabular}{@{}cccccc@{}}
\begin{minipage}[t]{.158\linewidth}\centering
\adjustbox{width=21mm}{\input{figures/appendix/four_atlas62/atlas_55.tex}}\par\vspace{1pt}
{\fontsize{6.8}{7.6}\selectfont \strut 55. $1:2:3:4$\\\strut\par}
\end{minipage} &
\begin{minipage}[t]{.158\linewidth}\centering
\adjustbox{width=21mm}{\input{figures/appendix/four_atlas62/atlas_56.tex}}\par\vspace{1pt}
{\fontsize{6.8}{7.6}\selectfont \strut 56. $1:2:3:5$\\\strut\par}
\end{minipage} &
\begin{minipage}[t]{.158\linewidth}\centering
\adjustbox{width=21mm}{\input{figures/appendix/four_atlas62/atlas_57.tex}}\par\vspace{1pt}
{\fontsize{6.8}{7.6}\selectfont \strut 57. $1:2:3:5$\\\strut\par}
\end{minipage} &
\begin{minipage}[t]{.158\linewidth}\centering
\adjustbox{width=21mm}{\input{figures/appendix/four_atlas62/atlas_58.tex}}\par\vspace{1pt}
{\fontsize{6.8}{7.6}\selectfont \strut 58. $1:2:3:5$\\\strut\par}
\end{minipage} &
\begin{minipage}[t]{.158\linewidth}\centering
\adjustbox{width=21mm}{\input{figures/appendix/four_atlas62/atlas_59.tex}}\par\vspace{1pt}
{\fontsize{6.8}{7.6}\selectfont \strut 59. $1:2:3:6$\\\strut\par}
\end{minipage} &
\begin{minipage}[t]{.158\linewidth}\centering
\adjustbox{width=21mm}{\input{figures/appendix/four_atlas62/atlas_60.tex}}\par\vspace{1pt}
{\fontsize{6.8}{7.6}\selectfont \strut 60. $1:2:4:5$\\\strut\par}
\end{minipage}
\end{tabular}
\end{minipage}\par
\vspace{1mm}
\noindent\begin{minipage}{\linewidth}
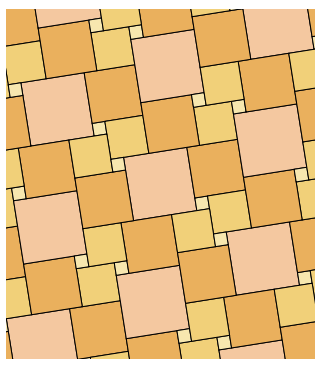
\centering
\begin{tabular}{@{}cccccc@{}}
\begin{minipage}[t]{.158\linewidth}\centering
\adjustbox{width=21mm}{\input{figures/appendix/four_atlas62/atlas_61.tex}}\par\vspace{1pt}
{\fontsize{6.8}{7.6}\selectfont \strut 61. $1:3:4:5$\\\strut\par}
\end{minipage} &
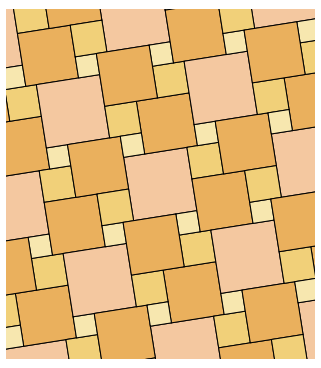
\begin{minipage}[t]{.158\linewidth}\centering
\adjustbox{width=21mm}{\input{figures/appendix/four_atlas62/atlas_62.tex}}\par\vspace{1pt}
{\fontsize{6.8}{7.6}\selectfont \strut 62. $2:3:5:6$\\\strut\par}
\end{minipage} &
\begin{minipage}[t]{.158\linewidth}\strut\end{minipage} &
\begin{minipage}[t]{.158\linewidth}\strut\end{minipage} &
\begin{minipage}[t]{.158\linewidth}\strut\end{minipage} &
\begin{minipage}[t]{.158\linewidth}\strut\end{minipage}
\end{tabular}
\end{minipage}\par
\vspace{1mm}
\endgroup\par

\subsection{The \texorpdfstring{$E$}{E} branch for five sizes \texorpdfstring{(\(e=a+b\))}{(e=a+b)}}
\label{app:branch-e}
\noindent

\Needspace{8\baselineskip}
\begingroup
\classificationtablestyle{8}
\begin{longtable}{@{}>{\centering\arraybackslash}p{0.10\classificationbodywidth}>{\centering\arraybackslash}p{0.18\classificationbodywidth}>{\centering\arraybackslash}p{0.18\classificationbodywidth}>{\centering\arraybackslash}p{0.34\classificationbodywidth}>{\centering\arraybackslash}p{0.20\classificationbodywidth}@{}}
\caption{Parameter ranges and tiling counts in the $E$ branch}\label{tab:e-summary}\\
\toprule
\tablehead{@{}c}{Family} & \tablehead{c}{$c$} & \tablehead{c}{$d$} & \tablehead{c}{Parameter\\conditions} & \tablehead{c@{}}{Tilings}\\
\midrule
\endfirsthead
\multicolumn{5}{c}{Table~\thetable\quad Parameter ranges and tiling counts in the $E$ branch (continued)}\\[5pt]
\toprule
\tablehead{@{}c}{Family} & \tablehead{c}{$c$} & \tablehead{c}{$d$} & \tablehead{c}{Parameter\\conditions} & \tablehead{c@{}}{Tilings}\\
\midrule
\endhead
\bottomrule
\endfoot
\bottomrule
\endlastfoot
$\mathcal E_{1}$ & $a+b/2$ & $3b/2$ & $a<b<2a$ & 3 \\
$\mathcal E_{2}$ & $2b-a$ & $2a$ & $a<b<3a/2$ & 1 \\
$\mathcal E_{3}$ & $2a$ & $2b-a$ & $3a/2<b<2a$ & 1 \\
$\mathcal E_{4}$ & $3a/2$ & $a/2+b$ & $a<b<3a/2$ & 3 \\
\end{longtable}
\endgroup

\noindent
\Needspace{8\baselineskip}
\begingroup
\classificationtablestyle{8}
\setlength{\tabcolsep}{3pt}
\setlength{\classificationbodywidth}{\dimexpr\linewidth-8\tabcolsep\relax}
\begin{longtable}{@{}>{\centering\arraybackslash}p{0.18\classificationbodywidth}>{\centering\arraybackslash}p{0.22\classificationbodywidth}>{\centering\arraybackslash}p{0.35\classificationbodywidth}>{\centering\arraybackslash}p{0.15\classificationbodywidth}>{\centering\arraybackslash}p{0.10\classificationbodywidth}@{}}
\caption{Sources and counts at special ratios in the $E$ branch}\label{tab:e-special}\\
\toprule
\tablehead{@{}c}{Ratios\\$a:b:c:d:e$} & \tablehead{c}{Families} & \tablehead{c}{Inherited tilings:\\counts and sources} & \tablehead{c}{Additional\\tilings} & \tablehead{c@{}}{Total\\classes}\\
\midrule
\endfirsthead
\multicolumn{5}{c}{Table~\thetable\quad Sources and counts at special ratios in the $E$ branch (continued)}\\[5pt]
\toprule
\tablehead{@{}c}{Ratios\\$a:b:c:d:e$} & \tablehead{c}{Families} & \tablehead{c}{Inherited tilings:\\counts and sources} & \tablehead{c}{Additional\\tilings} & \tablehead{c@{}}{Total\\classes}\\
\midrule
\endhead
\bottomrule
\endfoot
\bottomrule
\endlastfoot
$3{:}4{:}5{:}6{:}7$ & $\mathcal E_{1},\ \mathcal E_{2}$ & $\mathcal E_{1}(3),\ \mathcal E_{2}(1)$ & 1 & 5 \\
\end{longtable}
\endgroup

\begingroup\small
\setlength{\parindent}{0pt}
\setlength{\parskip}{3pt}
\par\noindent
\revblue{The general families contribute $8$ distinct tiling types.} There is $1$ additional tiling at special ratios, giving $8+1=9$ classes.
\par\endgroup

\par\begingroup
\setlength{\parindent}{0pt}
\setlength{\parskip}{0pt}
\setlength{\tabcolsep}{1.2pt}
\par\addvspace{3pt}
\noindent\begin{minipage}{\linewidth}\centering
\captionsetup{position=top,skip=4pt}
\captionof{figure}{Tiling atlas for the $E$ branch}
\label{fig:e-atlas}
\begin{tabular}{@{}cccccc@{}}
\begin{minipage}[t]{.158\linewidth}\centering
\adjustbox{width=21mm}{\input{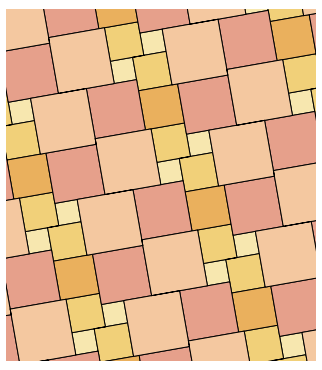}}\par\vspace{1pt}
{\fontsize{6.8}{7.6}\selectfont \strut 01. $\mathcal E_{1}$\\\strut $a<b<2a$\\\strut $3{:}4{:}5{:}6{:}7$\par}
\end{minipage} &
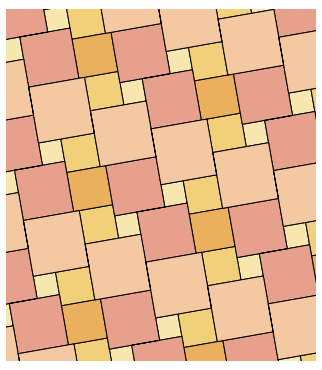
\begin{minipage}[t]{.158\linewidth}\centering
\adjustbox{width=21mm}{\input{figures/appendix/e_atlas9/atlas_02.tex}}\par\vspace{1pt}
{\fontsize{6.8}{7.6}\selectfont \strut 02. $\mathcal E_{1}$\\\strut $a<b<2a$\\\strut $3{:}4{:}5{:}6{:}7$\par}
\end{minipage} &
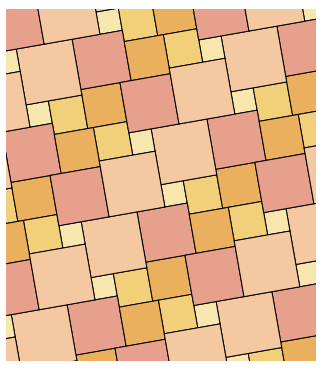
\begin{minipage}[t]{.158\linewidth}\centering
\adjustbox{width=21mm}{\input{figures/appendix/e_atlas9/atlas_03.tex}}\par\vspace{1pt}
{\fontsize{6.8}{7.6}\selectfont \strut 03. $\mathcal E_{1}$\\\strut $a<b<2a$\\\strut $3{:}4{:}5{:}6{:}7$\par}
\end{minipage} &
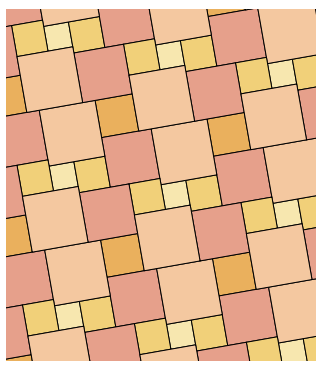
\begin{minipage}[t]{.158\linewidth}\centering
\adjustbox{width=21mm}{\input{figures/appendix/e_atlas9/atlas_04.tex}}\par\vspace{1pt}
{\fontsize{6.8}{7.6}\selectfont \strut 04. $\mathcal E_{2}$\\\strut $a<b<3a/2$\\\strut $3{:}4{:}5{:}6{:}7$\par}
\end{minipage} &
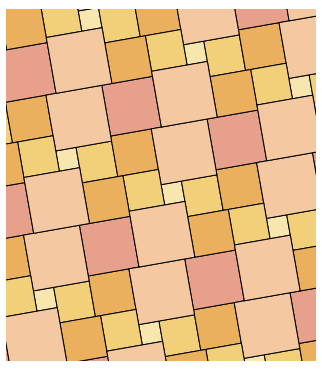
\begin{minipage}[t]{.158\linewidth}\centering
\adjustbox{width=21mm}{\input{figures/appendix/e_atlas9/atlas_05.tex}}\par\vspace{1pt}
{\fontsize{6.8}{7.6}\selectfont \strut 05. $\mathcal E_{3}$\\\strut $3a/2<b<2a$\par}
\end{minipage} &
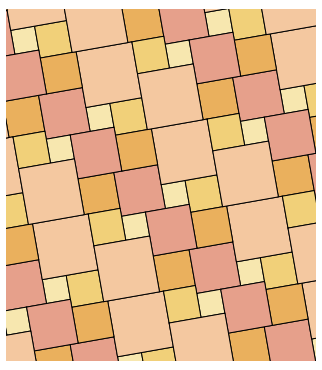
\begin{minipage}[t]{.158\linewidth}\centering
\adjustbox{width=21mm}{\input{figures/appendix/e_atlas9/atlas_06.tex}}\par\vspace{1pt}
{\fontsize{6.8}{7.6}\selectfont \strut 06. $\mathcal E_{4}$\\\strut $a<b<3a/2$\par}
\end{minipage}
\end{tabular}
\end{minipage}\par
\vspace{1mm}
\noindent\begin{minipage}{\linewidth}
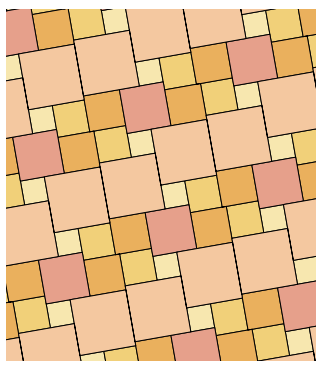
\centering
\begin{tabular}{@{}cccccc@{}}
\begin{minipage}[t]{.158\linewidth}\centering
\adjustbox{width=21mm}{\input{figures/appendix/e_atlas9/atlas_07.tex}}\par\vspace{1pt}
{\fontsize{6.8}{7.6}\selectfont \strut 07. $\mathcal E_{4}$\\\strut $a<b<3a/2$\par}
\end{minipage} &
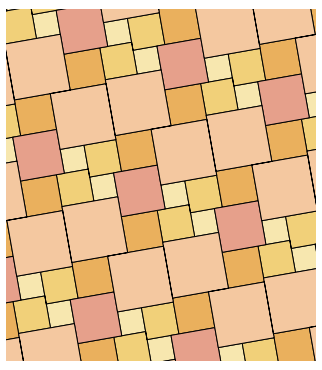
\begin{minipage}[t]{.158\linewidth}\centering
\adjustbox{width=21mm}{\input{figures/appendix/e_atlas9/atlas_08.tex}}\par\vspace{1pt}
{\fontsize{6.8}{7.6}\selectfont \strut 08. $\mathcal E_{4}$\\\strut $a<b<3a/2$\par}
\end{minipage} &
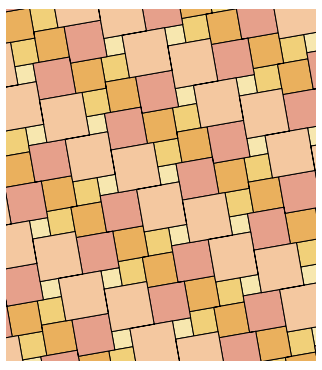
\begin{minipage}[t]{.158\linewidth}\centering
\adjustbox{width=21mm}{\input{figures/appendix/e_atlas9/atlas_09.tex}}\par\vspace{1pt}
{\fontsize{6.8}{7.6}\selectfont \strut 09. $3{:}4{:}5{:}6{:}7$\\\strut\par}
\end{minipage} &
\begin{minipage}[t]{.158\linewidth}\strut\end{minipage} &
\begin{minipage}[t]{.158\linewidth}\strut\end{minipage} &
\begin{minipage}[t]{.158\linewidth}\strut\end{minipage}
\end{tabular}
\end{minipage}\par
\vspace{1mm}
\endgroup\par

\Needspace{12\baselineskip}
\subsection{The \texorpdfstring{$D$}{D} branch for five sizes \texorpdfstring{(\(d=a+b\))}{(d=a+b)}}
\label{app:branch-d}
\noindent
\Needspace{8\baselineskip}
\begingroup
\classificationtablestyle{8}
\begin{longtable}{@{}>{\centering\arraybackslash}p{0.10\classificationbodywidth}>{\centering\arraybackslash}p{0.18\classificationbodywidth}>{\centering\arraybackslash}p{0.18\classificationbodywidth}>{\centering\arraybackslash}p{0.34\classificationbodywidth}>{\centering\arraybackslash}p{0.20\classificationbodywidth}@{}}
\caption{Parameter ranges and tiling counts in the $D$ branch}\label{tab:d-families-hand}\\
\toprule
\tablehead{@{}c}{Family} & \tablehead{c}{$c$} & \tablehead{c}{$e$} & \tablehead{c}{Parameter\\conditions} & \tablehead{c@{}}{Tilings}\\
\midrule
\endfirsthead
\multicolumn{5}{c}{Table~\thetable\quad Parameter ranges and tiling counts in the $D$ branch (continued)}\\[5pt]
\toprule
\tablehead{@{}c}{Family} & \tablehead{c}{$c$} & \tablehead{c}{$e$} & \tablehead{c}{Parameter\\conditions} & \tablehead{c@{}}{Tilings}\\
\midrule
\endhead
\bottomrule
\endfoot
\bottomrule
\endlastfoot
$\mathcal D_{1}$ & $2a$ & $3a+2b$ & $a<b<2a$ & 1 \\
$\mathcal D_{2}$ & $2b-a$ & $a+2b$ & $a<b<2a$ & 1 \\
$\mathcal D_{3}$ & $2b-a$ & $2b$ & $a<b<2a$ & 2 \\
$\mathcal D_{4}$ & $3a$ & $2a+b$ & $2a<b<3a$ & 6 \\
$\mathcal D_{5}$ & $2a$ & $3a+b$ & $a<b<2a$ & 2 \\
$\mathcal D_{6}$ & $2a$ & $a+2b$ & $a<b<2a$ & 6 \\
$\mathcal D_{7}$ & $2a$ & $3a$ & $a<b<2a$ & 1 \\
$\mathcal D_{8}$ & $(3a+b)/2$ & $(a+3b)/2$ & $a<b<3a$ & 5 \\
$\mathcal D_{9}$ & $b+a/2$ & $b+3a/2$ & $a<b$ & 1 \\
$\mathcal D_{10}$ & $2a$ & $2a+b$ & $a<b<2a$ & 1 \\
$\mathcal D_{11}$ & $a+b/2$ & $a+3b/2$ & $a<b<2a$ & 1 \\
\end{longtable}
\endgroup

\noindent
\Needspace{8\baselineskip}
\begingroup
\classificationtablestyle{8}
\setlength{\tabcolsep}{3pt}
\setlength{\classificationbodywidth}{\dimexpr\linewidth-8\tabcolsep\relax}
\begin{longtable}{@{}>{\centering\arraybackslash}p{0.18\classificationbodywidth}>{\centering\arraybackslash}p{0.22\classificationbodywidth}>{\centering\arraybackslash}p{0.35\classificationbodywidth}>{\centering\arraybackslash}p{0.15\classificationbodywidth}>{\centering\arraybackslash}p{0.10\classificationbodywidth}@{}}
\caption{Sources and counts at special ratios in the $D$ branch}\label{tab:d-special-hand}\\
\toprule
\tablehead{@{}c}{Ratios\\$a:b:c:d:e$} & \tablehead{c}{Families} & \tablehead{c}{Inherited tilings:\\counts and sources} & \tablehead{c}{Additional\\tilings} & \tablehead{c@{}}{Total\\classes}\\
\midrule
\endfirsthead
\multicolumn{5}{c}{Table~\thetable\quad Sources and counts at special ratios in the $D$ branch (continued)}\\[5pt]
\toprule
\tablehead{@{}c}{Ratios\\$a:b:c:d:e$} & \tablehead{c}{Families} & \tablehead{c}{Inherited tilings:\\counts and sources} & \tablehead{c}{Additional\\tilings} & \tablehead{c@{}}{Total\\classes}\\
\midrule
\endhead
\bottomrule
\endfoot
\bottomrule
\endlastfoot
$2{:}3{:}4{:}5{:}6$ & $\mathcal D_{3},\ \mathcal D_{7},\ \mathcal D_{9}$ & $\mathcal D_{3}(2),\ \mathcal D_{7}(1),\ \mathcal D_{9}(1)$ & 2 & 6 \\
$2{:}3{:}4{:}5{:}8$ & $\mathcal D_{2},\ \mathcal D_{6}$ & $\mathcal D_{2}(1),\ \mathcal D_{6}(6)$ & 0 & 7 \\
$2{:}4{:}5{:}6{:}7$ & $\mathcal D_{8},\ \mathcal D_{9}$ & $\mathcal D_{8}(5),\ \mathcal D_{9}(1)$ & 1 & 7 \\
$2{:}5{:}6{:}7{:}9$ & $\mathcal D_{4}$ & $\mathcal D_{4}(6)$ & 1 & 7 \\
\end{longtable}
\endgroup

\begingroup\small
\setlength{\parindent}{0pt}
\setlength{\parskip}{3pt}
\par\noindent
\revblue{The general families contribute $27$ distinct tiling types.} There are $4$ additional tilings at special ratios, giving $27+4=31$ classes.
\par\endgroup

\par\begingroup
\setlength{\parindent}{0pt}
\setlength{\parskip}{0pt}
\setlength{\tabcolsep}{1.2pt}
\par\addvspace{3pt}
\noindent\begin{minipage}{\linewidth}\centering
\captionsetup{position=top,skip=4pt}
\captionof{figure}{Tiling atlas for the $D$ branch}
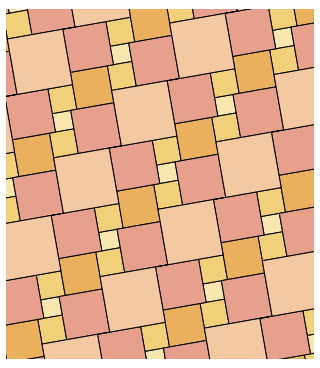
\label{fig:d-atlas}
\begin{tabular}{@{}cccccc@{}}
\begin{minipage}[t]{.158\linewidth}\centering
\adjustbox{width=21mm}{\input{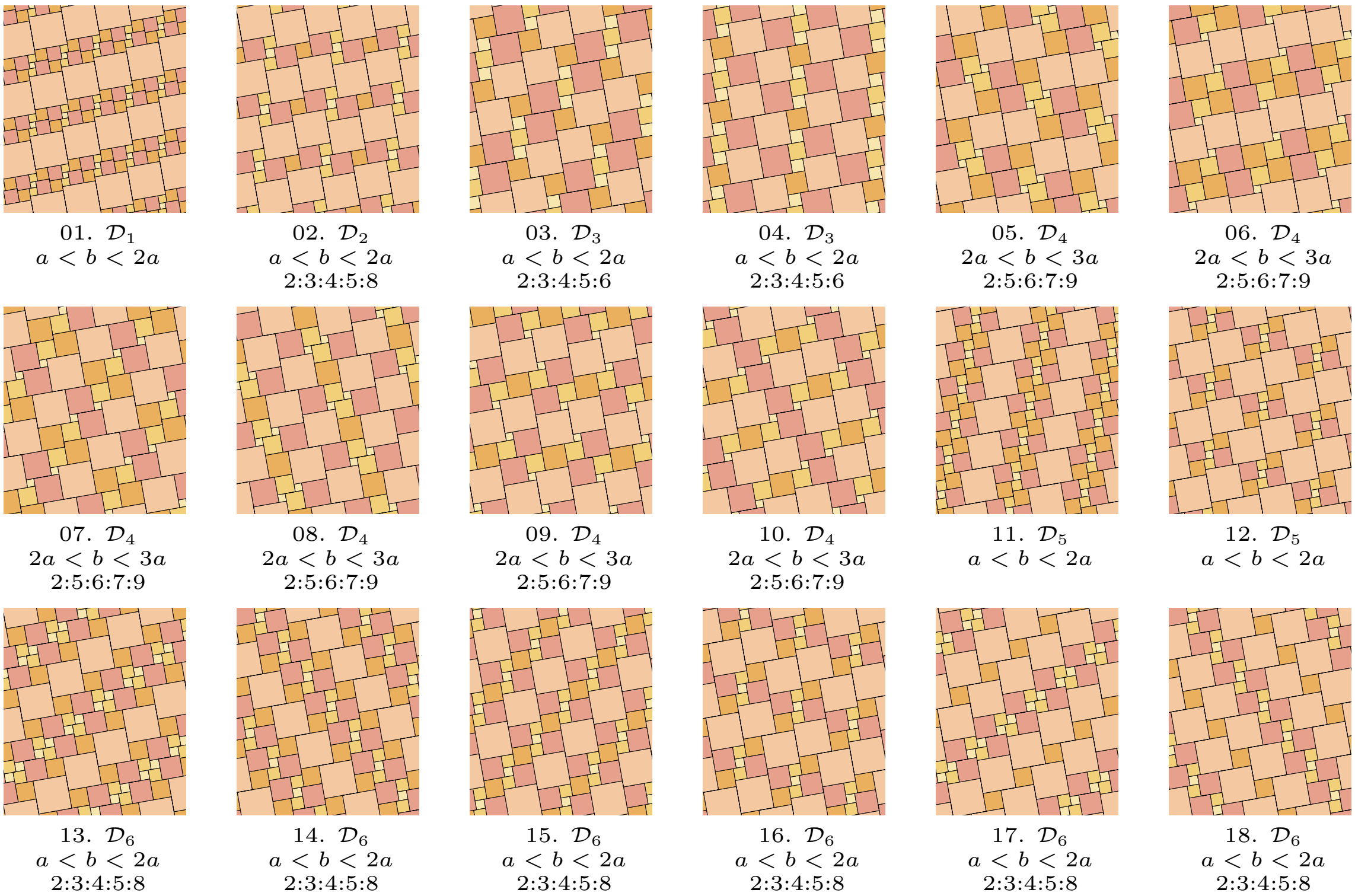}}\par\vspace{1pt}
{\fontsize{6.8}{7.6}\selectfont \strut 01. $\mathcal D_{1}$\\\strut $a<b<2a$\par}
\end{minipage} &
\begin{minipage}[t]{.158\linewidth}\centering
\adjustbox{width=21mm}{\input{figures/appendix/d_atlas31/atlas_02.tex}}\par\vspace{1pt}
{\fontsize{6.8}{7.6}\selectfont \strut 02. $\mathcal D_{2}$\\\strut $a<b<2a$\\\strut $2{:}3{:}4{:}5{:}8$\par}
\end{minipage} &
\begin{minipage}[t]{.158\linewidth}\centering
\adjustbox{width=21mm}{\input{figures/appendix/d_atlas31/atlas_03.tex}}\par\vspace{1pt}
{\fontsize{6.8}{7.6}\selectfont \strut 03. $\mathcal D_{3}$\\\strut $a<b<2a$\\\strut $2{:}3{:}4{:}5{:}6$\par}
\end{minipage} &
\begin{minipage}[t]{.158\linewidth}\centering
\adjustbox{width=21mm}{\input{figures/appendix/d_atlas31/atlas_04.tex}}\par\vspace{1pt}
{\fontsize{6.8}{7.6}\selectfont \strut 04. $\mathcal D_{3}$\\\strut $a<b<2a$\\\strut $2{:}3{:}4{:}5{:}6$\par}
\end{minipage} &
\begin{minipage}[t]{.158\linewidth}\centering
\adjustbox{width=21mm}{\input{figures/appendix/d_atlas31/atlas_05.tex}}\par\vspace{1pt}
{\fontsize{6.8}{7.6}\selectfont \strut 05. $\mathcal D_{4}$\\\strut $2a<b<3a$\\\strut $2{:}5{:}6{:}7{:}9$\par}
\end{minipage} &
\begin{minipage}[t]{.158\linewidth}\centering
\adjustbox{width=21mm}{\input{figures/appendix/d_atlas31/atlas_06.tex}}\par\vspace{1pt}
{\fontsize{6.8}{7.6}\selectfont \strut 06. $\mathcal D_{4}$\\\strut $2a<b<3a$\\\strut $2{:}5{:}6{:}7{:}9$\par}
\end{minipage}
\end{tabular}
\end{minipage}\par
\vspace{1mm}
\noindent\begin{minipage}{\linewidth}\centering
\begin{tabular}{@{}cccccc@{}}
\begin{minipage}[t]{.158\linewidth}\centering
\adjustbox{width=21mm}{\input{figures/appendix/d_atlas31/atlas_07.tex}}\par\vspace{1pt}
{\fontsize{6.8}{7.6}\selectfont \strut 07. $\mathcal D_{4}$\\\strut $2a<b<3a$\\\strut $2{:}5{:}6{:}7{:}9$\par}
\end{minipage} &
\begin{minipage}[t]{.158\linewidth}\centering
\adjustbox{width=21mm}{\input{figures/appendix/d_atlas31/atlas_08.tex}}\par\vspace{1pt}
{\fontsize{6.8}{7.6}\selectfont \strut 08. $\mathcal D_{4}$\\\strut $2a<b<3a$\\\strut $2{:}5{:}6{:}7{:}9$\par}
\end{minipage} &
\begin{minipage}[t]{.158\linewidth}\centering
\adjustbox{width=21mm}{\input{figures/appendix/d_atlas31/atlas_09.tex}}\par\vspace{1pt}
{\fontsize{6.8}{7.6}\selectfont \strut 09. $\mathcal D_{4}$\\\strut $2a<b<3a$\\\strut $2{:}5{:}6{:}7{:}9$\par}
\end{minipage} &
\begin{minipage}[t]{.158\linewidth}\centering
\adjustbox{width=21mm}{\input{figures/appendix/d_atlas31/atlas_10.tex}}\par\vspace{1pt}
{\fontsize{6.8}{7.6}\selectfont \strut 10. $\mathcal D_{4}$\\\strut $2a<b<3a$\\\strut $2{:}5{:}6{:}7{:}9$\par}
\end{minipage} &
\begin{minipage}[t]{.158\linewidth}\centering
\adjustbox{width=21mm}{\input{figures/appendix/d_atlas31/atlas_11.tex}}\par\vspace{1pt}
{\fontsize{6.8}{7.6}\selectfont \strut 11. $\mathcal D_{5}$\\\strut $a<b<2a$\par}
\end{minipage} &
\begin{minipage}[t]{.158\linewidth}\centering
\adjustbox{width=21mm}{\input{figures/appendix/d_atlas31/atlas_12.tex}}\par\vspace{1pt}
{\fontsize{6.8}{7.6}\selectfont \strut 12. $\mathcal D_{5}$\\\strut $a<b<2a$\par}
\end{minipage}
\end{tabular}
\end{minipage}\par
\vspace{1mm}
\noindent\begin{minipage}{\linewidth}\centering
\begin{tabular}{@{}cccccc@{}}
\begin{minipage}[t]{.158\linewidth}\centering
\adjustbox{width=21mm}{\input{figures/appendix/d_atlas31/atlas_13.tex}}\par\vspace{1pt}
{\fontsize{6.8}{7.6}\selectfont \strut 13. $\mathcal D_{6}$\\\strut $a<b<2a$\\\strut $2{:}3{:}4{:}5{:}8$\par}
\end{minipage} &
\begin{minipage}[t]{.158\linewidth}\centering
\adjustbox{width=21mm}{\input{figures/appendix/d_atlas31/atlas_14.tex}}\par\vspace{1pt}
{\fontsize{6.8}{7.6}\selectfont \strut 14. $\mathcal D_{6}$\\\strut $a<b<2a$\\\strut $2{:}3{:}4{:}5{:}8$\par}
\end{minipage} &
\begin{minipage}[t]{.158\linewidth}\centering
\adjustbox{width=21mm}{\input{figures/appendix/d_atlas31/atlas_15.tex}}\par\vspace{1pt}
{\fontsize{6.8}{7.6}\selectfont \strut 15. $\mathcal D_{6}$\\\strut $a<b<2a$\\\strut $2{:}3{:}4{:}5{:}8$\par}
\end{minipage} &
\begin{minipage}[t]{.158\linewidth}\centering
\adjustbox{width=21mm}{\input{figures/appendix/d_atlas31/atlas_16.tex}}\par\vspace{1pt}
{\fontsize{6.8}{7.6}\selectfont \strut 16. $\mathcal D_{6}$\\\strut $a<b<2a$\\\strut $2{:}3{:}4{:}5{:}8$\par}
\end{minipage} &
\begin{minipage}[t]{.158\linewidth}\centering
\adjustbox{width=21mm}{\input{figures/appendix/d_atlas31/atlas_17.tex}}\par\vspace{1pt}
{\fontsize{6.8}{7.6}\selectfont \strut 17. $\mathcal D_{6}$\\\strut $a<b<2a$\\\strut $2{:}3{:}4{:}5{:}8$\par}
\end{minipage} &
\begin{minipage}[t]{.158\linewidth}\centering
\adjustbox{width=21mm}{\input{figures/appendix/d_atlas31/atlas_18.tex}}\par\vspace{1pt}
{\fontsize{6.8}{7.6}\selectfont \strut 18. $\mathcal D_{6}$\\\strut $a<b<2a$\\\strut $2{:}3{:}4{:}5{:}8$\par}
\end{minipage}
\end{tabular}
\end{minipage}\par
\vspace{1mm}
\noindent\begin{minipage}{\linewidth}\centering
\begin{tabular}{@{}cccccc@{}}
\begin{minipage}[t]{.158\linewidth}\centering
\adjustbox{width=21mm}{\input{figures/appendix/d_atlas31/atlas_19.tex}}\par\vspace{1pt}
{\fontsize{6.8}{7.6}\selectfont \strut 19. $\mathcal D_{7}$\\\strut $a<b<2a$\\\strut $2{:}3{:}4{:}5{:}6$\par}
\end{minipage} &
\begin{minipage}[t]{.158\linewidth}\centering
\adjustbox{width=21mm}{\input{figures/appendix/d_atlas31/atlas_20.tex}}\par\vspace{1pt}
{\fontsize{6.8}{7.6}\selectfont \strut 20. $\mathcal D_{8}$\\\strut $a<b<3a$\\\strut $2{:}4{:}5{:}6{:}7$\par}
\end{minipage} &
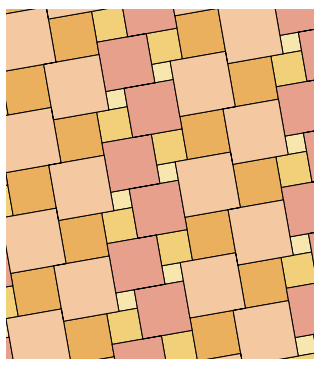
\begin{minipage}[t]{.158\linewidth}\centering
\adjustbox{width=21mm}{\input{figures/appendix/d_atlas31/atlas_21.tex}}\par\vspace{1pt}
{\fontsize{6.8}{7.6}\selectfont \strut 21. $\mathcal D_{8}$\\\strut $a<b<3a$\\\strut $2{:}4{:}5{:}6{:}7$\par}
\end{minipage} &
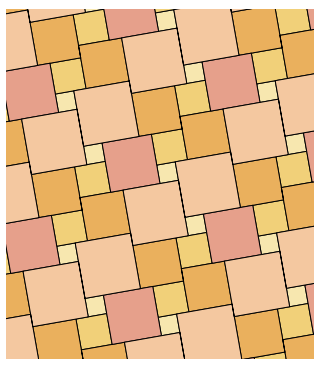
\begin{minipage}[t]{.158\linewidth}\centering
\adjustbox{width=21mm}{\input{figures/appendix/d_atlas31/atlas_22.tex}}\par\vspace{1pt}
{\fontsize{6.8}{7.6}\selectfont \strut 22. $\mathcal D_{8}$\\\strut $a<b<3a$\\\strut $2{:}4{:}5{:}6{:}7$\par}
\end{minipage} &
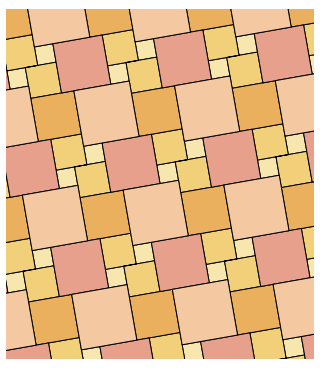
\begin{minipage}[t]{.158\linewidth}\centering
\adjustbox{width=21mm}{\input{figures/appendix/d_atlas31/atlas_23.tex}}\par\vspace{1pt}
{\fontsize{6.8}{7.6}\selectfont \strut 23. $\mathcal D_{8}$\\\strut $a<b<3a$\\\strut $2{:}4{:}5{:}6{:}7$\par}
\end{minipage} &
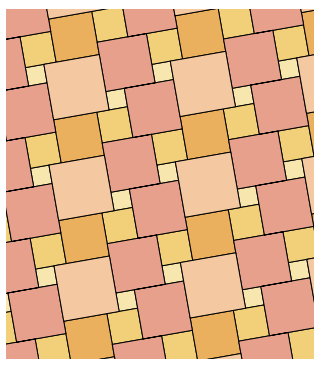
\begin{minipage}[t]{.158\linewidth}\centering
\adjustbox{width=21mm}{\input{figures/appendix/d_atlas31/atlas_24.tex}}\par\vspace{1pt}
{\fontsize{6.8}{7.6}\selectfont \strut 24. $\mathcal D_{8}$\\\strut $a<b<3a$\\\strut $2{:}4{:}5{:}6{:}7$\par}
\end{minipage}
\end{tabular}
\end{minipage}\par
\vspace{1mm}
\noindent\begin{minipage}{\linewidth}
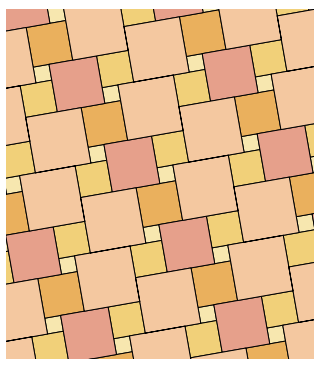
\centering
\begin{tabular}{@{}cccccc@{}}
\begin{minipage}[t]{.158\linewidth}\centering
\adjustbox{width=21mm}{\input{figures/appendix/d_atlas31/atlas_25.tex}}\par\vspace{1pt}
{\fontsize{6.8}{7.6}\selectfont \strut 25. $\mathcal D_{9}$\\\strut $a<b$\\\strut $2{:}3{:}4{:}5{:}6\quad 2{:}4{:}5{:}6{:}7$\par}
\end{minipage} &
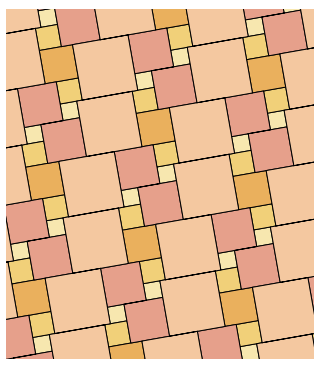
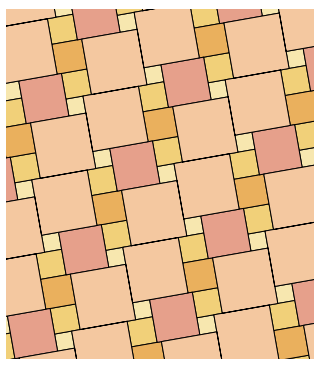
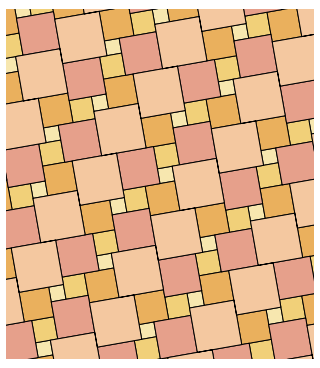
\begin{minipage}[t]{.158\linewidth}\centering
\adjustbox{width=21mm}{\input{figures/appendix/d_atlas31/atlas_26.tex}}\par\vspace{1pt}
{\fontsize{6.8}{7.6}\selectfont \strut 26. $\mathcal D_{10}$\\\strut $a<b<2a$\par}
\end{minipage} &
\begin{minipage}[t]{.158\linewidth}\centering
\adjustbox{width=21mm}{\input{figures/appendix/d_atlas31/atlas_27.tex}}\par\vspace{1pt}
{\fontsize{6.8}{7.6}\selectfont \strut 27. $\mathcal D_{11}$\\\strut $a<b<2a$\par}
\end{minipage} &
\begin{minipage}[t]{.158\linewidth}\centering
\adjustbox{width=21mm}{\input{figures/appendix/d_atlas31/atlas_28.tex}}\par\vspace{1pt}
{\fontsize{6.8}{7.6}\selectfont \strut 28. $2{:}3{:}4{:}5{:}6$\\\strut\par}
\end{minipage} &
\begin{minipage}[t]{.158\linewidth}\centering
\adjustbox{width=21mm}{\input{figures/appendix/d_atlas31/atlas_29.tex}}\par\vspace{1pt}
{\fontsize{6.8}{7.6}\selectfont \strut 29. $2{:}3{:}4{:}5{:}6$\\\strut\par}
\end{minipage} &
\begin{minipage}[t]{.158\linewidth}\centering
\adjustbox{width=21mm}{\input{figures/appendix/d_atlas31/atlas_30.tex}}\par\vspace{1pt}
{\fontsize{6.8}{7.6}\selectfont \strut 30. $2{:}4{:}5{:}6{:}7$\\\strut\par}
\end{minipage}
\end{tabular}
\end{minipage}\par
\vspace{1mm}
\noindent\begin{minipage}{\linewidth}
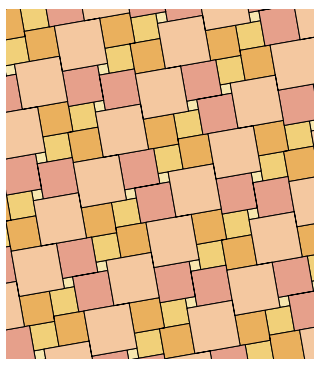
\centering
\begin{tabular}{@{}cccccc@{}}
\begin{minipage}[t]{.158\linewidth}\centering
\adjustbox{width=21mm}{\input{figures/appendix/d_atlas31/atlas_31.tex}}\par\vspace{1pt}
{\fontsize{6.8}{7.6}\selectfont \strut 31. $2{:}5{:}6{:}7{:}9$\\\strut\par}
\end{minipage} &
\begin{minipage}[t]{.158\linewidth}\strut\end{minipage} &
\begin{minipage}[t]{.158\linewidth}\strut\end{minipage} &
\begin{minipage}[t]{.158\linewidth}\strut\end{minipage} &
\begin{minipage}[t]{.158\linewidth}\strut\end{minipage} &
\begin{minipage}[t]{.158\linewidth}\strut\end{minipage}
\end{tabular}
\end{minipage}\par
\vspace{1mm}
\endgroup\par

\Needspace{10\baselineskip}
\subsection{The \texorpdfstring{$C$}{C} branch for five sizes \texorpdfstring{(\(c=a+b\))}{(c=a+b)}}
\label{app:branch-c}

\Needspace{8\baselineskip}
\begingroup
\classificationtablestyle{10}
\begin{longtable}{@{}>{\centering\arraybackslash}p{0.1\classificationbodywidth}>{\centering\arraybackslash}p{0.15\classificationbodywidth}>{\centering\arraybackslash}p{0.15\classificationbodywidth}>{\centering\arraybackslash}p{0.24\classificationbodywidth}>{\centering\arraybackslash}p{0.18\classificationbodywidth}>{\centering\arraybackslash}p{0.18\classificationbodywidth}@{}}
\caption{Parameter ranges and tiling counts in the $C$ branch}\label{tab:c-families}\\
\toprule
\tablehead{@{}c}{Family} & \tablehead{c}{$d$} & \tablehead{c}{$e$} & \tablehead{c}{Parameter\\conditions} & \tablehead{c}{Tilings} & \tablehead{c@{}}{Distinct types\\over all\\parameters}\\
\midrule
\endfirsthead
\multicolumn{6}{c}{Table~\thetable\quad Parameter ranges and tiling counts in the $C$ branch (continued)}\\[5pt]
\toprule
\tablehead{@{}c}{Family} & \tablehead{c}{$d$} & \tablehead{c}{$e$} & \tablehead{c}{Parameter\\conditions} & \tablehead{c}{Tilings} & \tablehead{c@{}}{Distinct types\\over all\\parameters}\\
\midrule
\endhead
\bottomrule
\endfoot
\bottomrule
\endlastfoot
$\mathcal C_{1}$ & $2b-a$ & $2b$ & $2a<b<3a$ & 2 & 4 \\*
 &  &  & $b=3a$ & 0 &  \\*
 &  &  & $b>3a$ & 2 &  \\
$\mathcal C_{2}$ & $2b-a$ & $a+2b$ & $b>2a$ & 1 & 1 \\
$\mathcal C_{3}$ & $2b$ & $3b$ & $b>a$ & 1 & 1 \\
$\mathcal C_{4}$ & $2b$ & $a+2b$ & $a<b<2a$ & 1 & 2 \\*
 &  &  & $b=2a$ & 0 &  \\*
 &  &  & $b>2a$ & 1 &  \\
$\mathcal C_{5}$ & $2b$ & $a+3b$ & $a<b<2a$ & 2 & 3 \\*
 &  &  & $b=2a$ & 1 &  \\*
 &  &  & $b>2a$ & 2 &  \\
$\mathcal C_{6}$ & $2b$ & $2a+b$ & $a<b<2a$ & 6 & 6 \\
$\mathcal C_{7}$ & $2b$ & $2a+3b$ & $b>a$ & 1 & 1 \\
$\mathcal C_{8}$ & $a+2b$ & $3b$ & $a<b<2a$ & 6 & 7 \\*
 &  &  & $b=2a$ & 6 &  \\*
 &  &  & $b>2a$ & 6 &  \\
$\mathcal C_{9}$ & $a+2b$ & $a+3b$ & $a<b<2a$ & 7 & 8 \\*
 &  &  & $b=2a$ & 7 &  \\*
 &  &  & $b>2a$ & 7 &  \\
$\mathcal C_{10}$ & $a+2b$ & $a+4b$ & $b>a$ & 1 & 1 \\
$\mathcal C_{11}$ & $a+2b$ & $2a+2b$ & $a<b<2a$ & 1 & 2 \\*
 &  &  & $b=2a$ & 1 &  \\*
 &  &  & $b>2a$ & 1 &  \\
$\mathcal C_{12}$ & $a+2b$ & $2a+3b$ & $b>a$ & 7 & 7 \\
$\mathcal C_{13}$ & $a+2b$ & $2a+4b$ & $b>a$ & 4 & 4 \\
$\mathcal C_{14}$ & $a+2b$ & $3a+2b$ & $a<b<2a$ & 1 & 2 \\*
 &  &  & $b=2a$ & 1 &  \\*
 &  &  & $b>2a$ & 1 &  \\
$\mathcal C_{15}$ & $a+2b$ & $3a+3b$ & $b>a$ & 6 & 6 \\
$\mathcal C_{16}$ & $a+2b$ & $3a+4b$ & $b>a$ & 1 & 1 \\
$\mathcal C_{17}$ & $2a+b$ & $2b$ & $2a<b<3a$ & 6 & 8 \\*
 &  &  & $b=3a$ & 4 &  \\*
 &  &  & $b>3a$ & 6 &  \\
$\mathcal C_{18}$ & $2a+b$ & $a+2b$ & $a<b<2a$ & 8 & 13 \\*
 &  &  & $b=2a$ & 7 &  \\*
 &  &  & $2a<b<3a$ & 8 &  \\*
 &  &  & $b=3a$ & 8 &  \\*
 &  &  & $b>3a$ & 8 &  \\
$\mathcal C_{19}$ & $2a+2b$ & $a+3b$ & $a<b<2a$ & 1 & 2 \\*
 &  &  & $b=2a$ & 1 &  \\*
 &  &  & $b>2a$ & 1 &  \\
$\mathcal C_{20}$ & $2a+b$ & $2a+2b$ & $b>a$ & 1 & 1 \\
$\mathcal C_{21}$ & $2a+b$ & $2a+3b$ & $b>a$ & 1 & 1 \\
$\mathcal C_{22}$ & $2a+2b$ & $2a+3b$ & $b>a$ & 2 & 2 \\
$\mathcal C_{23}$ & $2a+b$ & $3a+b$ & $a<b<2a$ & 7 & 14 \\*
 &  &  & $b=2a$ & 5 &  \\*
 &  &  & $2a<b<3a$ & 7 &  \\*
 &  &  & $b=3a$ & 5 &  \\*
 &  &  & $b>3a$ & 7 &  \\
$\mathcal C_{24}$ & $2a+b$ & $3a+2b$ & $a<b<2a$ & 7 & 8 \\*
 &  &  & $b=2a$ & 6 &  \\*
 &  &  & $b>2a$ & 7 &  \\
$\mathcal C_{25}$ & $2a+b$ & $3a+3b$ & $b>a$ & 6 & 6 \\
$\mathcal C_{26}$ & $2a+2b$ & $3a+2b$ & $a<b<2a$ & 2 & 3 \\*
 &  &  & $b=2a$ & 2 &  \\*
 &  &  & $b>2a$ & 2 &  \\
$\mathcal C_{27}$ & $2a+2b$ & $3a+3b$ & $b>a$ & 1 & 1 \\
$\mathcal C_{28}$ & $2a+b$ & $4a+b$ & $a<b<3a$ & 1 & 2 \\*
 &  &  & $b=3a$ & 1 &  \\*
 &  &  & $b>3a$ & 1 &  \\
$\mathcal C_{29}$ & $2a+b$ & $4a+2b$ & $b>a$ & 4 & 4 \\
$\mathcal C_{30}$ & $2a+b$ & $4a+3b$ & $b>a$ & 1 & 1 \\
$\mathcal C_{31}$ & $3a$ & $2a+b$ & $a<b<2a$ & 6 & 6 \\
$\mathcal C_{32}$ & $3a+b$ & $2a+2b$ & $b>a$ & 1 & 1 \\*
\midrule
$\mathcal C_{33}$ & $11a/2$ & $13a/2$ & $b=5a/2$ & 1 & 1\\
\end{longtable}
\endgroup

\begingroup
\classificationtablestyle{10}
\setlength{\tabcolsep}{3pt}
\setlength{\classificationbodywidth}{\dimexpr\linewidth-10\tabcolsep\relax}
\begin{longtable}{@{}>{\centering\arraybackslash}p{0.16\classificationbodywidth}>{\centering\arraybackslash}p{0.21\classificationbodywidth}>{\centering\arraybackslash}p{0.31\classificationbodywidth}>{\centering\arraybackslash}p{0.13\classificationbodywidth}>{\centering\arraybackslash}p{0.10\classificationbodywidth}>{\centering\arraybackslash}p{0.09\classificationbodywidth}@{}}
\caption{Sources and counts at special ratios in the $C$ branch}\label{tab:c-special}\\
\toprule
\tablehead{@{}c}{Ratios\\$a:b:c:d:e$} & \tablehead{c}{Families} & \tablehead{c}{Inherited tilings:\\counts and sources} & \tablehead{c}{Additional\\tilings} & \tablehead{c}{Sliding\\families} & \tablehead{c@{}}{Total\\classes}\\
\midrule
\endfirsthead
\multicolumn{6}{c}{Table~\thetable\quad Sources and counts at special ratios in the $C$ branch (continued)}\\[5pt]
\toprule
\tablehead{@{}c}{Ratios\\$a:b:c:d:e$} & \tablehead{c}{Families} & \tablehead{c}{Inherited tilings:\\counts and sources} & \tablehead{c}{Additional\\tilings} & \tablehead{c}{Sliding\\families} & \tablehead{c@{}}{Total\\classes}\\
\midrule
\endhead
\bottomrule
\endfoot
\bottomrule
\endlastfoot
$1{:}2{:}3{:}4{:}5$ & $\mathcal C_{4}$, $\mathcal C_{18}$, $\mathcal C_{23}$ & $\mathcal C_{18}(4)$, $\mathcal C_{23}(2)$ & 10 & 0 & 16 \\
$1{:}2{:}3{:}4{:}6$ & $\mathcal C_{3}$, $\mathcal C_{20}$, $\mathcal C_{28}$ & $\mathcal C_{3}(1)$, $\mathcal C_{20}(1)$, $\mathcal C_{28}(1)$ & 4 & 0 & 7 \\
$1{:}2{:}3{:}4{:}7$ & $\mathcal C_{5}$, $\mathcal C_{24}$ & $\mathcal C_{5}(1)$, $\mathcal C_{24}(6)$ & 2 & 0 & 9 \\
$1{:}2{:}3{:}4{:}8$ & $\mathcal C_{7}$, $\mathcal C_{21}$, $\mathcal C_{29}$ & $\mathcal C_{7}(1)$, $\mathcal C_{21}(1)$, $\mathcal C_{29}(4)$ & 0 & 0 & 6 \\
$1{:}2{:}3{:}5{:}6$ & $\mathcal C_{8}$, $\mathcal C_{11}$, $\mathcal C_{32}$ & $\mathcal C_{8}(5)$, $\mathcal C_{32}(1)$ & 2 & 0 & 8 \\
$1{:}2{:}3{:}5{:}7$ & $\mathcal C_{9}$, $\mathcal C_{14}$ & $\mathcal C_{9}(6)$ & 7 & 0 & 13 \\
$1{:}2{:}3{:}5{:}9$ & $\mathcal C_{10}$, $\mathcal C_{15}$ & $\mathcal C_{10}(1)$, $\mathcal C_{15}(6)$ & 1 & 0 & 8 \\
$1{:}2{:}3{:}5{:}10$ & $\mathcal C_{13}$ & $\mathcal C_{13}(4)$ & 1 & 0 & 5 \\
$1{:}2{:}3{:}6{:}7$ & $\mathcal C_{19}$, $\mathcal C_{26}$ & $\mathcal C_{26}(1)$ & 2 & 0 & 3 \\
$1{:}3{:}4{:}5{:}6$ & $\mathcal C_{1}$, $\mathcal C_{17}$, $\mathcal C_{23}$ & $\mathcal C_{17}(4)$, $\mathcal C_{23}(5)$ & 4 & \rev{2} & \rev{15} \\
$1{:}3{:}4{:}5{:}7$ & $\mathcal C_{2}$, $\mathcal C_{18}$, $\mathcal C_{28}$ & $\mathcal C_{2}(1)$, $\mathcal C_{18}(7)$ & 3 & 0 & 11 \\
$1{:}3{:}4{:}5{:}9$ & $\mathcal C_{24}$ & $\mathcal C_{24}(7)$ & 2 & 0 & 9 \\
$1{:}3{:}4{:}5{:}12$ & $\mathcal C_{25}$ & $\mathcal C_{25}(6)$ & 1 & 0 & 7 \\
$1{:}3{:}4{:}6{:}8$ & $\mathcal C_{32}$ & $\mathcal C_{32}(1)$ & 1 & 0 & 2 \\
$1{:}3{:}4{:}6{:}10$ & $\mathcal C_{5}$ & $\mathcal C_{5}(2)$ & 1 & 0 & 3 \\
$1{:}3{:}4{:}7{:}9$ & $\mathcal C_{8}$, $\mathcal C_{14}$ & $\mathcal C_{8}(6)$, $\mathcal C_{14}(1)$ & 1 & 0 & 8 \\
$1{:}4{:}5{:}6{:}8$ & $\mathcal C_{17}$, $\mathcal C_{28}$ & $\mathcal C_{17}(6)$, $\mathcal C_{28}(1)$ & 1 & 0 & 8 \\
$1{:}4{:}5{:}9{:}12$ & $\mathcal C_{8}$ & $\mathcal C_{8}(6)$ & 1 & 0 & 7 \\
$1{:}5{:}6{:}7{:}8$ & $\mathcal C_{23}$ & $\mathcal C_{23}(7)$ & 2 & 0 & 9 \\
$2{:}3{:}5{:}6{:}7$ & $\mathcal C_{6}$, $\mathcal C_{31}$ & $\mathcal C_{6}(6)$, $\mathcal C_{31}(6)$ & 1 & 0 & 13 \\
$2{:}3{:}5{:}6{:}8$ & $\mathcal C_{4}$ & $\mathcal C_{4}(1)$ & 1 & 0 & 2 \\
$2{:}3{:}5{:}7{:}9$ & $\mathcal C_{23}$ & $\mathcal C_{23}(7)$ & 2 & 1 & 10 \\
$2{:}3{:}5{:}8{:}9$ & $\mathcal C_{8}$ & $\mathcal C_{8}(6)$ & 1 & 0 & 7 \\
\end{longtable}
\endgroup
\begingroup\small
\setlength{\parindent}{0pt}
\setlength{\parskip}{3pt}
\par\noindent
\revblue{Over all parameter ranges, the general families contribute $129$ distinct tiling types.} The isolated ratio $\mathcal C_{33}$ contributes $1$ tiling, and there are $51$ additional tilings at special ratios and $3$ sliding families, giving $129+1+51+3=184$ classes.
\par\endgroup

\input{figures/appendix/c_atlas184/all184.tex}

\Needspace{10\baselineskip}
\subsection{The \texorpdfstring{$N$}{N} branch for five sizes}
\label{app:branch-n}

\Needspace{8\baselineskip}
\begingroup
\classificationtablestyle{8}
\begin{longtable}{@{}>{\centering\arraybackslash}p{0.09\classificationbodywidth}>{\centering\arraybackslash}p{0.42\classificationbodywidth}>{\centering\arraybackslash}p{0.19\classificationbodywidth}>{\centering\arraybackslash}p{0.14\classificationbodywidth}>{\centering\arraybackslash}p{0.16\classificationbodywidth}@{}}
\caption{Parameter ranges and tiling counts in the $N$ branch}\label{tab:n-families}\\
\toprule
\tablehead{@{}c}{Family} & \tablehead{c}{$(b,c,d,e)$} & \tablehead{c}{Parameter\\conditions} & \tablehead{c}{Tilings} & \tablehead{c@{}}{Distinct types\\over all\\parameters}\\
\midrule
\endfirsthead
\multicolumn{5}{c}{Table~\thetable\quad Parameter ranges and tiling counts in the $N$ branch (continued)}\\[5pt]
\toprule
\tablehead{@{}c}{Family} & \tablehead{c}{$(b,c,d,e)$} & \tablehead{c}{Parameter\\conditions} & \tablehead{c}{Tilings} & \tablehead{c@{}}{Distinct types\\over all\\parameters}\\
\midrule
\endhead
\bottomrule
\endfoot
\bottomrule
\endlastfoot
$\mathcal N_{1}$ & $(b,2b-3a,2b-2a,3b-4a)$ & $b>3a$ & 5 & 5 \\
$\mathcal N_{2}$ & $(b,2b-2a,3b-2a,4b-3a)$ & $b>2a$ & 5 & 5 \\
$\mathcal N_{3}$ & $(b,2b-2a,2b-a,3b-3a)$ & $2a<b<3a$ & 3 & 6 \\*
 &  & $b=3a$ & 2 &  \\*
 &  & $b>3a$ & 3 &  \\
$\mathcal N_{4}$ & $(b,2b-2a,2b-a,3b-2a)$ & $b>2a$ & 1 & 1 \\
$\mathcal N_{5}$ & $(b,2b-a,3b-a,4b-2a)$ & $a<b<2a$ & 1 & 2 \\*
 &  & $b=2a$ & 1 &  \\*
 &  & $b>2a$ & 1 &  \\
$\mathcal N_{6}$ & $(b,2b-a,3b-a,4b-a)$ & $b>a$ & 1 & 1 \\
$\mathcal N_{7}$ & $(b,2b-a,2b,3b-a)$ & $a<b<2a$ & 2 & 3 \\*
 &  & $b=2a$ & 2 &  \\*
 &  & $b>2a$ & 2 &  \\
$\mathcal N_{8}$ & $(b,2b,a+2b,a+3b)$ & $b>a$ & 2 & 2 \\
$\mathcal N_{9}$ & $(b,a/2+b,3a/2+b,2a+b)$ & $b>a$ & 5 & 5 \\
$\mathcal N_{10}$ & $(b,a+b/2,a+3b/2,a+2b)$ & $a<b<2a$ & 5 & 5 \\
$\mathcal N_{11}$ & $(b,a+b,a+2b,a+3b)$ & $b>a$ & 1 & 1 \\
$\mathcal N_{12}$ & $(b,a+2b,a+3b,a+4b)$ & $b>a$ & 1 & 1 \\
$\mathcal N_{13}$ & $(b,a+b,a+2b,2a+3b)$ & $b>a$ & 1 & 1 \\
$\mathcal N_{14}$ & $(b,a+b,a+2b,2a+4b)$ & $b>a$ & 2 & 2 \\
$\mathcal N_{15}$ & $(b,a+2b,a+3b,2a+4b)$ & $b>a$ & 1 & 1 \\
$\mathcal N_{16}$ & $(b,a+2b,2a+2b,2a+3b)$ & $b>a$ & 1 & 1 \\
$\mathcal N_{17}$ & $(b,a+b,2a+b,3a+b)$ & $b>a$ & 1 & 1 \\
$\mathcal N_{18}$ & $(b,a+b,2a+b,3a+2b)$ & $b>a$ & 1 & 1 \\
$\mathcal N_{19}$ & $(b,a+2b,2a+2b,3a+3b)$ & $b>a$ & 3 & 3 \\
$\mathcal N_{20}$ & $(b,a+b,2a+b,4a+2b)$ & $b>a$ & 2 & 2 \\
$\mathcal N_{21}$ & $(b,2a+b,a+2b,2a+2b)$ & $b>a$ & 1 & 1 \\
$\mathcal N_{22}$ & $(b,2a,2a+b,3a+b)$ & $a<b<2a$ & 2 & 2 \\
$\mathcal N_{23}$ & $(b,2a+b,2a+2b,3a+2b)$ & $b>a$ & 1 & 1 \\
$\mathcal N_{24}$ & $(b,2a+b,2a+2b,3a+3b)$ & $b>a$ & 3 & 3 \\
$\mathcal N_{25}$ & $(b,2a+2b,2a+3b,3a+4b)$ & $b>a$ & 5 & 5 \\
$\mathcal N_{26}$ & $(b,2a+b,3a+b,4a+b)$ & $b>a$ & 1 & 1 \\
$\mathcal N_{27}$ & $(b,2a+b,3a+b,4a+2b)$ & $b>a$ & 1 & 1 \\
$\mathcal N_{28}$ & $(b,2a+2b,3a+2b,4a+3b)$ & $b>a$ & 5 & 5 \\
$\mathcal N_{29}$ & $(3a/2,c,a/2+c,a+c)$ & $c>3a/2$ & 3 & 3 \\
$\mathcal N_{30}$ & $(2a,c,a+c,2c-a)$ & $2a<c<4a$ & 1 & 2 \\*
 &  & $c=4a$ & 1 &  \\*
 &  & $c>4a$ & 1 &  \\
$\mathcal N_{31}$ & $(2a,c,a+c,a+2c)$ & $c>2a$ & 6 & 6 \\
$\mathcal N_{32}$ & $(2a,c,a+c,2a+c)$ & $2a<c<3a$ & 1 & 2 \\*
 &  & $c=3a$ & 1 &  \\*
 &  & $c>3a$ & 1 &  \\
$\mathcal N_{33}$ & $(2a,c,a+c,3a+c)$ & $2a<c<4a$ & 2 & 3 \\*
 &  & $c=4a$ & 2 &  \\*
 &  & $c>4a$ & 2 &  \\
$\mathcal N_{34}$ & $(2a,c,a+c,3a+2c)$ & $c>2a$ & 1 & 1 \\
$\mathcal N_{35}$ & $(2a,c,2a+c,3a+c)$ & $2a<c<3a$ & 2 & 3 \\*
 &  & $c=3a$ & 2 &  \\*
 &  & $c>3a$ & 2 &  \\
$\mathcal N_{36}$ & $(2a,c,3a,a+c)$ & $2a<c<3a$ & 1 & 1 \\
$\mathcal N_{37}$ & $(2a,3a,d,a+d)$ & $d>3a$ & 1 & 1 \\
$\mathcal N_{38}$ & $(3a,c,a+c,2a+c)$ & $3a<c<4a$ & 6 & 9 \\*
 &  & $c=4a$ & 5 &  \\*
 &  & $c>4a$ & 6 &  \\*
\midrule
$\mathcal N_{39}$ & $(3a,6a,9a,11a)$ & $a>0$ & 1 & 1\\
\end{longtable}
\endgroup

\begingroup
\classificationtablestyle{10}
\setlength{\tabcolsep}{3pt}
\setlength{\classificationbodywidth}{\dimexpr\linewidth-10\tabcolsep\relax}
\begin{longtable}{@{}>{\centering\arraybackslash}p{0.16\classificationbodywidth}>{\centering\arraybackslash}p{0.21\classificationbodywidth}>{\centering\arraybackslash}p{0.31\classificationbodywidth}>{\centering\arraybackslash}p{0.13\classificationbodywidth}>{\centering\arraybackslash}p{0.10\classificationbodywidth}>{\centering\arraybackslash}p{0.09\classificationbodywidth}@{}}
\caption{Sources and counts at special ratios in the $N$ branch}\label{tab:n-special}\\
\toprule
\tablehead{@{}c}{Ratios\\$a:b:c:d:e$} & \tablehead{c}{Families} & \tablehead{c}{Inherited tilings:\\counts and sources} & \tablehead{c}{Additional\\tilings} & \tablehead{c}{Sliding\\families} & \tablehead{c@{}}{Total\\classes}\\
\midrule
\endfirsthead
\multicolumn{6}{c}{Table~\thetable\quad Sources and counts at special ratios in the $N$ branch (continued)}\\[5pt]
\toprule
\tablehead{@{}c}{Ratios\\$a:b:c:d:e$} & \tablehead{c}{Families} & \tablehead{c}{Inherited tilings:\\counts and sources} & \tablehead{c}{Additional\\tilings} & \tablehead{c}{Sliding\\families} & \tablehead{c@{}}{Total\\classes}\\
\midrule
\endhead
\bottomrule
\endfoot
\bottomrule
\endlastfoot
$1{:}2{:}3{:}4{:}5$ & $\mathcal N_{7}$, $\mathcal N_{17}$, $\mathcal N_{30}$, $\mathcal N_{32}$, $\mathcal N_{37}$ & $\mathcal N_{7}(1)$, $\mathcal N_{17}(1)$, $\mathcal N_{30}(1)$, $\mathcal N_{37}(1)$ & 2 & 0 & 6 \\
$1{:}2{:}3{:}4{:}7$ & $\mathcal N_{18}$, $\mathcal N_{31}$ & $\mathcal N_{18}(1)$, $\mathcal N_{31}(6)$ & 1 & 0 & 8 \\
$1{:}2{:}3{:}5{:}6$ & $\mathcal N_{5}$, $\mathcal N_{35}$, $\mathcal N_{37}$ & $\mathcal N_{35}(1)$, $\mathcal N_{37}(1)$ & 1 & 0 & 3 \\
$1{:}2{:}3{:}5{:}7$ & $\mathcal N_{6}$, $\mathcal N_{11}$ & $\mathcal N_{6}(1)$, $\mathcal N_{11}(1)$ & 0 & 0 & 2 \\
$1{:}2{:}4{:}5{:}6$ & $\mathcal N_{21}$, $\mathcal N_{26}$, $\mathcal N_{32}$ & $\mathcal N_{21}(1)$, $\mathcal N_{26}(1)$, $\mathcal N_{32}(1)$ & 1 & 0 & 4 \\
$1{:}2{:}4{:}5{:}7$ & $\mathcal N_{8}$, $\mathcal N_{30}$, $\mathcal N_{33}$ & $\mathcal N_{8}(2)$, $\mathcal N_{33}(1)$ & 3 & 0 & 6 \\
$1{:}2{:}4{:}5{:}8$ & $\mathcal N_{27}$ & $\mathcal N_{27}(1)$ & 2 & 0 & 3 \\
$1{:}2{:}4{:}5{:}9$ & $\mathcal N_{31}$ & $\mathcal N_{31}(6)$ & 1 & 0 & 7 \\
$1{:}2{:}4{:}6{:}7$ & $\mathcal N_{23}$, $\mathcal N_{35}$ & $\mathcal N_{23}(1)$, $\mathcal N_{35}(2)$ & 0 & 0 & 3 \\
$1{:}2{:}4{:}6{:}9$ & $\mathcal N_{24}$ & $\mathcal N_{24}(3)$ & 1 & 0 & 4 \\
$1{:}2{:}5{:}6{:}8$ & $\mathcal N_{16}$, $\mathcal N_{33}$ & $\mathcal N_{16}(1)$, $\mathcal N_{33}(2)$ & 0 & 0 & 3 \\
$1{:}2{:}5{:}6{:}9$ & $\mathcal N_{19}$, $\mathcal N_{30}$ & $\mathcal N_{19}(3)$, $\mathcal N_{30}(1)$ & 0 & 0 & 4 \\
$1{:}2{:}6{:}7{:}10$ & $\mathcal N_{28}$ & $\mathcal N_{28}(5)$ & 1 & 0 & 6 \\
$1{:}3{:}4{:}5{:}6$ & $\mathcal N_{3}$, $\mathcal N_{17}$, $\mathcal N_{38}$ & $\mathcal N_{17}(1)$, $\mathcal N_{38}(3)$ & 3 & 1 & 8 \\
$1{:}3{:}5{:}6{:}7$ & $\mathcal N_{26}$, $\mathcal N_{38}$ & $\mathcal N_{26}(1)$, $\mathcal N_{38}(6)$ & 2 & 0 & 9 \\
$1{:}3{:}7{:}8{:}9$ & $\mathcal N_{38}$ & $\mathcal N_{38}(6)$ & 1 & 0 & 7 \\
$1{:}4{:}5{:}6{:}8$ & $\mathcal N_{1}$ & $\mathcal N_{1}(5)$ & 1 & 0 & 6 \\
$2{:}3{:}4{:}6{:}7$ & $\mathcal N_{7}$, $\mathcal N_{9}$ & $\mathcal N_{7}(2)$, $\mathcal N_{9}(5)$ & 1 & 0 & 8 \\
$2{:}3{:}4{:}7{:}8$ & $\mathcal N_{5}$ & $\mathcal N_{5}(1)$ & 1 & 0 & 2 \\
$2{:}3{:}5{:}6{:}7$ & $\mathcal N_{29}$ & $\mathcal N_{29}(3)$ & 1 & 0 & 4 \\
$2{:}3{:}6{:}7{:}8$ & $\mathcal N_{29}$ & $\mathcal N_{29}(3)$ & 1 & 0 & 4 \\
$2{:}4{:}5{:}7{:}8$ & $\mathcal N_{9}$, $\mathcal N_{30}$ & $\mathcal N_{9}(5)$, $\mathcal N_{30}(1)$ & 0 & 0 & 6 \\
$2{:}5{:}6{:}8{:}9$ & $\mathcal N_{3}$, $\mathcal N_{9}$ & $\mathcal N_{3}(3)$, $\mathcal N_{9}(5)$ & 2 & 0 & 10 \\
$3{:}4{:}5{:}8{:}9$ & $\mathcal N_{7}$ & $\mathcal N_{7}(2)$ & 2 & 0 & 4 \\
\end{longtable}
\endgroup
\begingroup\small
\setlength{\parindent}{0pt}
\setlength{\parskip}{3pt}
\par\noindent
\revblue{Over all parameter ranges, the general families contribute $99$ distinct tiling types.} The isolated ratio $\mathcal N_{39}$ contributes $1$ tiling, and there are $28$ additional tilings at special ratios and $1$ sliding family, giving $99+1+28+1=129$ classes.
\par\endgroup

\input{figures/appendix/n_atlas129/all129.tex}

\end{document}